\documentclass[11pt]{amsart}
\usepackage[margin=1.1in]{geometry}
\usepackage{amssymb,mathtools,booktabs,enumitem,placeins}
\usepackage{xcolor}
\usepackage{tikz}
\usetikzlibrary{patterns}
\usepackage[colorlinks=true,linkcolor=blue!50!black,citecolor=blue!50!black,urlcolor=blue!50!black]{hyperref}

\newtheorem{theorem}{Theorem}[section]
\newtheorem{lemma}[theorem]{Lemma}
\newtheorem{proposition}[theorem]{Proposition}
\newtheorem{corollary}[theorem]{Corollary}
\theoremstyle{remark}
\newtheorem{remark}[theorem]{Remark}

\newcommand{\rk}{\operatorname{rk}}
\newcommand{\inter}{\mathrm{int}}

\title{The number of antichains in $[t]^n$}
\hypersetup{pdftitle={The number of antichains in [t]\^{}n}}
\author{Rotem Ashkenazi}
\email{rotem4997@gmail.com}
\date{}

\begin{document}

\begin{abstract}
An antichain in $[t]^n=\{0,\dots,t-1\}^n$ is a set of pairwise incomparable vectors. For $t=2$,
counting antichains is Dedekind's problem, solved asymptotically by Korshunov; for $t=3$ the
asymptotics are due to Jenssen, Park and Sarantis. We determine their number $\alpha([t]^n)$ up to a
factor $1+\varepsilon$ with $|\varepsilon|\le e^{-n/3}$, uniformly for $3\le t\le n/(C_0\log^4n)$ with an
absolute constant $C_0$ (our proof gives $C_0=3\cdot10^8$, so the result is asymptotic in nature): it is $2^{\ell}$ (or $2^{\ell+1}$ when $(t-1)n$ is odd) times the
exponential of a truncated cluster expansion, where $\ell$ is the size of a middle layer. Hence
$\log_2\alpha([t]^n)=\bigl(1+2^{-\Theta(n)}\bigr)\ell$ in this range, as suggested by Falgas-Ravry, R\"aty
and Tomon. We also show that the explicit first term of the expansion dominates the others, which gives the
asymptotics of $\log_2\alpha([t]^n)-\ell$. The proof combines graph containers, the cluster expansion and normalized matching flows.
\end{abstract}

\maketitle

\section{Introduction}\label{sec:intro}

\subsection{Background}
An antichain in a partially ordered set is a set of pairwise incomparable elements. For integers
$t\ge2$ and $n\ge1$, let $[t]^n=\{0,\dots,t-1\}^n$ with the coordinatewise order, and let
$\alpha([t]^n)$ be the number of antichains of $[t]^n$. The poset $[t]^n$ is graded by
$\rk(x)=x_1+\dots+x_n$; we write $L_k=L_k(t,n)$ for its $k$-th layer, $\ell_k=|L_k|$, and $\ell(t,n)$ for
the size of a largest layer, which is the width of $[t]^n$ by a theorem of de Bruijn, van Ebbenhorst
Tengbergen and Kruyswijk~\cite{dBvETK51}; its asymptotics were determined by Anderson~\cite{And67}.
Every subset of a layer is an antichain, so $\alpha([t]^n)\ge2^{\ell(t,n)}$.

The case $t=2$ is Dedekind's problem~\cite{Ded97} of counting monotone Boolean functions; see
Korshunov's survey~\cite{Kor03} for its history. Kleitman~\cite{Kle69} determined $\log_2\alpha([2]^n)$
asymptotically, and Kleitman and Markowsky~\cite{KM75} showed that
$\log_2\alpha([2]^n)\le\bigl(1+O(\log n/n)\bigr)\binom{n}{\lfloor n/2\rfloor}$. Korshunov~\cite{Kor81}
determined $\alpha([2]^n)$ itself up to a factor $1+o(1)$, and Sapozhenko~\cite{Sap89} gave a shorter
proof based on graph containers, a method that goes back to Kleitman and Winston~\cite{KW82} and
Sapozhenko~\cite{Sap87}. Kahn~\cite{Kah02} reproved the Kleitman--Markowsky bound using entropy, and
Balogh, Treglown and Wagner~\cite[Theorem~7.1]{BTW16} gave a graph container proof of Kleitman's
theorem. Recently, Jenssen, Malekshahian and
Park~\cite{JMP26} combined Sapozhenko's method with the cluster expansion from statistical physics and
obtained an asymptotic expansion of $\alpha([2]^n)$ to any fixed order.

For general $t$ the problem has several equivalent forms. The antichains of $[t]^n$ correspond to
$(n-1)$-dimensional partitions with entries in $\{0,\dots,t\}$, and Moshkovitz and
Shapira~\cite{MS14} proved that
$\alpha([t]^n)+1$ is the $n$-color Ramsey number of monotone paths of length $t$ in $3$-uniform
hypergraphs, a quantity studied by Fox, Pach, Sudakov and Suk~\cite{FPSS12}; Milans, Stolee and
West~\cite{MSW15} also gave a proof. On the logarithmic
scale the asymptotics are now well understood. For fixed $t$ they were stated by Alekseev in 1973: he
determined the logarithm of the number of order-preserving maps from $S^n$ to $S$ asymptotically for
every fixed finite poset $S$ with at least one relation~\cite[Theorem~5]{Ale73}, and stated without
details that a similar result holds for maps from $S_1^n$ to $S_2$; the case $S_1=[t]$,
$S_2=\{0,1\}$ gives $\log_2\alpha([t]^n)=(1+o(1))\ell(t,n)$. Carroll, Cooper and Tetali~\cite{CCT12}, adapting an
entropy argument of Pippenger~\cite{Pip99}, showed that
$\log_2\alpha([t]^n)\le\bigl(1+11t^2\log t\,(\log n)^{3/2}n^{-1/4}\bigr)\ell(t,n)$ for all $t\le n$
(see~\cite[\S1.2]{FRT26} for this form), so $\log_2\alpha([t]^n)=(1+o(1))\ell(t,n)$ also when $t$ grows slowly
enough with $n$. Noel, Scott and Sudakov~\cite{NSS18} gave a container proof with a better error term for
$t=3$, Tsai~\cite{Tsa19} proved $\log_2\alpha([t]^n)\le\ell(t,n)\log_2(t+1)$ for all $t$ and $n$, and
Pohoata and Zakharov~\cite{PZ24} proved $\log_2\alpha([t]^n)\le\bigl(1+C_t\log n/\sqrt n\bigr)\ell(t,n)$.
Park, Sarantis and Tetali~\cite{PST25} gave a short entropy proof that
$\log_2\alpha([t]^n)=(1+o(1))\ell(t,n)$ uniformly for $t\ll n/\log^3n$, and obtained an error term
$O(1/n)$ for $t=3$. Falgas-Ravry, R\"aty and Tomon proved that
$\log_2\alpha([t]^n)\le\bigl(1+c(\log n)^3/n\bigr)\ell(t,n)$ for all $t,n\ge2$~\cite[Theorem~1.1]{FRT26}, resolving a conjecture
of Moshkovitz and Shapira, and showed that $\log_2\alpha([t]^n)\ge(1+2^{-2n-2})\ell(t,n)$ for
$t\ge5$ and $n$ sufficiently large~\cite[Claim~7.1]{FRT26}, noting, without proof, that a similar
bound holds for $t\in\{2,3,4\}$.

All of these estimates concern $\log\alpha([t]^n)$. Jenssen, Park and Sarantis~\cite{JPS} were the
first to determine $\alpha([t]^n)$ itself for some $t\ge3$: they found the asymptotics of
$\alpha([3]^n)$, answering a question of Sapozhenko~\cite{Sap05} that was also raised by Noel, Scott
and Sudakov~\cite[\S7]{NSS18}. The container argument of~\cite{Sap87,Sap89}, as described
in~\cite[\S1]{JPS} and~\cite[\S4, Remark~1, and \S6.2]{Par26}, needs the degree condition
$\max_{y\in Y}d(y)\le\min_{x\in X}d(x)$ in the bipartite graph between two consecutive layers $X$ and
$Y$, with $X$ the smaller one; this holds in $[2]^n$ but not in $[t]^n$ for $t\ge3$, and Sapozhenko named this irregularity as the
main obstacle for $[3]^n$~\cite{Sap05}. In the recent survey~\cite[\S6.2]{Par26}, Park describes the problem of
obtaining a similarly sharp estimate for $[t]^n$ with $t\ge4$ as ``still wide open'', and adds that it
is not even known whether the lower bound $\log_2\alpha([t]^n)\ge\bigl(1+2^{-\Theta(n)}\bigr)\ell(t,n)$ is
optimal; for later results see Section~\ref{sec:concl}. Jenssen, Park and Sarantis wrote that they believe that ``a version of our main container
lemma (Lemma~4.1) should hold for the bipartite graphs induced by two adjacent layers of $[t]^n$ for
all fixed $t$''~\cite[\S1.3.1]{JPS}. For odd $(t-1)n$, when $[t]^n$ has two middle layers, they
added that to extend their methods to general $t$ they ``anticipate that one would need
isoperimetric inequalities between the two middle layers'' as in their Lemma~A.5~\cite[Appendix~A]{JPS}. Park wrote that ``it might be natural to
suspect that for bounded $t$, a structural result similar to Theorem~1.4 still holds''~\cite[\S6.2]{Par26},
Theorem~1.4 there being the structural result for $t=2$. We carry out the counting part of this
program uniformly for $3\le t\le n/(C_0\log^4n)$. An earlier preprint of the author~\cite{Ash26}, which
this paper supersedes, treated $t\in\{4,5\}$ by an explicit edge weighting.

\subsection{Main results}
Write $M=(t-1)n/2$, $m=\lfloor M\rfloor$, $\mathcal L=L_{m-1}$ and $\mathcal U=L_{m+1}$, and let $N^+(v)$ and
$N^-(v)$ denote the sets of upper and lower covers of $v$ (see Section~\ref{sec:prelim} for notation). Let
\[
\Xi(q)=\sum_{\substack{A\subseteq\mathcal L,\ B\subseteq\mathcal U\\ N^+(A)\cap N^-(B)=\emptyset}}q^{|A|+|B|}\,2^{-|N^+(A)|-|N^-(B)|},
\qquad T_k=[q^k]\log\Xi(q),
\]
where $[q^k]F$ is the coefficient of $q^k$ in the power series $F$. Each $T_k$ is a finite
sum over clusters of total size $k$ (clusters are defined in Section~\ref{sec:polymer}; see
Lemma~\ref{lem:lambda}). The first term is
\[
T_1=\sum_{x\in\mathcal L}2^{-|N^+(x)|}+\sum_{y\in\mathcal U}2^{-|N^-(y)|},
\]
and the two sums are equal when $(t-1)n$ is even, by the symmetry $x\mapsto(t-1)\mathbf 1-x$.

\begin{theorem}\label{thm:uniform}
There is an absolute constant $C_0$ such that the following holds. Let $n\ge2$ and $t$ be integers with
$3\le t\le n/(C_0\log^4n)$, and let $\bar m_t=\lfloor\log_2(2t^2)\rfloor+1$ be the least
integer with $2t^2<2^{\bar m_t}$. Then
\[
\alpha([t]^n)=(1+\varepsilon)\,2^{\mathfrak p}\,2^{\ell(t,n)}\exp\Bigl(\sum_{k=1}^{\bar m_t-1}T_k\Bigr),\qquad
|\varepsilon|\le e^{-n/3},
\]
where $\mathfrak p=0$ if $(t-1)n$ is even and $\mathfrak p=1$ if $(t-1)n$ is odd.
\end{theorem}

\begin{remark}\label{rem:C0}
The proof gives $C_0=3\cdot10^8$ (Section~\ref{sec:standing}) and
$|\varepsilon|\le2^{-n/2+24\log_2^2n+26\log_2n+13}$ (Sections~\ref{sec:proofs} and~\ref{sec:odd}). With
this value the range is non-empty only for $n\ge1.3\cdot10^{15}$, so the theorem is asymptotic in nature.
\end{remark}

When $(t-1)n$ is odd, that is, when $t$ is even and $n$ is odd, the two layers $L_m$ and $L_{m+1}$
both have the largest size, and the factor $2^{\mathfrak p}=2$ reflects the two corresponding \emph{ground
states}, the configurations in which all of $L_m$, or all of $L_{m+1}$, is occupied, as in Korshunov's
formula~\cite{Kor81} for odd $n$. The number of terms, $\bar m_t-1\le2\log_2t+1$, grows slowly with $t$.

The first term has an explicit form. Since $|N^+(x)|=n-\#\{i:x_i=t-1\}$ and
$|N^-(y)|=n-\#\{i:y_i=0\}$, we have $2^{-|N^+(x)|}=2^{-n}\prod_iw(x_i)$ with $w(t-1)=2$ and $w(j)=1$
for $j<t-1$, and similarly for $y$ with the weight $2$ on the value $0$. Summing over the elements of
rank $m-1$ and $m+1$ gives
\begin{equation}\label{eq:T1closed}
T_1=2^{-n}\,[z^{m-1}]\bigl(1+z+\dots+z^{t-2}+2z^{t-1}\bigr)^n+2^{-n}\,[z^{m+1}]\bigl(2+z+\dots+z^{t-1}\bigr)^n .
\end{equation}
For $t=3$ (so $m=n$) an element of rank $n-1$ with $k$ coordinates equal to $2$ has $k+1$ equal to $0$,
and~\eqref{eq:T1closed} becomes $2^{1-n}\sum_{0\le k<n/2}\binom n{2k+1}\binom{2k+1}k2^k$, the term $T_1$
of~\cite[Theorem~1.1]{JPS}; Jenssen, Park and Sarantis also show that $T_2=o(T_1)$
(see~\cite[Proposition~6.3(iv)]{JPS} and the proof of~\cite[Theorem~1.2]{JPS}). For fixed $t$,
a local limit theorem applied to~\eqref{eq:T1closed} gives the asymptotics of $T_1$ (Section~\ref{sec:T1}).

\begin{proposition}\label{prop:T1}
Fix $t\ge3$, let $F_t(z)=1+z+\dots+z^{t-2}+2z^{t-1}$ and $\bar a=(t-1)/2$, let $r$ be the unique
positive solution of $rF_t'(r)=\bar aF_t(r)$ (so $0<r<1$), and put
\[
\varrho_t=\frac{F_t(r)}{2r^{\bar a}}=\frac12\min_{z>0}z^{-\bar a}F_t(z),\qquad
\sigma_t^2=\frac{r^2F_t''(r)}{F_t(r)}+\bar a-\bar a^2 .
\]
Then $t/2<\varrho_t<(t+1)/2$ and, as $n\to\infty$,
\[
T_1=\bigl(1+O_t(n^{-1})\bigr)\,c_{t,n}\,n^{-1/2}\varrho_t^{\,n},\qquad
c_{t,n}=\begin{cases}2r/(\sqrt{2\pi}\,\sigma_t)&\text{if $(t-1)n$ is even,}\\
\sqrt r\,(1+r)/(\sqrt{2\pi}\,\sigma_t)&\text{if $(t-1)n$ is odd.}\end{cases}
\]
\end{proposition}

For $t=3$ we get $r=2^{-1/2}$, $\sigma_3^2=2\sqrt2/(1+2\sqrt2)$, $\varrho_3=(1+2\sqrt2)/2$ and
$c_{3,n}=((1+2\sqrt2)/(2\sqrt2\,\pi))^{1/2}\approx0.6564$; this is the asymptotics of $T_1$ in~\cite[Theorem~1.2 and its
proof]{JPS}. For $t=4,5,6$ one has $\varrho_t\approx2.4204,\ 2.9270,\ 3.4330$ and
$c_{t,n}\approx0.5407,\ 0.4560,\ 0.3931$ for even $(t-1)n$ ($0.5438$ and $0.3937$ for $t=4,6$ and odd $n$).
On the logarithmic scale Theorem~\ref{thm:uniform} gives the following.

\begin{corollary}\label{cor:uniform}
With $C_0$ as in Theorem~\ref{thm:uniform}, for all integers $n\ge2$ and $t$ with $3\le t\le n/(C_0\log^4n)$,
\[
2^{-n-2}\le\frac{\log_2\alpha([t]^n)}{\ell(t,n)}-1\le2^{-n/2+O(\log n)}.
\]
In particular $\log_2\alpha([t]^n)=\bigl(1+2^{-\Theta(n)}\bigr)\ell(t,n)$ uniformly in this range.
\end{corollary}

In particular, Theorem~\ref{thm:uniform} and Corollary~\ref{cor:uniform} cover $3\le t\le n/(\log n)^{C_1}$
for any fixed $C_1>4$ and $n\ge\exp(C_0^{1/(C_1-4)})$.

Falgas-Ravry, R\"aty and Tomon wrote that ``it might be reasonable to conjecture'' that their
lower bound is closer to optimal than their upper bound, ``that is,
$\log_2A(t,n)=(1+2^{-\Theta(n)})\cdot\alpha(t,n)$'', and that ``such a result, if true, is well
beyond the methods of our paper''~\cite[\S7]{FRT26}; here $A(t,n)$ and $\alpha(t,n)$ are their
notation for $\alpha([t]^n)$ and $\ell(t,n)$. For $t=2$ this follows from Korshunov's
theorem~\cite{Kor81}, and for $t=3$ from~\cite{JPS}. Corollary~\ref{cor:uniform} confirms this form for $3\le t\le n/(C_0\log^4n)$, so in
this range the lower bound mentioned in~\cite[\S6.2]{Par26} is optimal up to the constant in the
exponent.

The lower bound in Corollary~\ref{cor:uniform} is a routine variant of the argument
of~\cite[Claim~7.1]{FRT26}; it holds for all $t\ge3$ and $n\ge3$, with $2^{-n-1}$ in place of $2^{-n-2}$ when
$(t-1)n$ is even (Sections~\ref{sec:proofs} and~\ref{sec:odd}). For larger $t$, see
Section~\ref{sec:concl}.

The next corollary compares $T_1$ with the other terms and sharpens the upper bound in
Corollary~\ref{cor:uniform}. For $t=3$, Jenssen, Park and Sarantis proved that $T_1$ dominates and deduced the
asymptotics in (ii), with $1+o(1)$ in place of $1+O_t(n^{-1})$~\cite[Theorem~1.2]{JPS}.

\begin{corollary}\label{cor:T1dom}
With $C_0$, $\bar m_t$ and $\mathfrak p$ as in Theorem~\ref{thm:uniform}, let $n\ge2$ and $t$ be integers with
$3\le t\le n/(C_0\log^4n)$.
\begin{enumerate}[label=(\roman*),leftmargin=2.5em]
\item We have
\[
\sum_{k=2}^{\bar m_t-1}|T_k|\le2^{-n/(3t)}\,T_1\qquad\text{and}\qquad
\log_2\alpha([t]^n)=\ell(t,n)+\mathfrak p+(1+\delta)(\log_2e)\,T_1,\quad|\delta|\le2^{-n/(3t)}.
\]
\item For fixed $t$, with $c_{t,n}$ and $\varrho_t$ as in Proposition~\ref{prop:T1}, as $n\to\infty$,
\[
\log_2\alpha([t]^n)=\ell(t,n)+\mathfrak p+\bigl(1+O_t(n^{-1})\bigr)(\log_2e)\,c_{t,n}\,n^{-1/2}\varrho_t^{\,n}.
\]
\item We have
\[
\frac{\log_2\alpha([t]^n)}{\ell(t,n)}-1\le3tn\Bigl(\frac{\varrho_t}t\Bigr)^n\le3tn\,e^{n/t}\,2^{-n}.
\]
\end{enumerate}
\end{corollary}

Since $n/t\ge C_0\log^4n$, the error $2^{-n/(3t)}$ in (i) is smaller than any fixed power of $1/n$, uniformly
in the range. Since $T_1\to\infty$, the term $\mathfrak p$ matters for $\alpha([t]^n)$ but not for the asymptotics of
$\log_2\alpha([t]^n)-\ell(t,n)$. By (iii) and the lower bound in Corollary~\ref{cor:uniform}, if $t\to\infty$ with
$n$ inside the range, then $\log_2\alpha([t]^n)=\bigl(1+2^{-(1+o(1))n}\bigr)\ell(t,n)$, so the constant in the
exponent of the lower bound is then optimal. The corollary is proved in Section~\ref{sec:T1}.

\subsection{Two results of independent interest}
Two ingredients of the proof may be useful elsewhere. Write $\rho_j=\ell_{j+1}/\ell_j$. The
normalized matching property of $[t]^n$ (Section~\ref{sec:prelim}) gives $|N^+(B)|\ge\rho_j|B|$ for every $B\subseteq L_j$, with
equality for $B=\emptyset$ and $B=L_j$. The first result says that between these extremes the excess
is of order $\min\{|B|,\ell_j-|B|\}/(tn)$, uniformly in $t$.

\begin{theorem}\label{thm:isointro}
There are absolute constants $c,C>0$ such that the following holds. Let $t\ge3$, $n\ge C(1+\log t)$
and $|j-(t-1)n/2|\le t$. Then every $B\subseteq L_j$ satisfies
\[
|N^+(B)|\ge\rho_j|B|+\frac{c\,\min\{|B|,\ \ell_j-|B|\}}{tn}.
\]
\end{theorem}

The order $1/(tn)$ is best possible. For $B=\{x\in L_j:x_1\ge v\}$ with $1\le v\le\min\{j,t-1\}$ we have
$N^+(B)=\{y\in L_{j+1}:y_1\ge v\}$, so the excess is $\ell_j\sum_{w\ge v}\varpi_w(r_w-\rho_j)$, where
$\varpi_w$ is the proportion of $L_j$ with $x_1=w$ and $r_w$ is the ratio of the slices $y_1=w$ of
$L_{j+1}$ and $x_1=w$ of $L_j$. By Lemma~\ref{lem:SLC}(ii), every $\varpi_w$ is $(1+O(1/n))/t$ and every
$r_w$ lies within $O(1/(tn))$ of $1$, hence of $\rho_j$; with $v$ near $t/2$ this gives $|B|\approx\ell_j/2$
and an excess $O(\ell_j/(tn))$.

The second result concerns a flow of Falgas-Ravry, R\"aty and Tomon. A \emph{normalized matching
flow} from $L_k$ to $L_{k+1}$ is a nonnegative weighting $f$ of the edges with $\sum_{y}f(x,y)=1$ for every
$x\in L_k$ and $\sum_xf(x,y)=\ell_k/\ell_{k+1}$ for every $y\in L_{k+1}$ (a scaled normalized matching
flow, SNMF, in~\cite[\S4.1]{FRT26}). Such flows exist by Kleitman's lemma~\cite{Kle74} and the normalized
matching property of $[t]^n$~\cite{And68}. Harper~\cite{Har74} built them on products of chains one
coordinate at a time, and Falgas-Ravry, R\"aty and Tomon~\cite[\S4.2]{FRT26} averaged his construction
over all orders of the coordinates, obtaining a flow $f^*$ with $f^*=O(\log n/n)$ near the middle for
$n$ sufficiently large~\cite[Lemma~4.7]{FRT26}. We show that the weights of $f^*$ are also bounded below by order $1/(tn)$, with both bounds
uniform in $t$.

\begin{theorem}\label{thm:flowintro}
There are absolute constants $c,C>0$ and $n_0$ such that the following holds. Let $t\ge3$ and
$n\ge n_0$. For every $k$ with $(t-1)n/2-t\le k<(t-1)n/2$, every edge $(x,y)$ between $L_k$ and
$L_{k+1}$ satisfies
\[
\frac{c}{tn}\le f^*(x,y)\le\frac{C\log n}n .
\]
\end{theorem}
Theorems~\ref{thm:iso} and~\ref{thm:flow} state explicit values of these constants.

\subsection{Overview of the proof}\label{sec:ideas}
We follow the plan of Sapozhenko~\cite{Sap89}, in the form developed by Jenssen, Malekshahian and
Park~\cite{JMP26} for $t=2$ and by Jenssen, Park and Sarantis~\cite{JPS} for $t=3$. The first step
shows that almost every antichain lies in the three central layers $L_{m-1}\cup L_m\cup L_{m+1}$ (four
when $(t-1)n$ is odd). It works one layer at a time, with a graph container lemma for the bipartite
graph between two consecutive layers and the embedding trick of Hamm and Kahn~\cite{HK19}. The second
step writes the antichains of the central layers as a polymer model and evaluates it with the cluster
expansion, which produces the terms $T_k$; for even $(t-1)n$ it follows~\cite[\S6]{JPS} with little
change. For $t\ge4$ the first step breaks in three places, and the odd case needs one more input. We
describe the four new ingredients in turn, each next to the earlier idea it extends;
Table~\ref{tab:ideas} summarizes them.

\emph{Idea 1: a container lemma for weightings.} The container lemma of~\cite[Lemma~4.1]{JPS}
assumes a local degree condition~\cite[condition~(15)]{JPS}: in the bipartite graph between $L_k$ and $L_{k+1}$ below the middle,
every $x\in L_k$ has at least as many neighbors as each of its neighbors $y\in L_{k+1}$. This holds
in $[3]^n$ but not in $[4]^n$: in $[4]^4$ the element $(3,1,1,0)$ has three upper covers, while its upper
cover $(3,1,1,1)$ has four lower covers. Jenssen, Park and Sarantis use the condition
in~\cite[Propositions~4.3 and~4.8]{JPS}, through the weighting $f(x,y)=1/d(x)$, whose rows sum to $1$ and whose
columns sum to at most $1$. On the logarithmic scale, Pohoata and Zakharov~\cite[Lemmas~2.1
and~2.2]{PZ24} used a weighting with row sums $1$ (described below), and Falgas-Ravry, R\"aty and
Tomon used normalized matching flows, through regular chain covers, for
supersaturation~\cite[\S\S4--5]{FRT26}. Lemma~\ref{lem:container} shows that the
argument of~\cite{JPS} runs with any weighting $f$ with row sums $1$, column sums in $[\lambda,\rho]$ and
weights in $[c/d,C/d]$. The point is the computation of~\cite[Proposition~4.3]{JPS}, run with $f$ in
place of $1/d(x)$. Let $\Sigma$ be a bipartite graph on $X\cup Y$ with maximum degree $d$ and such a
weighting $f$. For $A\subseteq X$ with closure $[A]=\{x\in X:N(x)\subseteq N(A)\}$, put
$a=|[A]|$, $g=|N(A)|$ and let $\varkappa$ be the number of edges between $N(A)$ and $X\setminus[A]$.
Since $N([A])=N(A)$ and the rows sum to $1$,
\[
a=\sum_{x\in[A]}\sum_{y\sim x}f(x,y)=\sum_{y\in N(A)}\Bigl(\sum_{x\sim y}f(x,y)-\sum_{x\sim y,\ x\notin[A]}f(x,y)\Bigr)\le\rho g-\frac cd\,\varkappa ,
\]
so few edges leave the closure when $\tau=\rho g-a$ is small. This uses only that rows equal $1$,
columns are at most $\rho$ and weights are at least $c/d$. Under mild regularity assumptions (degrees
comparable to $d$, codegrees at most $1$, connectivity, $d$ large and $\lambda$ bounded below) the
conclusion is that of~\cite[Lemma~4.1]{JPS}, and the only cost of a non-constant weighting is a factor
$C/c$ in the lower bound required of $d$ ((H1) in Lemma~\ref{lem:container}).

Between $L_k$ and $L_{k+1}$ with $k<M$ the lemma is applied with $\rho=1$, so
column sums at most $1$ suffice there. Phase duality (Idea~4) applies it to the reversed graph, from
$L_{k+1}$ to $L_k$, with rows $1$ and columns at most $\rho_k=\ell_{k+1}/\ell_k$; summing over all edges
gives $\ell_{k+1}\le\rho_k\ell_k=\ell_{k+1}$, so all its columns equal $\rho_k$, and it is the reversal of
a normalized matching flow (Section~\ref{sec:reversal}). So we need a normalized matching flow with
comparable weights. The weighting of Pohoata and Zakharov gives the edge $(x,x+e_i)$ the weight
$\omega_{x_i}/\sum_j\omega_{x_j}$, where $\omega_v=(v+1)(t-1-v)$~\cite[Lemma~2.2]{PZ24}. Its column sums are at
most $1$ for $k\le M-(t+1)/2$~\cite[proof of Lemma~2.2, (2.5)]{PZ24}; nearer the middle they are only
known to be at most $1+O(1/n)$, an excess of larger order than the gain $c/(tn)$ of
Theorem~\ref{thm:isointro}. Its weights between central layers range from about $4/(tn)$, at $x$ with one
coordinate $0$ and all others near $(t-1)/2$, to about $t/(2n)$, at $x$ with about $n/2$ coordinates
equal to $0$, about $n/2$ equal to $t-1$, and one near $(t-1)/2$. So for this weighting $C/c=\Theta(t^2)$,
and (H1) would need $t^2\log^3n\ll n$; for the averaged Harper flow, $C/c=O(t\log n)$ (Idea~2).

\emph{Idea 2: a lower bound for the averaged Harper flow.} In Harper's construction~\cite{Har74} the
coordinates are added one at a time, and the unit of flow leaving a vertex is split between moving the
new coordinate and moving an old one, with shares that make the column sums exact. Falgas-Ravry,
R\"aty and Tomon averaged over the orders of the coordinates, solved Harper's equations for the shares
in closed form (Lemma~\ref{lem:harperclosed}), and proved $f^*=O(\log n/n)$. What is new is the lower
bound of Theorem~\ref{thm:flowintro}. By the closed
formula, each share is a second-order quantity: a weighted sum of the log-concavity defects
$\log(p_i^2/(p_{i-1}p_{i+1}))$ of the layer sizes $p_i$ of the previous stage over a window of $t+1$
ranks, which we bound from both sides (Lemma~\ref{lem:Hshares}). A local limit estimate in the moderate
deviation range, with constants independent of $t$ (Lemma~\ref{lem:SLCT}), pins down the defects at
typical stages, and, as in~\cite[Lemma~4.7]{FRT26}, concentration of the prefix sums of a random order
shows that most stages are typical. To first order the share for raising a coordinate of value $j$ is
proportional to $(j+1)(t-1-j)$, the Pohoata--Zakharov coefficient. The smallest weights of the
Pohoata--Zakharov weighting are of order $1/(tn)$ (Remark~\ref{rem:PZ}), and we expect the lower bound to be of the right order for this flow. With this flow $C/c=O(t\log n)$, and
this ratio determines $C_0$ (Lemma~\ref{lem:range}(iii)).

\emph{Idea 3: isoperimetry with gain $1/(tn)$.} Hypothesis (H2) of the container lemma requires
$\tau_A\ge|N^+(A)|\log^3n/(\varepsilon_0n^2)$ for an absolute constant $\varepsilon_0$. For $t=3$ this
follows from the layer ratio $\rho_k\ge1+\Omega(1/n)$. In general the layer ratio near the middle is
only $1+\Theta(1/(t^2n))$, which would restrict the argument to $t\ll(n/\log^3n)^{1/2}$. The
Clements--Lindstr\"om theorem~\cite{CL69} reduces vertex isoperimetry in a layer to initial segments of
the lexicographic order. Jenssen, Park and Sarantis turned this into expansion estimates for fixed
$t$~\cite[\S3]{JPS}, and in~\cite[Lemma~A.5]{JPS} proved that for $t\ge4$ and odd
$(t-1)n$ every set of at most half of one of the two middle layers expands into the other by a factor
$1+c/(t^2n)$, with an unspecified absolute constant $c$. Theorem~\ref{thm:isointro} gains a factor $t$, with
constants independent of $t$, for all $|j-M|\le t$ (when $n\ge C(1+\log t)$). Slicing an initial segment by the first coordinate,
its excess over $\rho_j|B|$ is $\ell_j\Phi(|B|/\ell_j)$, where $\Phi$ is concave, $\Phi(0)=\Phi(1)=0$, and
$\Phi'$ is the slice ratio minus its mean. A strong log-concavity estimate uniform in $t$
(Lemma~\ref{lem:SLC}(iii)) shows that consecutive slice ratios differ by at least $9/(t^2n)$; the $t$
slices have nearly equal sizes, so the $t$ increments add up to $\Phi(\frac12)=\Omega(1/(tn))$. Consequently, for $M-t\le k<M$,
every $A\subseteq L_k$ whose closure is at most half the layer has $\tau_A\ge c|[A]|/(tn)$
(see~\eqref{eq:tAiso}), which is enough for (H2) when $t\log^3n\ll n$. For the hypercube, stability versions of vertex
isoperimetry~\cite{KL20,PR20} describe the sets whose vertex boundary is close to the minimum;
Theorem~\ref{thm:isointro} instead bounds from below, for all sets in a central layer, the excess over
the layer ratio.

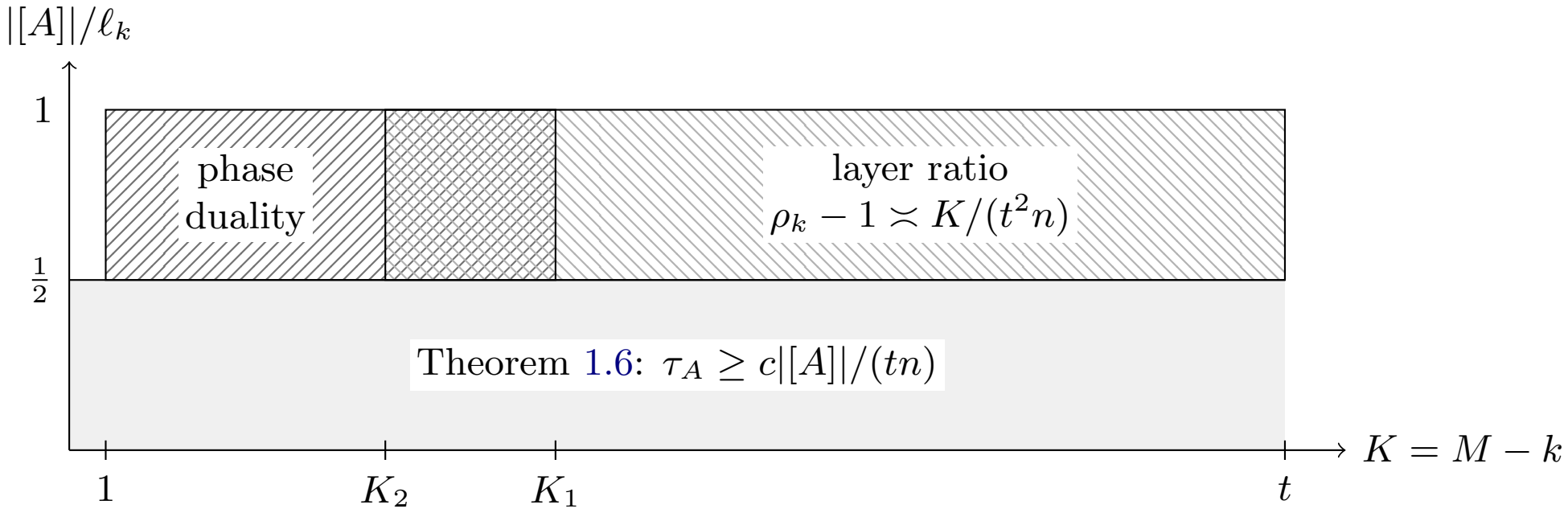
\begin{figure}[ht]
\centering
\begin{tikzpicture}[x=1cm,y=1cm,font=\footnotesize]
\fill[gray!12] (0,0) rectangle (10,1.4);
\fill[pattern=north east lines,pattern color=black!55] (0.3,1.4) rectangle (4,2.8);
\fill[pattern=north west lines,pattern color=black!30] (2.6,1.4) rectangle (10,2.8);
\draw (0.3,1.4) rectangle (4,2.8);
\draw (2.6,1.4) rectangle (10,2.8);
\node[fill=white,inner sep=1.5pt] at (5,0.7) {Theorem~\ref{thm:isointro}: $\tau_A\ge c|[A]|/(tn)$};
\node[fill=white,inner sep=1.5pt,align=center] at (1.45,2.1) {phase\\ duality};
\node[fill=white,inner sep=1.5pt,align=center] at (7,2.1) {layer ratio\\ $\rho_k-1\asymp K/(t^2n)$};
\draw[->] (0,0) -- (10.5,0) node[right] {$K=M-k$};
\draw[->] (0,0) -- (0,3.2) node[above] {$|[A]|/\ell_k$};
\draw (0,1.4) node[left] {$\tfrac12$} -- (10,1.4);
\node[left] at (0,2.8) {$1$};
\foreach \x/\l in {0.3/$1$,2.6/$K_2$,4/$K_1$,10/$t$} \draw (\x,.08)--(\x,-.08) node[below]{\l};
\end{tikzpicture}
\caption{Schematic, not to scale. A 2-linked $A\subseteq L_k$, $M-t\le k<M$, with $|[A]|\le\ell_k/2$ is
handled by Theorem~\ref{thm:isointro} for every $K$. Near-full sets are handled by phase duality for
$K\le K_1\asymp t/\log n$ (Lemma~\ref{lem:dualgas}), and by the layer ratio for $K\gg K_2\asymp t^2\log^3n/n$.
The overlap (cross-hatched) is non-empty when $t\log^4n\ll n$, which is Lemma~\ref{lem:range}(iv). If $t/\log n$ is
below a suitable constant, then $K_1<1$ and the layer ratio covers all $K\ge1$. The case $K=\frac12$, which occurs when $(t-1)n$ is
odd, is treated in Section~\ref{sec:odd}.}\label{fig:regimes}
\end{figure}

\emph{Idea 4: phase duality for near-full sets.} When the closure of $A\subseteq L_k$ is larger than half
the layer, Theorem~\ref{thm:isointro} gives only $\tau_A\gtrsim(\ell_k-|[A]|)/(tn)$, which can be tiny, and the
layer ratio gives $\tau_A\ge(\rho_k-1)|[A]|$, which is of order $(M-k)|[A]|/(t^2n)$. Such near-full sets
are perturbations of the other ground state, in which all of $L_k$ is occupied. Describing them from
the other side is a standard device: it is the exchange of sides for 2-linked sets with large closure in
Sapozhenko's argument (see~\cite{Gal19}); it appears in the work of Korshunov and
Sapozhenko~\cite{KS83} and, with containers around the two phases, of Galvin~\cite{Gal11} on the
hypercube, and as a polymer gas on the other side in the work of Jenssen and Perkins~\cite{JP20} and
in~\cite[\S7]{JMP26}. In all of these the two sides have the same size. Here they do not:
Lemma~\ref{lem:D1} bounds the total weight of the near-full sets in $L_k$ by $2^{-(\ell_{k+1}-\ell_k)}$
times the partition function of a polymer gas in $L_{k+1}$ in which the roles of the two layers are
exchanged. We call this \emph{phase duality}. The dual gas lives in the reversed graph, whose column sums
are $\rho_k=\ell_{k+1}/\ell_k>1$, so Idea~1 is needed with $\rho>1$; reversing $f^*$ gives the weighting
(Section~\ref{sec:reversal}). The excess $\rho_k-1$ is of order $(M-k)/(t^2n)$, and the dual gas is
controlled for $M-k\le K_1$, where $K_1\asymp t/\log n$ (Lemma~\ref{lem:dualgas}). Further from the middle the layer
ratio alone is large enough, and the two ranges overlap when $t\log^4n\ll n$
(Figure~\ref{fig:regimes}).

\emph{Odd $(t-1)n$.} There are two ground states, $L_m$ and $L_{m+1}$. We follow the
two-ground-state scheme of~\cite[\S7]{JMP26} for Dedekind's problem with odd $n$ (see also~\cite{BGL21}
for the two middle layers of the Boolean lattice): every antichain of the four central layers is close
to one of the ground states (Lemma~\ref{lem:cover}), so their number is twice a one-phase partition
function minus terms for configurations that mix the phases. The expansion in one phase and the bounds
on the mixed terms (Lemmas~\ref{lem:KPodd}, \ref{lem:XiW} and~\ref{lem:coex}) rest on
Theorem~\ref{thm:isointro} between the two middle layers, the input anticipated in~\cite[Appendix~A]{JPS};
this input and the uniformity in $t$ are what is new here.

\emph{Where $\log^4n$ comes from.} The range $t\le n/(C_0\log^4n)$ comes from two places. Hypothesis
(H1), $(C/(c\lambda))\log^3n\le\varepsilon_0n$, holds for $f^*$ when $t\log^4n\ll n$, since
$C/c=O(t\log n)$; this is Lemma~\ref{lem:range}(iii). The overlap of the two ranges in Idea~4 also needs
$t\log^4n\ll n$; this is Lemma~\ref{lem:range}(iv). A normalized matching flow with weights of order $1/n$ would
remove the first obstruction but not the second (Section~\ref{sec:concl}).

\begin{table}[ht]
\centering\footnotesize
\caption{Obstacles for $t\ge4$ and how they are overcome.}\label{tab:ideas}
\begin{tabular}{@{}p{3.3cm}p{4.1cm}p{4.6cm}l@{}}
\toprule
Obstacle & Prior tool & Replacement & Where\\
\midrule
\raggedright local degree condition fails & \raggedright weights $1/d(x)$~\cite{JPS}; fractional weightings for $\log\alpha$~\cite{FRT26,PZ24} & \raggedright weighting with rows $1$, columns $\le1$ (exact normalized matching flow for the dual), comparable weights & Lemma~\ref{lem:container}\\
\raggedright container lemma needs comparable weights & \raggedright averaged Harper flow, upper bound $O(\log n/n)$~\cite{FRT26} & \raggedright lower bound of order $1/(tn)$ & Theorem~\ref{thm:flowintro}\\
\raggedright layer ratio only $1+\Theta(1/(t^2n))$ & \raggedright Clements--Lindstr\"om~\cite{CL69}; gain $c/(t^2n)$~\cite[Lemma~A.5]{JPS} & \raggedright gain of order $1/(tn)$, uniform in $t$ & Theorem~\ref{thm:isointro}\\
\raggedright near-full sets & \raggedright exchange of sides, equal sides~\cite{Gal11,Gal19,JP20,KS83} & \raggedright phase duality across unequal layers, column sums $\rho>1$ & Section~\ref{sec:neardual}\\
\raggedright two ground states (odd $(t-1)n$) & \raggedright two-phase scheme for odd $n$, $t=2$~\cite[\S7]{JMP26} & \raggedright same scheme, with Theorem~\ref{thm:isointro} between $L_m$ and $L_{m+1}$ & Section~\ref{sec:odd}\\
\bottomrule
\end{tabular}
\end{table}

\subsection{Organization}
Section~\ref{sec:prelim} collects notation, polymer models and the facts from~\cite{JPS} that we use.
Sections~\ref{sec:iso} and~\ref{sec:flow} prove Theorems~\ref{thm:isointro} and~\ref{thm:flowintro}, in the explicit forms of Theorems~\ref{thm:iso} and~\ref{thm:flow}.
Section~\ref{sec:container} proves the weighted container lemma, and Section~\ref{sec:neardual} treats
near-full sets and collects the consequences of the range of Theorem~\ref{thm:uniform} (Lemma~\ref{lem:range}). Section~\ref{sec:reduce} reduces the count to the
central layers, and Section~\ref{sec:central} carries out the cluster expansion and proves
Theorem~\ref{thm:uniform} and Corollaries~\ref{cor:uniform} and~\ref{cor:T1dom} (odd $(t-1)n$ in Section~\ref{sec:odd}).
Section~\ref{sec:concl} discusses open questions. Appendix~\ref{app:approx} proves the approximation
step of the container lemma for weighted graphs, and Appendix~\ref{sec:checks} describes the computations.

\section{Preliminaries}\label{sec:prelim}

\subsection{Notation}
We write $\log$ for the natural logarithm and $\log_2$ for the logarithm to base $2$, and
$\log^kn=(\log n)^k$, $\log_2^kn=(\log_2n)^k$. We write $A\ll B$ if $A\le\epsilon_*B$ for a sufficiently
small absolute constant $\epsilon_*>0$, and $A\gg B$ if $B\ll A$. As in the introduction, for
$v\in[t]^n$, $N^+(v)$ and $N^-(v)$ denote the sets of upper and lower covers of $v$; the up-degree of
$v$ is $|N^+(v)|=n-|\{i:v_i=t-1\}|$ and its down-degree is $|N^-(v)|=|\{i:v_i>0\}|$. For a set $S$ we
write $N^{\pm}(S)=\bigcup_{v\in S}N^{\pm}(v)$. A set is \emph{2-linked} if it is non-empty and connected in the
square of the Hasse diagram. We write $L_{[a,b]}=L_a\cup\dots\cup L_b$ and
$L_{>T}=\bigcup_{j>T}L_j$, and $L_j(n)$ when the dimension must be shown. For $\mathcal X\subseteq[t]^n$ and
$P\subseteq[t]^n$ we write $P^{\mathcal X}$ for the set of elements of $P$ that lie below no element of $\mathcal X$; in
particular $L^{\mathcal X}_j=(L_j)^{\mathcal X}$ and $L^{\mathcal X}_{[a,b]}=(L_{[a,b]})^{\mathcal X}$. We write $M=(t-1)n/2$, $\ell_j=|L_j|$ and
$\rho_j=\ell_{j+1}/\ell_j$, and $c_{t-1}(x)$ for the number of coordinates of $x$ equal to $t-1$. With
$\mathbf 1=(1,\dots,1)$, the map $x\mapsto(t-1)\mathbf 1-x$ is an order-reversing bijection that sends
$L_j$ to $L_{(t-1)n-j}$ and exchanges $N^+$ and $N^-$; we call it the \emph{mirror} and denote it by $\iota$. In particular
$\ell_{M+j}=\ell_{M-j}$. For $A\subseteq L_j$ the \emph{closure} of $A$ is
$[A]=\{x\in L_j:N^+(x)\subseteq N^+(A)\}$; in a bipartite graph with parts $X$ and $Y$ the closure of
$A\subseteq X$ is defined in the same way, with $N$ in place of $N^+$.

The sequence $(\ell_j)$ is the coefficient sequence of $(1+z+\dots+z^{t-1})^n$, so it is positive for
$0\le j\le(t-1)n$, symmetric and log-concave (see~\cite{And68,And87}). Hence it is unimodal: $\ell_j\le\ell_{j+1}$ for every
$j<M$ (for $j=M-\frac12$ this is the equality $\ell_{M-1/2}=\ell_{M+1/2}$ given by symmetry). So
$\rho_j\ge1$ for $j<M$, and the largest layer is a middle one: $\ell(t,n)=\ell_m$ with
$m=\lfloor M\rfloor$ (for the asymptotics of $\ell(t,n)$ see~\cite{And67}). Moreover $[t]^n$ has the \emph{normalized matching property}:
$|N^+(S)|/\ell_{j+1}\ge|S|/\ell_j$ for every $S\subseteq L_j$; see~\cite{And68}, \cite{And87}, \cite[\S3]{JPS} and~\cite{Har74}.
Normalized matching flows from $L_j$ to $L_{j+1}$ (rows summing to $1$, columns to $\ell_j/\ell_{j+1}$)
were defined in Section~\ref{sec:intro}. By a theorem of
Kleitman~\cite{Kle74}, two consecutive layers of a graded poset have the normalized matching property
if and only if such a flow exists. We use only the easy direction: if $f$ is such a flow, then
$|S|=\sum_{x\in S}\sum_yf(x,y)\le\sum_{y\in N^+(S)}\sum_xf(x,y)=|N^+(S)|\,\ell_j/\ell_{j+1}$. The flows
of Section~\ref{sec:flow} are built by induction on the dimension, using only the log-concavity of the
layer sizes, so, as observed by Harper~\cite{Har74}, they give another proof of the normalized
matching property of $[t]^n$.

\subsection{Polymer models}\label{sec:polymer}
We use the setting of~\cite[\S2.2]{JPS}. A polymer model consists of a finite set of polymers with
weights $w(A)$ and a symmetric compatibility relation, under which (in all the models below) every polymer is incompatible with
itself; its partition function $\Xi$ is the sum, over
all families of pairwise compatible polymers, of the product of their weights. A \emph{cluster}
$\Gamma$ is an ordered tuple of polymers whose incompatibility graph is connected. We write
$w(\Gamma)=\phi(\Gamma)\prod_{A\in\Gamma}w(A)$, where for $\Gamma=(A_1,\dots,A_k)$ the Ursell function is
$\phi(\Gamma)=\frac1{k!}\sum_H(-1)^{|E(H)|}$, the sum over the connected spanning subgraphs $H$ of the
incompatibility graph of $\Gamma$ (see~\cite[\S2.2]{JPS}), and $\|\Gamma\|$
for the total number of vertices of the polymers of $\Gamma$, counted with multiplicity. The cluster
expansion is the formal identity $\log\Xi=\sum_\Gamma w(\Gamma)$. By the Koteck\'y--Preiss
criterion~\cite{KP86} (in the form of~\cite[Theorem~2.2]{JPS}), if there are functions $\eta,\theta\ge0$ on polymers that satisfy the
\emph{Koteck\'y--Preiss condition}
\[
\sum_{A'\not\sim A}|w(A')|\,e^{\eta(A')+\theta(A')}\le\eta(A)\qquad\text{for every polymer }A,
\]
then the cluster expansion converges absolutely, and
$\sum_{\Gamma\not\sim A}|w(\Gamma)|e^{\theta(\Gamma)}\le\eta(A)$ for every polymer $A$, where
$\theta(\Gamma)=\sum_{A'\in\Gamma}\theta(A')$ and $\Gamma\not\sim A$ means that some polymer of
$\Gamma$ is incompatible with $A$.

If the cluster expansion converges absolutely, then $\Xi=\exp\bigl(\sum_\Gamma w(\Gamma)\bigr)$ as
numbers, and not only as formal series. Indeed, replace each weight $w(A)$ by $q^{|A|}w(A)$. For
$|q|\le1$ the series $F(q)=\sum_\Gamma w(\Gamma)q^{\|\Gamma\|}$ is dominated by
$\sum_\Gamma|w(\Gamma)|$, so it converges uniformly on the closed unit disc; hence $F$ is continuous
there and analytic inside. The partition function $\Xi(q)$ is a polynomial with $\Xi(0)=1$, and the
formal identity gives $\Xi(q)=e^{F(q)}$ for small $|q|$. By analytic continuation this
holds for $|q|<1$, and by continuity at $q=1$. In particular $\Xi>0$ and
$\log\Xi=\sum_\Gamma w(\Gamma)$.

\subsection{Structure of the layers}
The following fact is used throughout, both to identify the different notions of linkedness and to
bound codegrees.

\begin{lemma}\label{lem:link}
Let $x\ne y$ lie in the same layer of $[t]^n$. The following are equivalent: (i) $x$ and $y$ have a
common upper cover; (ii) $x$ and $y$ have a common lower cover; (iii) $y=x+e_i-e_j$ for some
$i\ne j$. The common cover in (i), and the one in (ii), is then unique. Consequently, for subsets of
one layer of $[t]^n$, being 2-linked in the Hasse diagram, being 2-linked through the layer above,
and being 2-linked through the layer below are the same. Inside $L^{\mathcal X}$, for any $\mathcal X$, two elements of
one layer with a common lower cover also have their common upper cover in $L^{\mathcal X}$; so being 2-linked
in the Hasse diagram of $L^{\mathcal X}$ is the same as being 2-linked through the layer above.
\end{lemma}

\begin{proof}
If $z$ covers both $x$ and $y$, then $z=x+e_i=y+e_j$ with $i\ne j$ because $x\ne y$, so
$y=x+e_i-e_j$. Conversely, if $y=x+e_i-e_j$ then $x_i=y_i-1\le t-2$ and $y_j=x_j-1\le t-2$, so
$x+e_i=y+e_j$ is a common upper cover; and $x_j=y_j+1\ge1$, $y_i=x_i+1\ge1$, so $x-e_j=y-e_i$ is a
common lower cover. The argument for (ii)$\Rightarrow$(iii) is symmetric. The common cover is
$x\vee y$ in (i) and $x\wedge y$ in (ii), hence unique. For the last claim, if $x,y\in L^{\mathcal X}$ then
$x\vee y\in L^{\mathcal X}$, since an element of $\mathcal X$ above $x\vee y$ would lie above $x$. The lower cover
$x\wedge y$ need not lie in $L^{\mathcal X}$, which is why this statement is one-sided.
\end{proof}

In particular, two distinct elements of a layer have at most one common neighbor in each adjacent
layer. The next lemma is the identity that turns counting antichains into a polymer model. For
$t=3$ it is~\cite[Lemma~5.4]{JPS}, and their proof, given below, does not use $t=3$.

\begin{lemma}[{cf.~\cite[Lemma~5.4]{JPS}}]\label{lem:poly}
Let $2\le T\le(t-1)n+1$, let $\mathcal X\subseteq L_{>T}$, and give each 2-linked $A\subseteq L^{\mathcal X}_{T-1}$ the weight
$w(A)=2^{|\inter(A)|-|N^+(A)|}$, where $\inter(A)=\{v\in L_{T-2}:N^+(v)\subseteq A\}$. Let $\Xi_{\mathcal X}$ be
the partition function of the polymer model whose polymers are these sets, two polymers being
compatible when their union is not 2-linked. Then $2^{|L^{\mathcal X}_T|}\,\Xi_{\mathcal X}=\alpha(L^{\mathcal X}_{[T-2,T]})$.
\end{lemma}

\begin{proof}
For an antichain $I$ of $L^{\mathcal X}_{[T-2,T]}$, write $I=\mathcal C\cup A'\cup D$ by layers and put
$A=A'\cup N^+(\mathcal C)$. First, $\inter(A)\subseteq L^{\mathcal X}$: if $v\in L_{T-2}$ lies below some element of
$\mathcal X$, so does one of its upper covers, which is then not in $A$. Now $\mathcal C\subseteq\inter(A)$,
$A'=A\setminus N^+(\mathcal C)$ because elements of $A'$ are not above $\mathcal C$, and
$D\subseteq L^{\mathcal X}_T\setminus N^+(A)$. Conversely, any $A\subseteq L^{\mathcal X}_{T-1}$, any $\mathcal C\subseteq\inter(A)$
and any $D\subseteq L^{\mathcal X}_T\setminus N^+(A)$ give the antichain $\mathcal C\cup(A\setminus N^+(\mathcal C))\cup D$, and the
two maps are inverse to each other. Hence, since
$N^+(A)\subseteq L^{\mathcal X}_T$ (upper covers of elements of $L^{\mathcal X}$ lie in $L^{\mathcal X}$),
$\alpha(L^{\mathcal X}_{[T-2,T]})=\sum_A2^{|\inter(A)|}2^{|L^{\mathcal X}_T|-|N^+(A)|}$.

Let $A_1,\dots,A_r$ be the 2-linked components of $A$. By Lemma~\ref{lem:link}, an element of $L_T$
covering two components, or an element of $L_{T-2}$ covered by both, would give two of their elements
a common upper cover in $L^{\mathcal X}$, and the components would be linked. Hence $N^+(A)$ and $\inter(A)$ are
the disjoint unions of the sets $N^+(A_i)$ and $\inter(A_i)$, the summand equals
$2^{|L^{\mathcal X}_T|}\prod_iw(A_i)$, and summing over $A$ is summing over compatible families of polymers.
\end{proof}

\subsection{What we take from Jenssen, Park and Sarantis}\label{sec:jps}
The architecture of the proof is that of~\cite{JPS}, and several steps are adaptations of theirs.
\begin{itemize}[leftmargin=2em]
\item The polymer identity (Lemma~\ref{lem:poly}) is~\cite[Lemma~5.4]{JPS}, and the identity for the
central layers~\eqref{eq:centralid} is, for $t=3$,~\cite[Lemma~6.1]{JPS}.
\item The embedding of the lower layers (Lemma~\ref{lem:embed}) is the embedding trick of Hamm and
Kahn~\cite{HK19}, in the form of~\cite[Claim~5.3]{JPS}.
\item The reduction from three layers to two (Lemma~\ref{lem:reduce}) follows~\cite[\S5]{JPS}, and the
cluster expansion in the central layers for even $(t-1)n$ follows~\cite[\S6]{JPS}.
\item The approximation step of the container lemma (Appendix~\ref{app:approx}) is Sapozhenko's
argument as in~\cite[Appendix~B]{JPS} and~\cite[\S\S5.3--5.4]{Gal19}, rewritten for weighted graphs.
\item The Clements--Lindstr\"om theorem is used in the form of~\cite[Proposition~3.4]{JPS}
(Lemma~\ref{lem:CL}).
\end{itemize}
Their three-layer container lemma is replaced by Lemma~\ref{lem:threeL}. We also use the classical
bound that in a graph of maximum degree $D$ at most $(eD)^{k-1}$ connected sets of size $k$ contain a
given vertex (see~\cite[Lemma~5.6]{JPS} and the references there). In $[t]^n$ this bound takes the
following form. Two elements of one layer of
$[t]^n$ at distance $2$ differ by $e_i-e_j$, so in the square of the Hasse diagram restricted to a
layer every vertex has degree at most $n^2$; an element of $L_{M-1}$ has at most $n^2$ further
elements of $L_{M+1}$ at distance $2$, and conversely. So at most $(4en^2)^{k-1}$ 2-linked subsets of
$L_{M-1}\cup L_{M+1}$, or of a single layer, of size $k$ contain a given vertex.

The new ingredients and their precedents are summarized in Table~\ref{tab:ideas} and discussed in
Section~\ref{sec:ideas}.

\section{Isoperimetry in the central layers}\label{sec:iso}

In this section we prove Theorem~\ref{thm:isointro} in the following explicit form (it implies
Theorem~\ref{thm:isointro} with $c=1.89$ and $C=501$, as $501(1+\log t)\ge501+150\log t$), and collect the
other estimates on layer sizes and expansion that we need.

\begin{theorem}[explicit form of Theorem~\ref{thm:isointro}]\label{thm:iso}
Let $t\ge3$, $n\ge501+150\log t$ and $|j-(t-1)n/2|\le t$. Then every $B\subseteq L_j$ satisfies
\[
|N^+(B)|\ge\rho_j|B|+\frac{1.89\,\min\{|B|,\ \ell_j-|B|\}}{tn}.
\]
\end{theorem}

Here $M=(t-1)n/2$ need not be an integer. Since the mirror maps $L_j$ to $L_{(t-1)n-j}$ and
$|(t-1)n-j-M|=|j-M|$, Theorem~\ref{thm:iso} is equivalent to the following statement for lower
covers: under its hypotheses, every $B\subseteq L_j$ satisfies
\begin{equation}\label{eq:isodown}
|N^-(B)|\ge\frac{\ell_{j-1}}{\ell_j}|B|+\frac{1.89\,\min\{|B|,\ \ell_j-|B|\}}{tn}.
\end{equation}
Let $t\ge3$, $n\ge501+150\log t$, $|k-M|\le t$, $A\subseteq L_k$,
$a=|[A]|$ (the closure of Section~\ref{sec:prelim}) and $g=|N^+(A)|$. Since $N^+([A])=N^+(A)$, Theorem~\ref{thm:iso} applied to $[A]$ gives
\begin{equation}\label{eq:tAiso}
\tau_A=g-a\ge(\rho_k-1)\,a+\frac{1.89\,\min\{a,\ \ell_k-a\}}{tn}.
\end{equation}
For $k<M$ the first term is nonnegative, since $\rho_k\ge1$ (Section~\ref{sec:prelim}), so $\tau_A\ge1.89a/(tn)$ when $a\le\ell_k/2$. The layer
ratio alone gives only $\tau_A\ge(\rho_k-1)a$, which is of order $a/(t^2n)$ near the middle
(Lemma~\ref{lem:ratio2}).

\subsection{Compression}
Order $L_j$ lexicographically from the top: $x$ precedes $y$ if $x_i>y_i$ at the first coordinate $i$
where they differ. For $0\le a\le\ell_j$ let $S_a$ be the set of the first $a$ elements of $L_j$ in
this order.

\begin{lemma}[{Clements--Lindstr\"om~\cite{CL69}; see~\cite[Proposition~3.4]{JPS}}]\label{lem:CL}
For every $B\subseteq L_j$, $|N^+(B)|\ge|N^+(S_{|B|})|$.
\end{lemma}

This is the theorem of Clements and Lindstr\"om~\cite{CL69}, applied to lower shadows after the map
$x\mapsto(t-1,\dots,t-1)-x$, which sends the compressed initial segments of~\cite{CL69} to the sets
$S_a$. In the form used here it is~\cite[Proposition~3.4]{JPS}: $N^+(S_{|B|})$ is contained in the
initial segment of $L_{j+1}$ of size $|N^+(B)|$.

\subsection{A uniform strong log-concavity estimate}
Let $N\ge1$ (here and in Section~\ref{sec:flow}, $N$ is a number of summands rather than a dimension), let $X_N$ be the sum of $N$ independent random variables, each uniform on
$\{0,\dots,t-1\}$, and put $M_N=(t-1)N/2$. For $y\in\mathbb Z-M_N$ (so $y$ is an integer or a
half-integer) let $p_y=\Pr(X_N=M_N+y)$, so that $p_y=\ell'_{M_N+y}/t^N$, where $\ell'_i$ are the layer
sizes of $[t]^N$. For fixed $t$, the estimates of Lemma~\ref{lem:SLC} below follow from the local
limit theorem with correction terms up to order $1/N$ (see~\cite[Ch.~VII]{Pet75}). The point here is that the
constants do not depend on $t$, and that $N$ need only be of order $\log t$; the local limit theorem
with error terms depending on the distribution, as used in~\cite[Lemma~3.5]{JPS}, does not give this.

We use the Fourier representation of $p_y$. Let
$\psi(\theta)=\sin(t\theta/2)/(t\sin(\theta/2))$, the characteristic function of a uniform variable on
$\{0,\dots,t-1\}$ centered at its mean. It is real and even, and
\[
p_y=\frac1{2\pi}\int_{-\pi}^{\pi}\psi(\theta)^N\cos(y\theta)\,d\theta .
\]

\begin{lemma}\label{lem:psi}
Let $t\ge3$, $a_t=(t^2-1)/24$, $I=[-1/t,1/t]$, $K_0=-\log(2\sin\frac12)-\frac1{24}<0.00036$ and $q_\psi=\cos\frac14$.
\begin{enumerate}[label=(\alph*),leftmargin=2em]
\item $\log\psi(\theta)\ge-a_t\theta^2-K_0t^4\theta^4$ on $I$.
\item $\log\psi(\theta)\le-a_t\theta^2$ on $I$.
\item $|\psi(\theta)|\le q_\psi$ for $1/t\le|\theta|\le\pi$.
\item If $N\ge500+150\log t$ and $s=t\sqrt N$, then $s^3q_\psi^N<0.002$.
\end{enumerate}
\end{lemma}

\begin{proof}
For (a) and (b), write $\log\psi(\theta)=\log\frac{\sin x}x-\log\frac{\sin y}y$ with $x=t\theta/2$
and $y=\theta/2$, and use $-\log\frac{\sin x}x=\sum_{k\ge1}c_kx^{2k}$ for $|x|<\pi$, with
$c_k=\zeta(2k)/(k\pi^{2k})>0$ and $c_1=\frac16$. Then
$-\log\psi(\theta)-a_t\theta^2=\sum_{k\ge2}c_k(x^{2k}-y^{2k})$. Every term is nonnegative, which gives
(b). Each term is also at most $c_kx^{2k}$, and $x^{-4}\sum_{k\ge2}c_kx^{2k}$ is increasing in $|x|$, so
for $|x|\le\frac12$ the sum is at most $16x^4\bigl(-\log(2\sin\frac12)-\frac1{24}\bigr)=K_0t^4\theta^4$,
which gives (a). For (c), put $u=t|\theta|\in[1,t\pi]$. If $u\ge3.25$, then $\sin(\theta/2)\ge|\theta|/\pi$
gives $|\psi|\le\pi/u<0.967<q_\psi$. If $1\le u\le3.25$, then $\psi=\sin(u/2)/(t\sin(u/(2t)))>0$, and
$t\sin(u/(2t))=\frac u2\cdot\frac{\sin(u/(2t))}{u/(2t)}$ is non-decreasing in $t$ because
$s\mapsto\sin s/s$ is decreasing on $(0,\pi]$. Hence $\psi\le\sin(u/2)/(2\sin(u/4))=\cos(u/4)\le q_\psi$.
For (d), $N\ge500+150\log t$ gives $t^3\le e^{0.02(N-500)}$, and $\log q_\psi<-0.0315$, so
$s^3q_\psi^N\le N^{3/2}e^{-0.0115N-10}\le500^{3/2}e^{-15.75}<0.002$, because $N^{3/2}e^{-0.0115N}$ is
decreasing for $N\ge500$.
\end{proof}

\begin{lemma}\label{lem:SLC}
Let $t\ge3$, $N\ge500+150\log t$, and $y\in\mathbb Z-M_N$ with $|y|\le3t/2$. Then
\begin{enumerate}[label=(\roman*),leftmargin=2em]
\item $2p_y-p_{y-1}-p_{y+1}\ge\dfrac{10.5}{t^2N}\,p_y$;
\item $|p_{y\pm1}-p_y|\le\dfrac{7\,|2y\pm1|}{t^2N}\,p_y\le\dfrac{24}{tN}\,p_y$;
\item $p_y^2-p_{y-1}p_{y+1}\ge\dfrac9{t^2N}\,p_{y-1}p_y$.
\end{enumerate}
\end{lemma}

\begin{proof}
We use Lemma~\ref{lem:psi}. We substitute $\theta=u/s$ with $s=t\sqrt N$ and put
$\varsigma=(1-t^{-2})/24\in[\frac1{27},\frac1{24}]$, so that $Na_t\theta^2=\varsigma u^2$, $I$ becomes
$|u|\le\sqrt N$, and on $I$
\begin{equation}\label{eq:psiN}
e^{-\varsigma u^2}\Bigl(1-\frac{K_0u^4}N\Bigr)\le\psi^N\le e^{-\varsigma u^2}.
\end{equation}
Write $\mu_k=\int_{\mathbb R}u^{2k}e^{-\varsigma u^2}du=\Gamma(k+\frac12)\varsigma^{-k-1/2}$ (Euler's Gamma function), so that
$\mu_1/\mu_0=1/(2\varsigma)$, $\mu_2/\mu_1=3/(2\varsigma)$ and $\mu_3/\mu_1=15/(4\varsigma^2)$.
By Lemma~\ref{lem:psi}(d), $s^3q_\psi^N<0.002$. Moreover
\[
\int_{|u|>\sqrt N}u^{2k}e^{-\varsigma u^2}du\le2^{k+1/2}e^{-\varsigma N/2}\mu_k,\qquad\text{and}\qquad2^{3/2}e^{-\varsigma N/2}<0.0003.
\]

\emph{Upper and lower bounds for $p_y$.} By Lemma~\ref{lem:psi}(b),(c),
$2\pi p_y\le\sqrt{\pi/\varsigma}/s+2\pi q_\psi^N$. On $I$ we have $|y\theta|\le\frac32<\frac\pi2$, so
$\cos(y\theta)\ge\max\{0,1-y^2\theta^2/2\}$. Where $1-K_0u^4/N\ge0$, \eqref{eq:psiN} and $(1-x)(1-x')\ge1-x-x'$ (valid as
$x,x'\ge0$) give $\psi^N\cos(y\theta)\ge e^{-\varsigma u^2}(1-K_0u^4/N-y^2u^2/(2s^2))$; where $1-K_0u^4/N<0$ the right side is
negative and $\psi^N\cos(y\theta)\ge0$. Hence
\[
2\pi p_y\ge\frac1s\int_{|u|\le\sqrt N}e^{-\varsigma u^2}\Bigl(1-\frac{K_0u^4}N-\frac{y^2u^2}{2s^2}\Bigr)du-2\pi q_\psi^N
\ge\frac{\mu_0}s(1-\bar\varepsilon)-2\pi q_\psi^N,
\]
with $\bar\varepsilon=\frac{y^2}{4\varsigma s^2}+\frac{3K_0}{4\varsigma^2N}+2e^{-\varsigma N/2}$. Since
$y^2/s^2\le\frac94N^{-1}$, $\bar\varepsilon\le\frac{15.2}N+\frac{0.2}N+0.0002\le0.031$.

\emph{(i).} From $2\cos(y\theta)-\cos((y-1)\theta)-\cos((y+1)\theta)=2\cos(y\theta)(1-\cos\theta)$,
\[
2p_y-p_{y-1}-p_{y+1}=\frac1\pi\int_{-\pi}^{\pi}\psi^N\cos(y\theta)(1-\cos\theta)\,d\theta .
\]
Let $b_y=y^2/2+1/12\le1.14\,t^2$ and $h(\theta)=\frac{\theta^2}2(1-b_y\theta^2)$. We claim that
$\cos(y\theta)(1-\cos\theta)\ge h(\theta)$ for $|\theta|\le\pi$. We use
$\frac{\theta^2}2(1-\frac{\theta^2}{12})\le1-\cos\theta\le\frac{\theta^2}2$ and
$\cos(y\theta)\ge1-\frac{y^2\theta^2}2$; for $|\theta|\le\pi$ the factor $1-\theta^2/12$ is positive.
If $\cos(y\theta)\ge0$ and $y^2\theta^2\le2$, then
$\cos(y\theta)(1-\cos\theta)\ge(1-\frac{y^2\theta^2}2)\frac{\theta^2}2(1-\frac{\theta^2}{12})\ge h$, since
$(1-x)(1-x')\ge1-x-x'$ for $x,x'\ge0$. If $\cos(y\theta)\ge0$ and $y^2\theta^2>2$, then
$b_y\theta^2\ge\frac{y^2\theta^2}2>1$, so $h(\theta)<0\le\cos(y\theta)(1-\cos\theta)$. If $\cos(y\theta)<0$, then
$\cos(y\theta)(1-\cos\theta)\ge\cos(y\theta)\frac{\theta^2}2\ge(1-\frac{y^2\theta^2}2)\frac{\theta^2}2\ge h$.

On $I$, $\psi>0$, and $\psi^Nh\ge e^{-\varsigma u^2}\bigl(h-\frac{K_0u^4}N|h|\bigr)$: for $h\ge0$ this is the
lower bound in~\eqref{eq:psiN}, and for $h<0$ it follows from the upper bound. Off $I$ the integrand
is at most $2q_\psi^N$ in absolute value. With $h=\frac{u^2}{2s^2}(1-\frac{b_y u^2}{s^2})$ and
$|h|\le\frac{u^2}{2s^2}(1+\frac{b_y u^2}{s^2})$, we get
\[
\pi(2p_y-p_{y-1}-p_{y+1})\ge\frac{\mu_1}{2s^3}(1-\varepsilon_1)-4\pi q_\psi^N,\qquad
\varepsilon_1=\frac{b_y}{s^2}\frac{\mu_2}{\mu_1}+2^{3/2}e^{-\varsigma N/2}+\frac{K_0}N\Bigl(\frac{\mu_3}{\mu_1}+\frac{b_y}{s^2}\frac{\mu_4}{\mu_1}\Bigr).
\]
Here $b_y/s^2\le1.14/N$, $\frac{\mu_2}{\mu_1}\le\frac{81}2$, $\frac{\mu_3}{\mu_1}\le\frac{15\cdot27^2}4$ and
$\frac{\mu_4}{\mu_1}=\frac{105}{8\varsigma^3}\le13.2\cdot27^3$, so $\varepsilon_1\le\frac{46.2}N+0.0003+0.002+0.001\le0.096$.
Dividing by the upper bound for $p_y$ and using $\frac{\mu_1}{2s^3}\cdot\frac{s}{\sqrt{\pi/\varsigma}}=\frac1{4\varsigma s^2}$,
\[
\frac{2p_y-p_{y-1}-p_{y+1}}{p_y}\ge\frac1{2\varsigma s^2}\cdot\frac{1-\varepsilon_1-16\sqrt\pi\,\varsigma^{3/2}s^3q_\psi^N}{1+2\sqrt{\pi\varsigma}\,sq_\psi^N}
\ge\frac{12}{(t^2-1)N}\cdot\frac{0.903}{1.002}\ge\frac{10.5}{t^2N},
\]
since $2\varsigma s^2=(t^2-1)N/12$, $16\sqrt\pi\varsigma^{3/2}<0.25$ and $2\sqrt{\pi\varsigma}<0.73$.

\emph{(ii).} We have $|\cos((y\pm1)\theta)-\cos(y\theta)|=2|\sin\frac{(2y\pm1)\theta}2\sin\frac\theta2|\le\frac{|2y\pm1|\theta^2}2$,
and the left side is at most $2$. If $2y\pm1=0$, then $y\pm1=-y$ and $p_{y\pm1}=p_y$ by symmetry, so
(ii) holds trivially; assume from now on that $2y\pm1\ne0$. By Lemma~\ref{lem:psi}(b),(c),
\[
2\pi|p_{y\pm1}-p_y|\le\frac{|2y\pm1|\,\mu_1}{2s^3}+4\pi q_\psi^N .
\]
Dividing by the lower bound for $p_y$ gives
\[
\frac{|p_{y\pm1}-p_y|}{p_y}\le\frac{|2y\pm1|}{4\varsigma s^2}\cdot\frac{1+16\sqrt\pi\varsigma^{3/2}s^3q_\psi^N/|2y\pm1|}{1-\bar\varepsilon-2\sqrt{\pi\varsigma}\,sq_\psi^N}
\le\frac{6\cdot1.035\,|2y\pm1|}{(t^2-1)N}\le\frac{7\,|2y\pm1|}{t^2N},
\]
using $4\varsigma s^2=(t^2-1)N/6$ and $t^2/(t^2-1)\le\frac98$. Since $|2y\pm1|\le3t+1$ and $7(3t+1)\le24t$
for $t\ge3$, this gives (ii).

\emph{(iii).} Write $\Delta_\pm=p_{y\pm1}-p_y$. Then
$p_{y-1}p_{y+1}=p_y^2+p_y(\Delta_++\Delta_-)+\Delta_+\Delta_-$ and $\Delta_++\Delta_-=-(2p_y-p_{y-1}-p_{y+1})$, so by
(i) and (ii),
\[
p_y^2-p_{y-1}p_{y+1}=p_y(2p_y-p_{y-1}-p_{y+1})-\Delta_+\Delta_-\ge\frac{p_y^2}{t^2N}\Bigl(10.5-\frac{576}N\Bigr)\ge\frac{9.3}{t^2N}p_y^2 .
\]
Finally $p_{y-1}\le(1+\frac{24}{tN})p_y\le1.016\,p_y$ by (ii), which gives (iii).
\end{proof}

\subsection{Proof of Theorem~\ref{thm:iso}}\label{sec:isoproof}
\begin{proof}
By the Clements--Lindstr\"om theorem it suffices to consider initial segments of the
lexicographic order. Slicing by the first coordinate, an initial segment consists of full slices and
one partial slice, and its excess over $\rho_j|B|$ is an integral of the slice ratios minus their
average. These ratios increase in the slice index, and Lemma~\ref{lem:SLC}(iii) says that they
increase by at least $9/(t^2n)$ per step; since the first coordinate takes $t$ values with nearly equal
weights, this gives an excess of order $1/(tn)$.

Put $N=n-1$, so $N\ge500+150\log t$ (this is why Theorem~\ref{thm:iso} asks for $501$), and let $\ell'_i$ be the layer sizes of $[t]^N$. Slicing by the
first coordinate, the elements of $L_j$ with $x_1=w$ form a copy of the layer $L'_{j-w}$ of $[t]^N$. Put
\[
\varpi_w=\frac{\ell'_{j-w}}{\ell_j},\qquad r_w=\frac{\ell'_{j+1-w}}{\ell'_{j-w}}\qquad(0\le w\le t-1).
\]
Then $\sum_w\varpi_w=1$ and $\sum_w\varpi_wr_w=\ell_{j+1}/\ell_j=\rho_j$. Since $|j-M|\le t$ and
$n\ge501$, all these layers are non-empty. The sequence $(\ell'_i)$ is log-concave, so $r_w$ is
non-decreasing in $w$.

By Lemma~\ref{lem:CL} it suffices to prove the bound for $B=S_a$, $0<a<\ell_j$. By the definition of
the order, $S_a$ consists of all elements of $L_j$ with $x_1>v$, for some $v$, together with a set
$B_v$ of $b$ elements with $x_1=v$, where $0\le b<\ell'_{j-v}$. Hence
$a=\sum_{w>v}\ell'_{j-w}+b$. We bound $N^+(S_a)$ from below in two parts.
\begin{itemize}[leftmargin=2em]
\item For $w>v$, every element $y$ of $L_{j+1}$ with $y_1=w$ is in $N^+(S_a)$: since
$\rk(y)-y_1=j+1-w\ge1$, some coordinate $y_i$ with $i\ge2$ is positive, and lowering it gives an
element of $L_j$ with $x_1=w$, which lies in $S_a$. These are $\ell'_{j+1-w}$ elements for each $w>v$.
\item The upper covers of elements of $B_v$ obtained by raising a coordinate $x_i$ with $i\ge2$ have
first coordinate $v$. Within the slice $x_1=v$ they form the upper shadow of $B_v$ in the layer
$L'_{j-v}$ of $[t]^N$, which by the normalized matching property of $[t]^N$ has at least $r_vb$
elements.
\end{itemize}
The two parts are disjoint, so
\[
|N^+(S_a)|-\rho_ja\ge\sum_{w>v}\ell'_{j-w}(r_w-\rho_j)+b(r_v-\rho_j)=\ell_j\,\Phi(a/\ell_j),
\]
where $\Phi(\xi)=\int_0^\xi(r(\tau)-\rho_j)\,d\tau$ and $r(\tau)$ is the step function that takes the value
$r_w$ on an interval of length $\varpi_w$, the intervals being placed from $w=t-1$ downwards. Since $r_w$ is
non-decreasing in $w$, $r(\tau)$ is non-increasing, so $\Phi$ is concave, and $\Phi(0)=\Phi(1)=0$ since
$\sum_w\varpi_wr_w=\rho_j$. Hence $\Phi(\xi)\ge2\min\{\xi,1-\xi\}\Phi(\frac12)$, and
\[
|N^+(S_a)|-\rho_ja\ge2\min\{a,\ell_j-a\}\,\Phi(\tfrac12).
\]

Let $W$ be a random variable with $\Pr(W=w)=\varpi_w$, and split its distribution into a top half $H^+$ and
a bottom half $H^-$ of mass $\frac12$ each (splitting one atom if necessary), so that every value in $H^+$
is at least every value in $H^-$. Then $\Phi(\frac12)=\frac12(\mathbb E_{H^+}r-\rho_j)$ and
$\rho_j=\frac12\mathbb E_{H^+}r+\frac12\mathbb E_{H^-}r$, so $\Phi(\frac12)=\frac14(\mathbb E_{H^+}r-\mathbb E_{H^-}r)$. Let
$\Delta_{\min}=\min_{0\le w\le t-2}(r_{w+1}-r_w)$. Then $r_w-r_{w'}\ge\Delta_{\min}(w-w')$ for $w\ge w'$, and so
\[
\Phi(\tfrac12)\ge\tfrac14\,\Delta_{\min}\,(\mathbb E_{H^+}W-\mathbb E_{H^-}W).
\]

\emph{The bound on $\Delta_{\min}$.} With $i=j-w$,
\[
r_{w+1}-r_w=\frac{\ell'_i}{\ell'_{i-1}}-\frac{\ell'_{i+1}}{\ell'_i}=\frac{p_y^2-p_{y-1}p_{y+1}}{p_{y-1}p_y},\qquad y=i-M_N,
\]
in the notation of Lemma~\ref{lem:SLC}. For $0\le w\le t-2$ we have
$y=(j-M)+\frac{t-1}2-w\in[-\frac32t+\frac32,\frac32t-\frac12]$, so Lemma~\ref{lem:SLC}(iii) gives
$\Delta_{\min}\ge9/(t^2N)$.

\emph{The bound on $\mathbb E_{H^+}W-\mathbb E_{H^-}W$.} For $1\le w\le t-1$,
$\varpi_{w-1}/\varpi_w=\ell'_{j-w+1}/\ell'_{j-w}=p_{y}/p_{y-1}$ with $y=j-w+1-M_N$, $|y|\le\frac32t$, so by
Lemma~\ref{lem:SLC}(ii) this ratio lies in $[1-\frac{24}{tN},(1-\frac{24}{tN})^{-1}]$. Hence
$\max_w\varpi_w/\min_w\varpi_w\le(1-\frac{24}{tN})^{-(t-1)}\le e^{0.049}\le1.051$, and $\varpi_w\ge1/(1.051t)$ for
every $w$. If $w_0$ is a median of $W$, then
\[
\mathbb E_{H^+}W-\mathbb E_{H^-}W=2\,\mathbb E|W-w_0|\ge\frac2{1.051t}\sum_{w=0}^{t-1}|w-w_0|\ge\frac{2}{1.051t}\cdot\frac{t^2-1}4\ge0.42\,t .
\]

Combining, $\Phi(\frac12)\ge\frac14\cdot\frac9{t^2N}\cdot0.42t\ge\frac{0.945}{tN}$, and therefore
\[
|N^+(B)|-\rho_j|B|\ge|N^+(S_a)|-\rho_ja\ge\frac{1.89\min\{a,\ell_j-a\}}{tN}\ge\frac{1.89\min\{|B|,\ell_j-|B|\}}{tn}.
\]
\end{proof}

\begin{remark}\label{rem:iso}
We computed $tn(|N^+(S_a)|-\rho_ja)/\min\{a,\ell_j-a\}$ exactly, on a grid of values of $a$ and for all
$j$ with $|j-M|\le t$, for $(t,n)\in\{(6,60),(6,600),(10,100),(20,80),(60,100)\}$, below the range of
Theorem~\ref{thm:iso}. All values are at least $3.0$, in place of $1.89$, and on these grids the minimum
is at $j=M$, $a=\ell_j/2$.
\end{remark}

\subsection{Consequences for layer sizes and small sets}
The next two lemmas are used in Sections~\ref{sec:container}--\ref{sec:central}.

\begin{lemma}\label{lem:ratio2}
Let $t\ge3$, $n\ge500+150\log t$, and let $K\in\frac12\mathbb Z$ with $1\le K\le t$ and
$M-K\in\mathbb Z$. Then
\[
\frac{4.5(2K-1)}{t^2n}\le\rho_{M-K}-1\le\frac{7(2K-1)}{t^2n}.
\]
If $(t-1)n$ is odd, then also $\rho_{M-1/2}=1$.
\end{lemma}

The lower bound is an explicit form, uniform in $t$, of~\cite[Lemma~3.5]{JPS} near the middle.

\begin{proof}
Apply Lemma~\ref{lem:SLC} with $N=n$, so that $\rho_{M-K}=p_{-K+1}/p_{-K}$. The upper bound is
Lemma~\ref{lem:SLC}(ii) with $y=-K$. For the lower bound, Lemma~\ref{lem:SLC}(iii) says that
$p_y/p_{y-1}-p_{y+1}/p_y\ge9/(t^2n)$ for $|y|\le3t/2$, that is,
$\rho_{M+y-1}-\rho_{M+y}\ge9/(t^2n)$. If $(t-1)n$ is odd, then $\rho_{M-1/2}=\ell_{M+1/2}/\ell_{M-1/2}=1$
by symmetry, $K=r+\frac12$ with an integer $r\ge1$, and summing the differences for
$y=\frac12-i$, $i=1,\dots,r$, gives $\rho_{M-K}-1\ge9r/(t^2n)=4.5(2K-1)/(t^2n)$. If $(t-1)n$ is
even, then by symmetry $\ell_{M+1}=\ell_{M-1}$, so
$\rho_M=1/\rho_{M-1}$, and $\rho_{M-1}-1/\rho_{M-1}\ge9/(t^2n)$. Since $(\rho+1)/\rho\le2$ for
$\rho\ge1$, this gives $\rho_{M-1}-1\ge4.5/(t^2n)$, and summing the differences for
$y=-1,\dots,-K+1$ gives $\rho_{M-K}-1\ge4.5/(t^2n)+9(K-1)/(t^2n)=4.5(2K-1)/(t^2n)$.
\end{proof}

\begin{lemma}[{cf.~\cite[Proposition~3.6(a),(c)]{JPS}}]\label{lem:expansion}
Let $t\ge3$, $n\ge24t+18$ and $n\ge60$. Let $|i-M|\le t$ and
$S\subseteq L_i$. Then
\begin{enumerate}[label=(\alph*),leftmargin=2em]
\item $|N^+(S)|\ge|S|(n-2-|S|)/2$;
\item if $|S|\le n^4$, then $|N^+(S)|\ge n|S|/(18t)$.
\end{enumerate}
By the mirror, the same bounds hold for $|N^-(S)|$.
\end{lemma}

\begin{proof}
(a) We argue as in~\cite[Proposition~3.6(a)]{JPS}. For $x\in L_i$ we have
$c_{t-1}(x)(t-1)\le i\le M+t$, so $c_{t-1}(x)\le n/2+t/(t-1)\le n/2+3/2$ and the up-degree $n-c_{t-1}(x)$ is at
least $(n-3)/2$. Two elements have at most one common upper cover (Lemma~\ref{lem:link}), so
$|N^+(S)|\ge|S|(n-3)/2-\binom{|S|}2=|S|(n-2-|S|)/2$.

(b) We follow the proof of~\cite[Proposition~3.6(c)]{JPS}. By the Clements--Lindstr\"om theorem
(Lemma~\ref{lem:CL}) we may assume that $S$ consists of the first $|S|$ elements of $L_i$ in the
order of Lemma~\ref{lem:CL}. Let $k=\lfloor i/(t-1)\rfloor-5$; then $0\le k\le n/2-7/2$, since $M-t\le i\le M+t$ and $n\ge24t+18$. The set
$S'=\{x\in L_i:x_j=t-1\text{ for }j\le k\}$ is an initial segment, and the remaining $n-k$
coordinates of its elements sum to $r=i-k(t-1)\in[5(t-1),6(t-1))$. Since $r\le6(t-1)\le(n-k)/2$,
\[
|S'|\ge\binom{n-k}{r}\ge\binom{\lceil n/2\rceil}{5(t-1)}\ge\binom{\lceil n/2\rceil}{10}\ge n^4\ge|S|
\]
so $S\subseteq S'$. The inequality $\binom{\lceil n/2\rceil}{10}\ge n^4$ holds for $n\ge60$: with
$r'=\lceil n/2\rceil\ge30$ we have $n^4\le(2r')^4$, and $\binom{r'}{10}/(2r')^4$ increases in $r'$ and
exceeds $1$ at $r'=30$. Every $x\in S$ has at least $n-k-r/(t-1)\ge n/3$ coordinates
$j>k$ with $x_j\le t-2$, each giving an upper cover. Every $y\in N^+(S)$ has its lower covers in $S$
inside $S'$, obtained by lowering a coordinate $j>k$ with $y_j\ge1$, and there are at most
$\sum_{j>k}y_j=r+1\le6t$ of them. Double counting the edges between $S$ and $N^+(S)$ gives
$|S|n/3\le6t|N^+(S)|$.
\end{proof}

\begin{lemma}\label{lem:layercmp}
Let $t\ge3$ and $n\ge3$, and let $m=\lfloor M\rfloor$. Then $\ell_{m-1}\ge\ell_m(n-1)/(2n)\ge\ell_m/3$, and
$\ell_{M-1}\ge\ell_M/2$ if $(t-1)n$ is even.
\end{lemma}

\begin{proof}
Every $x\in L_m$ has at least $m/(t-1)\ge(n-1)/2$ nonzero coordinates, hence at least $(n-1)/2$ lower
covers, and at least $n/2$ of them if $m=M$. Every element of $L_{m-1}$ has at most $n$ upper covers.
Counting the edges between $L_{m-1}$ and $L_m$ gives $n\ell_{m-1}\ge\frac{n-1}2\ell_m$, and
$n\ell_{M-1}\ge\frac n2\ell_M$ when $m=M$.
\end{proof}

\section{Weights of the averaged Harper flow}\label{sec:flow}

In this section we prove Theorem~\ref{thm:flowintro} in the following explicit form (as $n\ge20004$
gives $\log n\ge9.9$, it implies Theorem~\ref{thm:flowintro} with $c=0.18$, $C=1014$ and $n_0=20004$).

\begin{theorem}[explicit form of Theorem~\ref{thm:flowintro}]\label{thm:flow}
Let $t\ge3$ and $n\ge20004$. For every $k$ with $(t-1)n/2-t\le k<(t-1)n/2$, every edge $(x,y)$ between
$L_k$ and $L_{k+1}$ satisfies
\[
\frac{0.18}{tn}\le f^*(x,y)\le\frac{10^4+1+2.8\log n}n .
\]
\end{theorem}

We first describe the flow $f^*$ of~\cite[\S4]{FRT26},
then recall the closed formula of~\cite[\S4.1]{FRT26} for the shares in Harper's product construction and give two-sided bounds for
them in terms of the log-concavity defects of the layer sizes, and finally average over the orders of
the coordinates. The input about layer sizes is a local limit estimate in the moderate deviation
range with constants that do not depend on $t$ (Lemma~\ref{lem:SLCT}).

\subsection{Harper's product flows}
Let $P$ be a graded poset with layer sizes $p_l$ and let $f_P$ be a normalized matching flow on $P$,
that is, on every pair of consecutive layers the rows of $f_P$ sum to $1$ and the column sums into
every element of rank $l+1$ equal $p_l/p_{l+1}$. Let $R=P\times[t]$, graded by
$\rk(u,j)=\rk(u)+j$. Choose numbers $a(i,j)\in[0,1]$ and let the flow on $R$ send a fraction
$a(i,j)$ of the unit leaving $(u,j)$, $\rk(u)=i$, along the edges $(u,j)(u',j)$ in proportion to
$f_P(u,u')$, and the fraction $1-a(i,j)$ along the edge $(u,j)(u,j+1)$, with $a(i,t-1)=1$. The rows
of this flow sum to $1$. Write $\beta_l=p_l/p_{l+1}$, and let $r_k=|R_k|/|R_{k+1}|$, where $R_k$ is
the layer of rank $k$ of $R$. An element $(u',j')$ of rank $k+1$ with $\rk(u')=i'$ receives
$a(i'-1,j')\beta_{i'-1}$ from below in $P$ and $1-a(i',j'-1)$ from $(u',j'-1)$, so the flow is a
normalized matching flow if and only if
\begin{equation}\label{eq:harpercol}
a(i,j)\beta_i+1-a(i+1,j-1)=r_{i+j}\qquad\text{for all }i,j,
\end{equation}
where terms with indices outside the poset are omitted. Harper~\cite{Har74} showed that such shares
exist (see also~\cite{HK73}) when $P$ has a normalized matching flow and log-concave layer sizes. The next lemma solves
\eqref{eq:harpercol} explicitly. It is the solution found by Falgas-Ravry, R\"aty and
Tomon~\cite[\S4.1, Claims~4.2 and~4.3 and display~(6)]{FRT26}, written in our notation; we include the
short proof to fix notation. For $i+j=k$ put $\bar j=t-1-j$,
\[
\Sigma_-=\sum_{l=i-\bar j+1}^{i}p_l,\qquad \Sigma_+=\sum_{l=i+1}^{i+j+1}p_l,
\]
so that the layer $k+1$ of $R$ has size $\Sigma_-+\Sigma_+$, with the convention $p_l=0$ outside the range of
ranks of $P$. We assume that $P$ has no empty layer between its least and its largest rank, so that
$p_l>0$ exactly on an interval of ranks; this holds for $P=[t]^s$.

\begin{lemma}[{Falgas-Ravry, R\"aty and Tomon~\cite[\S4.1]{FRT26}}]\label{lem:harperclosed}
The shares
\[
1-a(i,j)=\frac{\Sigma_-\,(p_i-p_{i+j+1})+\Sigma_+\,(p_i-p_{i-\bar j})}{p_i\,(\Sigma_-+\Sigma_+)}
\]
satisfy~\eqref{eq:harpercol} and $a(i,t-1)=1$. If $(p_l)$ is log-concave, then $0\le a(i,j)\le1$.
\end{lemma}

\begin{proof}
Fix $k$ and write $v_i=1-a(i,k-i)$. By~\eqref{eq:harpercol} at the index pair $(i-1,k+1-i)$,
$v_i=r-\beta_{i-1}+\beta_{i-1}v_{i-1}$, where $r=r_k$, and $v=0$ for $j=t-1$, that is, at $i=k-t+1$. Put
$w_i=p_iv_i$. Then $w_i-w_{i-1}=rp_i-p_{i-1}$, and summing from $i_0=k-t+1=i-\bar j$ gives
$w_i=r\Sigma_--(\Sigma_--p_i+p_{i-\bar j})$. The layers $k$ and $k+1$ of $R$ have sizes $\Sigma_-+\Sigma_+-p_{i+j+1}+p_{i-\bar j}$ and $\Sigma_-+\Sigma_+$,
so $r=(\Sigma_-+\Sigma_+-p_{i+j+1}+p_{i-\bar j})/(\Sigma_-+\Sigma_+)$, and substituting gives the formula. For fixed $k$ the system
has one equation more than unknowns; the remaining equation, $a(k,0)\beta_k=r$, is the recursion at
$i=k+1$ with $v_{k+1}=0$. It holds because the summed formula at $i=k+1$, where $\bar j=t$ and
$\Sigma_-=|R_{k+1}|$, gives $r|R_{k+1}|-(|R_{k+1}|-p_{k+1}+p_{k+1-t})=|R_k|-|R_{k+1}|+p_{k+1}-p_{k+1-t}=0$. Conversely, the formula
satisfies the recursion, so it satisfies~\eqref{eq:harpercol}. At the top rank $i$ of $P$ and for
$j\le t-2$ we have $\Sigma_+=p_{i+j+1}=0$, so the formula gives $a(i,j)=0$: the whole unit leaving
$(u,j)$ moves along the new coordinate, as it must, since $u$ has no upper cover in $P$.

We have $a\ge0$ if and only if $\Sigma_-p_{i+j+1}+\Sigma_+p_{i-\bar j}\ge0$, which is clear. Let $I_-=(i-\bar j,i]$ and
$I_+=(i,i+j+1]$, so that $\Sigma_-=\sum_{l\in I_-}p_l$ and $\Sigma_+=\sum_{l\in I_+}p_l$. Then $a\le1$ is equivalent to
\[
\sum_{l\in I_-}p_lp_{i+j+1}+\sum_{l\in I_+}p_lp_{i-\bar j}\le p_i(\Sigma_-+\Sigma_+).
\]
By log-concavity, $p_up_z\le p_vp_w$ whenever $u\le v,w\le z$ and $u+z=v+w$. Hence
$p_lp_{i+j+1}\le p_ip_{l+j+1}$ for $l\in I_-$ and $p_lp_{i-\bar j}\le p_ip_{l-\bar j}$ for $l\in I_+$. Since
$\bar j+j+1=t$, the sets $I_-+(j+1)$ and $I_+-\bar j$ partition $I_-\cup I_+$, so the right-hand sides add up to
$p_i(\Sigma_-+\Sigma_+)$.
\end{proof}

The layer sizes of $[t]^s$ are log-concave, being the coefficients of $(1+z+\dots+z^{t-1})^s$. So
for every order $\pi$ of the coordinates, building $[t]^n$ as
$(\cdots(([t]\times[t])\times[t])\cdots)\times[t]$ in the order $\pi$ and using the shares of
Lemma~\ref{lem:harperclosed} at every stage gives a normalized matching flow $f_\pi$ on $[t]^n$.
Explicitly, for $x\in[t]^n$ and $1\le s\le n$, let $i_s(x)$ be the sum of the coordinates
$x_{\pi(1)},\dots,x_{\pi(s-1)}$ and $j_s(x)=x_{\pi(s)}$, and write $a_s(i,j)$ for the shares of the
$s$-th stage, computed from the layer sizes of $[t]^{s-1}$. If $x_{i_0}\le t-2$ and $i_0=\pi(s)$, then
\begin{equation}\label{eq:fpi}
f_\pi(x,x+e_{i_0})=\bigl(1-a_s(i_s(x),j_s(x))\bigr)\prod_{s'>s}a_{s'}(i_{s'}(x),j_{s'}(x)).
\end{equation}
Falgas-Ravry, R\"aty and Tomon~\cite[\S4.2, proof of Lemma~4.7]{FRT26} defined $f^*=\frac1{n!}\sum_\pi f_\pi$. A convex
combination of normalized matching flows is again one, so $f^*$ is a normalized matching flow: on every
pair of consecutive layers its rows sum to $1$ and its columns to $\ell_k/\ell_{k+1}$.

\subsection{Shares and log-concavity defects}
For a positive sequence $(p_l)$ let
\[
\kappa_m=\log\frac{p_m^2}{p_{m-1}p_{m+1}},
\]
which is nonnegative for log-concave sequences. For $u\le v\le w\le z$ with $u+z=v+w$,
\begin{equation}\label{eq:defectsum}
\log\frac{p_vp_w}{p_up_z}=\sum_{\mu=0}^{v-u-1}\ \sum_{b=u+\mu+1}^{w+\mu}\kappa_b ,
\end{equation}
a sum of $(v-u)(w-u)$ defects at indices in $(u,z)$, counted with multiplicity. Indeed, with $\Delta_m=\log p_{m+1}-\log p_m$ the
left side is $\sum_{\mu=0}^{v-u-1}(\Delta_{u+\mu}-\Delta_{w+\mu})$, and $\Delta_{m-1}-\Delta_m=\kappa_m$.

\begin{lemma}\label{lem:Hshares}
Let $i+j=k$, $\bar j=t-1-j$, let $W=[i-\bar j,i+j+1]$, a window of $t+1$ consecutive ranks, assume
that $p_l>0$ for all $l\in W$, and let $\kappa_{\max}$ and $\kappa_{\min}$ be the
largest and smallest $\kappa_m$ with $m$ in the interior of $W$, and $\vartheta_W=\max_Wp/\min_Wp$. Put
$\omega_j=(j+1)(t-1-j)$. Then
\[
\frac{\omega_j}2\,\kappa_{\min}\,\frac{e^{-\omega_j\kappa_{\max}}}{\vartheta_W}\le1-a(i,j)\le\frac{\omega_j}2\,\kappa_{\max}\,\vartheta_W .
\]
\end{lemma}

\begin{proof}
We follow~\cite{FRT26}: the decomposition below is their display~(6), and the upper bound refines their Lemma~4.4(2).
By the proof of Lemma~\ref{lem:harperclosed},
\[
p_i(\Sigma_-+\Sigma_+)(1-a)=\sum_{l\in I_-}[p_ip_{l+j+1}-p_lp_{i+j+1}]+\sum_{l\in I_+}[p_ip_{l-\bar j}-p_lp_{i-\bar j}].
\]
By~\eqref{eq:defectsum}, each bracket has the form $p_ip_w(1-e^{-D})$ with $w\in W$, where $D$ is a sum of
$(i-l)(j+1)$ defects for $l\in I_-$ (take $u=l$, $z=i+j+1$ and $\{v,w\}=\{i,l+j+1\}$), and of $(l-i)\bar j$
defects for $l\in I_+$ (take $u=i-\bar j$, $z=l$ and $\{v,w\}=\{i,l-\bar j\}$), all at indices in the
interior of $W$. The numbers of defects add up to
\[
(j+1)\sum_{d=0}^{\bar j-1}d+\bar j\sum_{e=1}^{j+1}e=\frac{(j+1)\bar j(\bar j-1)}2+\frac{\bar j(j+1)(j+2)}2=\frac{\omega_jt}2,
\]
and each $D$ is at most $\bar j(j+1)\kappa_{\max}=\omega_j\kappa_{\max}$. Since $\Sigma_-+\Sigma_+$ is a sum of $t$ terms of
$W$, every $p_w$ with $w\in W$ lies between $(\Sigma_-+\Sigma_+)/(t\vartheta_W)$ and $\vartheta_W(\Sigma_-+\Sigma_+)/t$. Using
$De^{-D}\le1-e^{-D}\le D$ and dividing by $p_i(\Sigma_-+\Sigma_+)$ gives the two bounds.
\end{proof}

\begin{remark}\label{rem:PZ}
Lemma~\ref{lem:Hshares} relates $f^*$ to the weighting of Pohoata and Zakharov. When the defects
$\kappa_m$ are nearly constant on $W$, as they are at the typical stages in the proof of
Theorem~\ref{thm:flow}, the share for raising a coordinate of value $j$ is, to first order,
$\frac{\omega_j}2\kappa$ with $\omega_j=(j+1)(t-1-j)$, which is the Pohoata--Zakharov coefficient of
that edge~\cite[Lemma~2.2]{PZ24}. Every Harper flow $f_\pi$ is already a normalized matching flow,
so its column sums are exact; averaging over the orders symmetrizes the flow in the coordinates. Since
all shares at typical stages are small, heuristically, for typical $x$, $f^*(x,x+e_{i_0})$ is close to the
Pohoata--Zakharov weighting $f_{\mathrm{PZ}}(x,x+e_{i_0})=\omega_{x_{i_0}}/\sum_i\omega_{x_i}$ of~\cite[Lemma~2.2]{PZ24}. This
is consistent with Theorem~\ref{thm:flow}: since
$\sum_i\omega_{x_i}\le nt^2/4$ and $\omega_0=\omega_{t-2}=t-1$, the smallest values of $f_{\mathrm{PZ}}$
are of order $1/(tn)$. In the small cases of Remark~\ref{rem:flow}, $f^*$ is close to $f_{\mathrm{PZ}}$
on most edges, and the largest deviations occur for $x$ with many coordinates equal to $0$ or $t-1$.
At such $x$ the weights of $f_{\mathrm{PZ}}$ can be of order $t/n$, whereas $f^*=O(\log n/n)$ on all
edges between central layers by Theorem~\ref{thm:flow}; so the weights of $f^*$ agree up to a factor $O(t\log n)$, and those of
$f_{\mathrm{PZ}}$ only up to a factor $\Theta(t^2)$ (Section~\ref{sec:ideas}).
\end{remark}

\subsection{A local limit estimate uniform in \texorpdfstring{$t$}{t}}
As in Lemma~\ref{lem:SLC}, let $X_N$ be the sum of $N$ (a number of summands, not a dimension) independent variables uniform on
$\{0,\dots,t-1\}$, $M_N=(t-1)N/2$, $p_y=\Pr(X_N=M_N+y)$ for $y\in\mathbb Z-M_N$, and
$\sigma^2=\sigma_N^2=N(t^2-1)/12=\operatorname{Var}X_N$. Lemma~\ref{lem:SLC} covers $|y|\le3t/2$. For the
averaging we need $|y|$ up to about $\sigma\sqrt{\log N}$, and constant-factor control of the
log-concavity defects that does not depend on $t$. For fixed $t$ this is the classical combination of exponential tilting with the local limit theorem
(see~\cite[Ch.~VIII]{Pet75} and~\cite{Ess45}). Falgas-Ravry, R\"aty and Tomon~\cite[\S3, Lemmas~3.2 and~3.4]{FRT26}
followed this route, tilting and using the characteristic function, to prove an upper bound of the
right order for these defects for $|y|\le tN^{2/3}$ and $N$ sufficiently large. We make their route
two-sided and uniform in $t$, for all $t\ge3$ and all $N\ge10^4$. Put
\[
\kappa_y=\log\frac{p_y^2}{p_{y-1}p_{y+1}} .
\]

\begin{lemma}\label{lem:SLCT}
Let $t\ge3$ and $N\ge10^4$. If $y\in\mathbb Z-M_N$ and $|y|\le0.03\,Nt$, then
\[
0.9\le\sigma^2\kappa_y\le1.1 .
\]
Consequently, if $|y|+1\le0.03\,Nt$, then $|\log(p_{y+1}/p_y)|\le1.1\,(|y|+\frac12)/\sigma^2$.
\end{lemma}

\begin{proof}
We tilt the distribution so that $y$ becomes the mean, write the three tilted probabilities
$P_{-1},P_0,P_1$ as Fourier integrals, and estimate these integrals on a central arc, where the
characteristic function is close to a Gaussian, and off it, where it is exponentially small.

\emph{The cumulant generating function.} Let $V$ be uniform on $\{-\frac{t-1}2,\dots,\frac{t-1}2\}$, so
that $p_y=\Pr(S=y)$, where $S=V_1+\dots+V_N$ is a sum of independent copies of $V$. Then
$\mathbb Ee^{zV}=\sinh(tz/2)/(t\sinh(z/2))$, so with $g_0(x)=\log(\sinh x/x)$ we have
$\mathcal K(z):=\log\mathbb Ee^{zV}=g_0(tz/2)-g_0(z/2)$. For $|x|<\pi$,
$g_0(x)=\sum_{k\ge1}(-1)^{k+1}c_kx^{2k}$ with $c_k=\zeta(2k)/(k\pi^{2k})$ as in the proof of
Lemma~\ref{lem:psi}. Hence $\mathcal K(z)=\sum_{k\ge1}a_kz^{2k}$ for $|z|t/2<\pi$, with $a_k=(-1)^{k+1}c_k(t^{2k}-1)2^{-2k}$,
so that $2a_1=(t^2-1)/12$ and $|a_k|\le c_k(t/2)^{2k}$. Put
\[
F(x)=\sum_{k\ge2}c_kx^{2k},\qquad\bar F(x)=\frac1{90}\sum_{k\ge2}\frac{x^{2k}}{k\,\pi^{2k-4}} .
\]
Since $c_k\le\zeta(4)/(k\pi^{2k})$ for $k\ge2$ and $\zeta(4)=\pi^4/90$, $\bar F$ majorizes $F$ coefficientwise, so
$F^{(j)}(x)\le\bar F^{(j)}(x)$ for $0\le x<\pi$ and all $j\ge0$. For $j\le3$ the ratio of
consecutive terms of the series of $\bar F^{(j)}(x)$ is at most $\frac{10}3x^2/\pi^2$, which is at most $0.02$ for
$x=0.22$ and at most $0.18$ for $x=0.72$, so $\bar F^{(j)}(x)$ is at most its first term divided by
$1-\frac{10}3x^2/\pi^2$. The first terms of $\bar F'$, $\bar F''$, $\bar F'''$ are $x^3/45$, $x^2/15$ and $2x/15$, and this gives
\[
\bar F'(0.22)\le3\cdot10^{-4},\qquad\bar F''(0.22)\le0.0035,\qquad\bar F'''(0.72)\le0.125 .
\]
Writing $\mathcal K(z)=a_1z^2+\mathcal K_{\ge2}(z)$, we get termwise
\begin{equation}\label{eq:B1}
|\mathcal K_{\ge2}^{(j)}(h)|\le(t/2)^jF^{(j)}(H),\qquad H:=|h|t/2 .
\end{equation}

\emph{The tilt.} For $h\in\mathbb R$ let $\Pr_h$ be the law under which the $V_i$ are independent with
$\Pr_h(V=v)=e^{hv-\mathcal K(h)}/t$. Then for every $h$ and every $y$,
\begin{equation}\label{eq:tilt}
p_y=e^{N\mathcal K(h)-hy}\,\Pr_h(S=y).
\end{equation}
Choose $h$ with $N\mathcal K'(h)=y$; this is possible since $\mathcal K'$ is an increasing bijection from
$\mathbb R$ onto $(-\frac{t-1}2,\frac{t-1}2)$. The tilt factors cancel in $\kappa_y$, so with
$P_k=\Pr_h(S-y=k)$ we have $\kappa_y=\log(P_0^2/(P_{-1}P_1))$. By~\eqref{eq:B1} with $j=1$ and
$(t^2-1)/t^2\ge\frac89$, for $h\ge0$ we have $\mathcal K'(h)\ge t\bigl[\frac89\cdot\frac H6-\frac12\bar F'(H)\bigr]$,
and the bracket is at least $0.032$ at $H=0.22$. As $\mathcal K'$ is increasing and odd, $|y|\le0.03\,Nt$
implies $H\le0.22$, which we assume from now on. Then $v:=\mathcal K''(h)$ satisfies
$|v/(2a_1)-1|\le\frac{3t^2}{t^2-1}\bar F''(0.22)\le\frac{27}8\cdot0.0035\le0.012=:e_\sigma$
by~\eqref{eq:B1}, so $\sigma_h^2:=Nv$ lies in $[(1-e_\sigma)\sigma^2,(1+e_\sigma)\sigma^2]$. With
$\frac89t^2\le t^2-1\le t^2$, the quantity $Z_1:=\sigma_h/t$ satisfies $0.25\sqrt N\le Z_1\le0.3\sqrt N$.

\emph{The characteristic function.} Let $\chi(\theta)=\mathbb E_he^{i\theta(V-\mathcal K'(h))}$, so that
$P_k=\frac1{2\pi}\int_{-\pi}^{\pi}\chi(\theta)^Ne^{-ik\theta}\,d\theta$, and put $u=t\theta/2$ and $z=\sigma_h\theta$. On the
central arc $|\theta|\le1/t$, that is $|z|\le Z_1$, we have $|t(h+i\theta)/2|\le H+|u|\le0.72<\pi$, so
$\log\chi(\theta)=-\frac12v\theta^2+E(\theta)$ with $E=\sum_{j\ge3}\mathcal K_{\ge2}^{(j)}(h)(i\theta)^j/j!$.
By~\eqref{eq:B1} and Taylor's formula for $F$, whose derivatives increase on $[0,\pi)$,
\[
|E|\le\sum_{j\ge3}\frac{F^{(j)}(H)}{j!}|u|^j\le\frac{F'''(H+|u|)}6|u|^3\le K_3|u|^3,\qquad K_3:=\frac{\bar F'''(0.72)}6\le0.021 .
\]
As $Nv\theta^2=z^2$ and $|u|=t|z|/(2\sigma_h)$, this gives $N|E|\le\varepsilon_1|z|^3$ with
$\varepsilon_1=NK_3t^3/(8\sigma_h^3)$. From $\sigma_h^2\ge(1-e_\sigma)\frac89\cdot\frac{Nt^2}{12}=(1-e_\sigma)\frac{2Nt^2}{27}$,
\[
\varepsilon_1\le\frac{K_3\,(27/2)^{3/2}}{8(1-e_\sigma)^{3/2}\sqrt N}\le\frac{0.14}{\sqrt N}\le0.0014,\qquad
\varepsilon_1 Z_1=\frac{NK_3t^2}{8\sigma_h^2}\le\frac{27K_3}{16(1-e_\sigma)}\le0.04 .
\]
So $N|E|\le0.04z^2$ on the arc, and as $\chi^N=e^{-z^2/2+NE}$ and $|e^w-1|\le|w|e^{|w|}$,
\begin{equation}\label{eq:arcerr}
|\chi(\theta)^N-e^{-z^2/2}|\le\varepsilon_1|z|^3e^{-\alpha_0z^2}\quad\text{for }|z|\le Z_1,\qquad \alpha_0:=0.46 .
\end{equation}
Off the arc, $1/t\le|\theta|\le\pi$, put $\xi_h=\sinh^2(h/2)$, $\sinh^2(th/2)=\hat r\xi_h$, $\varphi_1=\sin^2(\theta/2)$
and $\varphi_t=\sin^2(t\theta/2)$, so that $\hat r\ge t^2$ (for $h=0$ read $\xi_h=0$ and $\hat r=t^2$). From
$|\sinh(x+iy)|^2=\sinh^2x+\sin^2y$,
\[
|\chi(\theta)|^2=\frac{\hat r\xi_h+\varphi_t}{\hat r(\xi_h+\varphi_1)}=w+(1-w)\frac{\varphi_t}{\hat r\varphi_1},\qquad w=\frac{\xi_h}{\xi_h+\varphi_1}.
\]
Here $\varphi_t/(\hat r\varphi_1)\le \varphi_t/(t^2\varphi_1)=\psi(\theta)^2\le\cos^2\frac14$ by Lemma~\ref{lem:psi}(c), and, using
$\sinh(H/t)\le\sinh(H)/t$ and $\sin(1/(2t))\ge(1-\frac1{216})/(2t)$, $w\le\xi_h/\varphi_1\le4\sinh^2(0.22)/(1-\frac1{216})^2\le0.21$.
Hence $|\chi(\theta)|^2\le0.21+0.79\cos^2\frac14\le0.96<0.98^2$, that is, $|\chi(\theta)|\le q_\chi:=0.98$. Also
$|\chi(\theta)|^2\le(\hat r\xi_h+1)/(\hat r\varphi_1)=\cosh^2(H)/(\hat r\varphi_1)$, and $\sin^2(\theta/2)\ge\theta^2/\pi^2$, so
$|\chi(\theta)|\le\pi\cosh(0.22)/(t|\theta|)\le3.25/(t|\theta|)$. Substituting $\nu=t|\theta|$ and using
$q_\chi$ for $\nu\le4$ and $3.25/\nu\le0.82$ for $\nu\ge4$, we get, for $m=0,1,2$,
\begin{equation}\label{eq:offarc}
\int_{1/t\le|\theta|\le\pi}|\theta|^m|\chi(\theta)|^N\,d\theta\le\frac2{t^{m+1}}\Bigl(\frac{4^{m+1}q_\chi^N}{m+1}+\frac{4^{m+1}\,0.82^N}{N-m-1}\Bigr)\le\frac{4^{m+2}}{t^{m+1}}\,q_\chi^N .
\end{equation}
These bounds do not depend on $t$ once multiplied by $\sigma_h^{m+1}$, which is why the lemma needs no
lower bound on $N$ in terms of $t$.

\emph{The three integrals.} Write $P_{\pm1}=A_1\pm B_1$ with $A_1=\frac1{2\pi}\int_{-\pi}^{\pi}\cos\theta\operatorname{Re}\chi(\theta)^N\,d\theta$ and
$B_1=\frac1{2\pi}\int_{-\pi}^{\pi}\sin\theta\operatorname{Im}\chi(\theta)^N\,d\theta$; this holds because $P_{\pm1}$ are real. Put $\tilde P=2\pi\sigma_hP_0$,
$\tilde D=2\pi\sigma_h^3(P_0-A_1)$ and $r_1=(P_0-A_1)/P_0$, so that
$\tilde P=\sigma_h\int_{-\pi}^{\pi}\operatorname{Re}\chi^N\,d\theta$ and
$\tilde D=\sigma_h^3\int_{-\pi}^{\pi}(1-\cos\theta)\operatorname{Re}\chi^N\,d\theta$. We use
$\int_{\mathbb R}|z|^3e^{-\alpha_0z^2}dz=\alpha_0^{-2}$, $\int_{\mathbb R}|z|^4e^{-\alpha_0z^2}dz=\frac34\sqrt\pi\,\alpha_0^{-5/2}$,
$\int_{\mathbb R}|z|^5e^{-\alpha_0z^2}dz=2\alpha_0^{-3}$, the Gaussian moments $\int z^{2k}e^{-z^2/2}dz=\sqrt{2\pi}\,(2k-1)!!$, and the tail bounds
$\int_{|z|>Z_1}e^{-z^2/2}\le2e^{-Z_1^2/2}/Z_1$ and $\int_{|z|>Z_1}z^2e^{-z^2/2}\le2(Z_1+Z_1^{-1})e^{-Z_1^2/2}$.

For $\tilde P$, on the arc $\sigma_h\,d\theta=dz$; by~\eqref{eq:arcerr} the arc contributes
$\int_{|z|\le Z_1}e^{-z^2/2}dz$ up to an error at most $\varepsilon_1 \alpha_0^{-2}$, and by~\eqref{eq:offarc} with $m=0$ the
rest is at most $16Z_1q_\chi^N$ in absolute value. For $\tilde D$, on the arc $\sigma_h^3\,d\theta=\sigma_h^2\,dz$ and
$\frac{z^2}2-\frac{z^4}{24\sigma_h^2}\le\sigma_h^2(1-\cos\theta)\le\frac{z^2}2$, so the arc contributes
$\int_{|z|\le Z_1}\sigma_h^2(1-\cos\theta)e^{-z^2/2}dz\in\bigl[\sqrt{2\pi}(\frac12-\frac1{8\sigma_h^2})-(Z_1+Z_1^{-1})e^{-Z_1^2/2},\ \frac{\sqrt{2\pi}}2\bigr]$
up to an error at most $\int\frac{z^2}2\varepsilon_1|z|^3e^{-\alpha_0z^2}dz=\varepsilon_1 \alpha_0^{-3}$; off the arc,
$1-\cos\theta\le\theta^2/2$ and~\eqref{eq:offarc} with $m=2$ bound the rest by $128Z_1^3q_\chi^N$. For $B_1$, on the
arc $|\operatorname{Im}\chi^N|\le|\chi^N-e^{-z^2/2}|$ and $|\sin\theta|\le|z|/\sigma_h$, and off it
$|\sin\theta|\le|\theta|$; so by~\eqref{eq:arcerr} and~\eqref{eq:offarc} with $m=1$,
$2\pi\sigma_h^2|B_1|\le\frac34\sqrt\pi\,\varepsilon_1 \alpha_0^{-5/2}+64Z_1^2q_\chi^N$.

Now let $N\ge10^4$. Then $\varepsilon_1\le0.0014$, so $\varepsilon_1 \alpha_0^{-2}\le0.007$, $\varepsilon_1 \alpha_0^{-3}\le0.015$ and
$\frac34\sqrt\pi\,\varepsilon_1 \alpha_0^{-5/2}\le0.014$. Moreover $Z_1\ge25$, $\sigma_h^2\ge9Z_1^2\ge5600$, and
$Z_1^3q_\chi^N\le0.03N^{3/2}0.98^N\le10^{-80}$, because $N^{3/2}0.98^N$ decreases for $N\ge75$ and
$0.98^{10^4}\le e^{-200}$; so all terms with $e^{-Z_1^2/2}$ or $q_\chi^N$ together are less than $10^{-50}$. Dividing by
$\sqrt{2\pi}\ge2.5$, we obtain $|\tilde P/\sqrt{2\pi}-1|\le e_P$ and $|\tilde D/\sqrt{2\pi}-\frac12|\le e_D$ with
$e_P=0.003$ and $e_D=0.0065$ (the term $1/(8\sigma_h^2)$ in $e_D$ is below $3\cdot10^{-5}$). Hence $0<r_1=\tilde D/(\sigma_h^2\tilde P)\le(\frac12+e_D)/(\sigma_h^2(1-e_P))\le10^{-4}$,
and, as $A_1=P_0(1-r_1)$ and $2\pi\sigma_hP_0=\tilde P$, the ratio $b=|B_1|/A_1$ satisfies
\[
\sigma_hb=\frac{2\pi\sigma_h^2|B_1|}{\tilde P(1-r_1)}\le\frac{0.014+10^{-50}}{2.5\,(1-e_P)(1-10^{-4})}\le0.006 ,
\]
so $b\le0.006/\sigma_h<10^{-4}$.

\emph{Conclusion.} Since $P_{-1}P_1=A_1^2(1-b^2)$, we have $\kappa_y=-2\log(1-r_1)-\log(1-b^2)$, hence
$2r_1\le\kappa_y\le\frac{2r_1}{1-r_1}+\frac{b^2}{1-b^2}$, and $2\sigma_h^2r_1=2\tilde D/\tilde P$. Therefore
\begin{gather*}
\sigma^2\kappa_y\ge\frac{1-2e_D}{(1+e_P)(1+e_\sigma)}\ge0.972\ge0.9,\\
\sigma^2\kappa_y\le\frac1{1-e_\sigma}\Bigl(\frac{1+2e_D}{(1-e_P)(1-10^{-4})}+\frac{0.006^2}{1-10^{-8}}\Bigr)\le1.029\le1.1,
\end{gather*}
which proves the first claim.

For the second claim, recall that $p$ is symmetric about $0$, and put $\Delta_m=\log(p_{m+1}/p_m)$, so that
$\kappa_m=\Delta_{m-1}-\Delta_m$. If $y\in\mathbb Z$, then $\Delta_{-1}=-\Delta_0$, so $\Delta_0=-\kappa_0/2$
and $\Delta_m=-\kappa_0/2-\sum_{j=1}^m\kappa_j$ for $m\ge0$. If $y\in\mathbb Z+\frac12$, then
$\Delta_{-1/2}=0$ and $\Delta_m=-\sum_j\kappa_j$ over $j=\frac12,\frac32,\dots,m$. In both cases
$|\Delta_m|\le(m+\frac12)\max_j\kappa_j$ for $m\ge0$, and $m<0$ follows by symmetry.
\end{proof}

\subsection{Proof of Theorem~\ref{thm:flow}}
\begin{proof}[Proof of Theorem~\ref{thm:flow}]
The upper bound follows~\cite[Lemmas~4.4(1), 4.5 and~4.7]{FRT26}, with explicit constants; the
lower bound is new. We bound the shares at stages where the prefix sum is close to its mean, show that most stages
have this property, and average~\eqref{eq:fpi} over the order.

Fix $k$ with $M-t\le k<M$, an element $x\in L_k$ and a coordinate $i_0$ with $x_{i_0}\le t-2$. For a
uniformly random order $\pi$ let $s=\pi^{-1}(i_0)$, which is uniform on $[n]$, and for each stage
$s'$ write $i_{s'}=i_{s'}(x)$ for the prefix sum, $N=N_{s'}=s'-1$, and $M_{s'}=(t-1)(s'-1)/2$,
$\sigma_{s'}^2=(s'-1)(t^2-1)/12$ for the mean and variance of the layer sizes of $[t]^{s'-1}$. Put
$u_{s'}=\sqrt{10\log s'}$ and call stage $s'$ \emph{typical} if $|i_{s'}-M_{s'}|\le u_{s'}\sigma_{s'}$.
Let $s_1=10^4+1$. For $s'\ge s_1$ we have $N\ge10^4$,
\begin{equation}\label{eq:window}
u_{s'}\sigma_{s'}+t+2\le0.03\,Nt\qquad\text{and}\qquad\varepsilon_H:=\frac{7.35}{u_{s'}\sqrt N}\le0.00766 .
\end{equation}
Indeed, as $\sigma_{s'}\le t\sqrt{N/12}$ and $t\ge3$, the first inequality follows from
$u_{s'}\sqrt{N/12}+\frac53\le0.03N$; this and the second inequality hold at $s'=s_1$, and they persist
for larger $s'$, because $u_{s'}/\sqrt N$ decreases and $u_{s'}\sqrt N$ increases in $s'$.

\emph{Shares at typical stages.} Let $s'\ge s_1$ be typical and $j\le t-2$. The window $W=[i-\bar j,i+j+1]$ of
Lemma~\ref{lem:Hshares} consists of $t+1$ consecutive ranks and lies in $[i-t+1,i+t]$. For a rank $l$
write $y=l-M_{s'}$ for its centered position, so that $p_l$ is $p_y$ in the notation of
Lemma~\ref{lem:SLCT}. So every defect used is at some $y$ with $|y|\le u_{s'}\sigma_{s'}+t$, every ratio
$p_{l+1}/p_l$ with $l,l+1\in W$ is taken at a centered position $y=l-M_{s'}$ with
$|y|+1\le u_{s'}\sigma_{s'}+t+1$, and $\vartheta_W$ is at most the product of the $t$ factors
$\max\{p_{l+1}/p_l,\,p_l/p_{l+1}\}$ over $l,l+1\in W$. By~\eqref{eq:window} all these ranks lie inside $[0,(t-1)N]$,
so $p>0$ on $W$. As $N\ge10^4$, by~\eqref{eq:window} both claims of Lemma~\ref{lem:SLCT} apply to all of them (for the
second claim, $|y|+1\le u_{s'}\sigma_{s'}+t+2\le0.03\,Nt$):
$\kappa\in[0.9,1.1]\,\sigma_{s'}^{-2}$, and $\log\vartheta_W\le t(u_{s'}\sigma_{s'}+t+\frac12)\cdot1.1/\sigma_{s'}^2$.
With $\sigma_{s'}^2=N(t^2-1)/12\ge Nt^2/13.5$ (as $t^2/(t^2-1)\le\frac98$) and $t+\frac12\le\frac76t$, this gives
$\vartheta_W\le\exp\bigl(1.1(u_{s'}\sqrt{13.5/N}+\frac76\cdot13.5/N)\bigr)\le1.5$, since the right-hand
side decreases in $s'$. Since $t-1\le\omega_j\le t^2/4$ and $t^2/(t^2-1)\le\frac98$,
Lemma~\ref{lem:Hshares} gives
\begin{equation}\label{eq:shareup}
1-a_{s'}\le\frac{t^2}8\cdot\frac{1.1\cdot12}{N(t^2-1)}\,\vartheta_W\le\frac{K_{\mathrm{up}}}{s'-1},\qquad K_{\mathrm{up}}=\tfrac98\cdot1.5\cdot1.1\cdot1.5\le2.8,
\end{equation}
and, as $\omega_j\kappa_{\max}\le\frac98\cdot3\cdot1.1/N\le3.72\cdot10^{-4}$,
\begin{equation}\label{eq:sharelow}
1-a_{s'}\ge\frac{t-1}2\cdot\frac{0.9\cdot12}{N(t^2-1)}\cdot\frac{e^{-\omega_j\kappa_{\max}}}{\vartheta_W}\ge\frac{3.59}{(t+1)(s'-1)}.
\end{equation}

\emph{Typical stages are likely.} Given $s$, the prefix sum $i_{s'}$ for $s'\le s$ is the sum of $x$
over a uniformly random set of $s'-1$ coordinates other than $i_0$, and for $s'>s$ it is $x_{i_0}$ plus such a
sum over $s'-2$ coordinates. For $s'\le s$ its mean differs from $M_{s'}$ by
$\frac{s'-1}{n-1}\,|k-M+\frac{t-1}2-x_{i_0}|\le\frac32(t-1)$, because $-t\le k-M<0$ and $0\le x_{i_0}\le t-2$. For
$s'>s$, with $\gamma=(s'-2)/(n-1)\in[0,1]$, the difference is
$|(1-\gamma)(x_{i_0}-\frac{t-1}2)+\gamma(k-M)|\le t$. In both cases it is at most $2(t-1)$. Since
$\sigma_{s'}\ge t\sqrt{N/13.5}$ and $2\sqrt{13.5}\le7.35$, this is at most $\varepsilon_Hu_{s'}\sigma_{s'}$.
This is the argument of~\cite[proof of Lemma~4.7]{FRT26}, with Hoeffding's inequality, which also holds for
sampling without replacement~\cite[\S6]{Hoe63}, in place of Serfling's bound used
in~\cite[Claim~4.6]{FRT26}. It gives
\[
\Pr(\text{stage $s'$ is not typical})\le2\exp\Bigl(-\frac{2(1-\varepsilon_H)^2u_{s'}^2\sigma_{s'}^2}{N(t-1)^2}\Bigr)
\le2\exp\Bigl(-(1-\varepsilon_H)^2\frac{u_{s'}^2}6\Bigr)=2s'^{-e_H},
\]
with $e_H=\frac{10}6(1-\varepsilon_H)^2\ge1.64$ by~\eqref{eq:window}. Hence
$\sum_{s'\ge s_1}2s'^{-e_H}\le2(s_1-1)^{1-e_H}/(e_H-1)\le0.009$.

\emph{Upper bound.} By~\eqref{eq:fpi}, $f_\pi(x,x+e_{i_0})\le1-a_s(i_s,x_{i_0})$. Averaging over $\pi$, and using
that $s$ is uniform on $[n]$, $1-a\le1$ always and~\eqref{eq:shareup} at typical stages,
\[
\begin{split}
nf^*(x,x+e_{i_0})&\le\sum_{s=1}^n\mathbb E\bigl[1-a_s(i_s,x_{i_0})\bigm|\pi^{-1}(i_0)=s\bigr]
\le s_1-1+\sum_{s=s_1}^n\Bigl(\frac{K_{\mathrm{up}}}{s-1}+2s^{-e_H}\Bigr)\\
&\le s_1-1+K_{\mathrm{up}}\Bigl(\frac1{s_1-1}+\log\frac{n-1}{s_1-1}\Bigr)+0.009\le s_1+2.8\log n .
\end{split}
\]

\emph{Lower bound.} Let $\mathcal E_{\mathrm{typ}}$ be the event that $s\ge n/2$ and every stage $s'\in[s,n]$ is typical. As
$n/2\ge s_1$, $\Pr(\mathcal E_{\mathrm{typ}})\ge\frac12-0.009=0.491$. On $\mathcal E_{\mathrm{typ}}$,~\eqref{eq:sharelow} gives
$1-a_s\ge3.59/((t+1)(n-1))$. For $s'>s$, $x':=1-a_{s'}\le K_{\mathrm{up}}/10^4$ by~\eqref{eq:shareup}, so
$\log a_{s'}\ge-x'/(1-x')$, and $\sum_{s'=s+1}^n\frac1{s'-1}\le\log\frac{n-1}{n/2-1}\le\log2+\frac1{2s_1}$,
as $\log(1+x)<x$ for $x=1/(n-2)$ and $n-2\ge2s_1$.
Hence, as shares with $j_{s'}=t-1$ equal $1$,
\[
\prod_{s'>s}a_{s'}\ge\exp\bigl(-1.0003\cdot2.8\,(\log2+5\cdot10^{-5})\bigr)\ge0.143 .
\]
With $n/((t+1)(n-1))\ge3/(4t)$ this gives
$nf^*(x,x+e_{i_0})\ge0.491\cdot3.59\cdot\frac34\cdot0.143/t\ge0.18/t$. This proves
Theorem~\ref{thm:flow}.
\end{proof}

\begin{remark}\label{rem:flow}
We computed $f^*$ on all edges between $L_k$ and $L_{k+1}$, $M-t\le k<M$, for the following pairs, all far below the range of Theorem~\ref{thm:flow}:
$t=3$ and $n\in\{7,8,9,12,16,20,24,28\}$; $t=4$ and $n\in\{8,10,12,14,16\}$; $t=5$ and $10\le n\le14$;
$t=6$ and $n\in\{6,8,10,12\}$; $t=8$ and $n\in\{8,10\}$; $t=10$ and $n=8$. In these cases $\max nf^*<3$
and $\min tnf^*\ge2.5$, consistent with smallest weights of order $1/(tn)$. Neither bound holds for all $t$ and $n$: for $t=10$ and $n=28$
there are weights with $nf^*>3.5$, and for $t=n=3$ there are weights with $tnf^*=2.25$.
\end{remark}

\subsection{Reversal}\label{sec:reversal}
Let $f$ be a normalized matching flow from $L_k$ to $L_{k+1}$, with rows $1$ and columns
$r_k=\ell_k/\ell_{k+1}$, and put $f^{\mathrm{rev}}(y,x)=f(x,y)/r_k$. Then $\sum_xf^{\mathrm{rev}}(y,x)=1$ for every $y\in L_{k+1}$
and $\sum_yf^{\mathrm{rev}}(y,x)=1/r_k=\rho_k$ for every $x\in L_k$ (here $r_k=\ell_k/\ell_{k+1}=1/\rho_k$, as in
Section~\ref{sec:flow}; the slice ratios $r_w$ of Section~\ref{sec:iso} are ratios of the opposite kind,
upper over lower). So $f^{\mathrm{rev}}$ is a weighting of the reversed graph with
rows $1$ and columns exactly $\rho_k$. For $k<M$ we have $r_k\le1$ (Section~\ref{sec:prelim}), so
$f^{\mathrm{rev}}=f/r_k\ge f$. For $f=f^*$, $M-t\le k<M$ and
$n\ge\max\{20004,\,500+150\log t\}$,
Lemma~\ref{lem:ratio2} with $K=M-k$ gives
$\rho_k-1\le14/(tn)\le0.01$ (for $K=\frac12$ its last claim gives $\rho_k=1$), so $r_k\ge0.99$, and by
Theorem~\ref{thm:flow}
\begin{equation}\label{eq:reversedweights}
\frac{0.18}{tn}\le f^{\mathrm{rev}}(y,x)\le\frac{1.0102\,(10^4+1+2.8\log n)}n .
\end{equation}

\section{A container lemma under a weighted condition}\label{sec:container}

In this section we show that the graph container lemma of~\cite[Lemma~4.1]{JPS} remains valid when
its local degree condition is replaced by a condition on a weighting of the edges. The proof is that
of~\cite{JPS}: the weighting argument of~\cite[Proposition~4.3]{JPS},
and its use in~\cite[Proposition~4.8(c)]{JPS}, run with a general weighting $f(x,y)$ in place of
$1/d(x)$. We allow column sums larger than $1$, which is needed in Section~\ref{sec:neardual}. The
summation over $\varkappa$ follows their derivation of~\cite[Lemma~4.1]{JPS} from~\cite[Lemma~4.2]{JPS},
and the two cases of the final count follow the proof of~\cite[Lemma~4.2]{JPS} in~\cite[\S4.2]{JPS}. The
approximation step is proved in Appendix~\ref{app:approx}.

\subsection{Two layers}
Let $\Sigma$ be a connected bipartite graph on $X\cup Y$ with all degrees in $[\delta d,d]$, where
$\delta\ge0.49$ and $d\ge10^4$, and with codegrees at most $1$. For $1\le\rho\le2$, $0<c\le1\le C\le d$
and $\lambda\in[\frac12,1]$ we say that $\Sigma$ satisfies \emph{condition~(W$_\rho$)} if there is a
weighting $f:E(\Sigma)\to[c/d,C/d]$ such that
\[
\sum_{y\sim x}f(x,y)=1\quad\text{for all }x\in X,\qquad\lambda\le\sum_{x\sim y}f(x,y)\le\rho\quad\text{for all }y\in Y.
\]
The local degree condition~\cite[condition~(15)]{JPS} asks that $d(x)\ge d(y)$ whenever $x\in X$ and $y\in Y$ are
adjacent; under it, $f(x,y)=1/d(x)$ has rows $1$, columns in $[\delta,1]$ and weights in
$[1/d,1/(\delta d)]$, so it satisfies (W$_1$) with $c=1$, $C=1/\delta$ and $\lambda=\delta$ when
$\delta\ge\frac12$. For $A\subseteq X$ let $[A]=\{x\in X:N(x)\subseteq N(A)\}$ be its closure, and
put
\[
a=|[A]|,\qquad g=|N(A)|,\qquad\tau=\tau_\rho(A)=\rho g-a,\qquad\varkappa=|\nabla(N(A),X\setminus[A])|,
\]
where $\nabla(P,Q)$ is the set of edges between $P$ and $Q$. For $\rho=1$ we also write
$\tau_A=\tau_1(A)=g-a$. A set $A\subseteq X$ is \emph{2-linked} if it is non-empty and connected in the graph on $X$
in which two vertices are adjacent when they have a common neighbor in $\Sigma$; the same definition
applies to subsets of $Y$. For two consecutive layers of $[t]^n$, with either layer in the role of $X$,
this agrees with 2-linkedness in the Hasse diagram by Lemma~\ref{lem:link}. Let $\mathcal G(a,g)$ be the
family of 2-linked sets $A\subseteq X$ with these values of $a$ and $g$. For $U\subseteq X$ and $V\subseteq Y$ let $f(U,V)=\sum f(x,y)$, the sum over the
edges between $U$ and $V$. Throughout, $\Lambda=\log d$.

\begin{lemma}[{weighted form of~\cite[Lemma~4.1]{JPS}}]\label{lem:container}
Let $\Sigma$ satisfy (W$_\rho$) with constants $c,C,\lambda$, let $\varepsilon_0=9\cdot10^{-6}$ and
$\gamma=\lambda/16$. If
\begin{equation}\label{eq:containerhyp}
\text{(H1)}\ \ \frac{C}{c\lambda}\Lambda^3\le\varepsilon_0d,\qquad\text{(H2)}\ \ \tau\ge\frac{g\Lambda^3}{\varepsilon_0d^2}\qquad\text{and}\qquad\text{(H3)}\ \ \tau\ge\frac{\Lambda^2}{\varepsilon_0},
\end{equation}
then $|\mathcal G(a,g)|\le|Y|\,2^{\rho g-\gamma\tau/\Lambda}$.
\end{lemma}

\begin{proof}
Let $\delta'=\frac16$, $\mu=4$ and $\psi_0=\lambda\delta'd/(\mu C\Lambda)$, so that $C\psi_0/d=\lambda\delta'/(\mu \Lambda)$.

\emph{Edges leaving the closure.} This replaces~\cite[Proposition~4.3]{JPS}. Since $N([A])=N(A)$
and the rows sum to $1$,
\[
a=\sum_{x\in[A]}\sum_{y\sim x}f(x,y)=\sum_{y\in N(A)}\Bigl(\sum_{x\sim y}f(x,y)-\sum_{x\sim y,\ x\notin[A]}f(x,y)\Bigr)\le\rho g-\frac cd\,\varkappa,
\]
so $\varkappa\le d\tau/c$; also $\varkappa\le dg$. The same computation gives $f(X\setminus[A],N(A))\le\rho g-a=\tau$.

\emph{Approximation.} The quantity $G_2$ defined below is the saving over the trivial bound $2^{\rho g}$
that we obtain for each fixed approximation. As in~\cite[Definition~4.6]{JPS}, a \emph{$\psi_0$-approximation} of $A$ is a pair $(S,F)$ with $F\subseteq N(A)$,
$S\supseteq[A]$, $d_F(u)\ge d(u)-\psi_0$ for every $u\in S$, and $d_S(v)\le\psi_0$ for every
$v\in Y\setminus F$. By Lemma~\ref{lem:approx} (Appendix~\ref{app:approx}), for each $\varkappa\ge1$ the sets $A\in\mathcal G(a,g)$ with
this $\varkappa$ have $\psi_0$-approximations from a family of at most $|Y|\,2^{0.453\,G_2}$ pairs, where
\[
G_2=\frac{\lambda\delta'\tau}\Lambda\Bigl[1-\frac{\delta'}{\mu \Lambda}-\frac1{\mu(1-\lambda\delta'/(\mu \Lambda))}\Bigr]\ge0.124\,\frac{\lambda\tau}\Lambda .
\]
There are at most $d\tau/c+1\le d^2\tau$ values of $\varkappa\ge1$, since
$d\tau/c\le\lambda\varepsilon_0d^2\tau/(C\Lambda^3)\le d^2\tau/2$ by (H1) and $\tau\ge2$ by (H3); this costs a factor
$2^{0.005G_2}$ by (H3), since $\tau/(\Lambda\log(d^2\tau))\ge2.9\cdot10^4$ for $\tau\ge \Lambda^2/\varepsilon_0$ and $\Lambda\ge9.2$
(the left side is increasing in $\tau$, and at $\tau=\Lambda^2/\varepsilon_0$ it is increasing in $\Lambda$).

It remains to show that a fixed pair $(S,F)$ is the $\psi_0$-approximation of at most
$2^{\rho g-G_2}$ sets $A\in\mathcal G(a,g)$.

\emph{Case~1: $g-|F|\le\delta'\tau/\Lambda$.} Cases~1 and~2 are the two cases of~\cite[\S4.2]{JPS}. Since $C\ge1$, $\lambda\le1$ and $\Lambda\ge9.2$, we have
$\psi_0\le d/(24\Lambda)<\delta d$, so every $u\in S$ has $d_F(u)\ge d(u)-\psi_0>0$, that is, a neighbor in
$F\subseteq N(A)$. Hence $|S|\le d|F|\le dg$ and $|N(S)|\le d|S|\le d^2g$. Specify $N(A)\setminus F$ as a subset of $N(S)$. Since $g/\tau\le\varepsilon_0d^2/\Lambda^3$
by (H2), this costs at most
\[
\binom{d^2g}{\le\delta'\tau/\Lambda}\le\exp\Bigl\{\frac{\delta'\tau}{\Lambda}\log\frac{e\varepsilon_0d^4}{\delta'\Lambda^2}\Bigr\}\le e^{4\delta'\tau}.
\]
This determines $N(A)$, hence $[A]$, and $A\subseteq[A]$ costs a further $2^a=2^{\rho g-\tau}$. In total
there are at most $2^{\rho g-\tau(1-4\delta'/\log2)}=2^{\rho g-0.0382\tau}\le2^{\rho g-G_2}$ sets, since
$G_2\le\lambda\delta'\tau/\Lambda\le0.0382\tau$.

\emph{Case~2: $g-|F|>\delta'\tau/\Lambda$.} We specify $A$ as a subset of $S$ and bound $|S|$; this
replaces~\cite[Proposition~4.8(c)]{JPS}. Each $x\in S\setminus[A]$ has $f(x,F)\ge1-C\psi_0/d$, and these
edges go from $X\setminus[A]$ into $N(A)$, so $|S\setminus[A]|\le\tau/(1-C\psi_0/d)$. The edge sets
$(S\setminus[A])\times F$ and $(X\setminus S)\times(N(A)\setminus F)$ are disjoint subsets of
$(X\setminus[A])\times N(A)$. Since the rows sum to $1$,
\[
|S|=a+f(S\setminus[A],F)+f(S\setminus[A],Y\setminus F)\le a+\tau-f(X\setminus S,N(A)\setminus F)+|S\setminus[A]|\,\frac{C\psi_0}d .
\]
Each $v\in N(A)\setminus F$ has at most $\psi_0$ neighbors in $S$, so $f(X\setminus S,v)\ge\lambda-C\psi_0/d$,
and therefore $f(X\setminus S,N(A)\setminus F)\ge(\lambda-C\psi_0/d)\,\delta'\tau/\Lambda$. With
$C\psi_0/d=\lambda\delta'/(\mu \Lambda)$ this gives $|S|\le\rho g-G_2$, and specifying $A\subseteq S$ costs at most
$2^{|S|}$. The numerical bound on $G_2$ uses $\Lambda\ge\log10^4\ge9.2$.

\emph{Conclusion.} If $\varkappa=0$, no edge leaves $[A]\cup N(A)$, which is then a union of components of
the connected graph $\Sigma$, so $[A]=X$, and there are at most $2^a=2^{\rho g-\tau}$ such sets.
Combining the cases,
\[
|\mathcal G(a,g)|\le|Y|\,2^{\rho g-G_2}\bigl(2^{0.458G_2}+1\bigr)\le|Y|\,2^{\rho g-0.54G_2}\le|Y|\,2^{\rho g-\lambda\tau/(16\Lambda)},
\]
where the $+1$ costs at most one bit, which is at most $0.001G_2$ by (H3), and
$0.54\cdot0.124\ge\frac1{16}$.
\end{proof}

\subsection{Three layers}
For the reduction to the central layers we also need to count sets $A$ in a middle layer weighted by
the number of sets below them. Let $N\ge10^4$, $3\le t\le N$, $M=M(N)=(t-1)N/2$, and let $T$ be an integer
with $M-t+2\le T<M+1$. Put $Z=L_{T-2}$, $X=L_{T-1}$, $Y=L_T$ in $[t]^N$, let
$\inter(A)=\{z\in Z:N^+(z)\subseteq A\}$ for $A\subseteq X$, and for $z\in Z$ let
\[
\Phi_Z(z)=\sum_{D\ni z}2^{-|N^+(D)|},\qquad\Phi_Z^*=\max_{z\in Z}\Phi_Z(z),
\]
the sum being over all 2-linked $D\subseteq Z$ that contain $z$.

\begin{lemma}\label{lem:threeL}
Suppose that the graph $X\cup Y$ is connected, has all degrees in $[0.49N,N]$ and codegrees at most $1$,
and satisfies (W$_1$) with $d=N$ and constants $c,C,\lambda$, and let $a$,
$g$ be such that~\eqref{eq:containerhyp} holds with $\tau=\tau_A=g-a$. Then
\[
\sum_{A\in\mathcal G(a,g)}2^{|\inter(A)|}\le|Y|\,2^{\,g-\lambda \tau_A/(16\log N)}\,e^{Ng\Phi_Z^*}.
\]
\end{lemma}

\begin{proof}
We run the proof of Lemma~\ref{lem:container} for the graph $X\cup Y$; only the final count for a fixed
approximation changes. In Case~1 the sets $A$ range over subsets of $P=[A]$, which is determined, and in
Case~2 over subsets of $P=S$; in both cases $|P|\le g$. If $\varkappa=0$, then $[A]=X$ as in the
conclusion of that proof, and the sets $A$ range over subsets of $P=[A]$, with $|P|=a\le g$. For any $P\subseteq X$,
\[
\sum_{A\subseteq P}2^{|\inter(A)|}=\#\{(A,B):B\subseteq Z,\ N^+(B)\subseteq A\subseteq P\}=\sum_{B:\,N^+(B)\subseteq P}2^{|P|-|N^+(B)|}.
\]
Split $B$ into its 2-linked components; they have disjoint sets of upper covers (Lemma~\ref{lem:link}),
and each lies in $N^-(P)$: every $z\in Z$ has an upper cover, since $T-2<(t-1)N$, so $z\in B$ forces
$\emptyset\ne N^+(z)\subseteq P$. Since every element of $[t]^N$ has at most $N$ lower covers,
$|N^-(P)|\le N|P|$. So the last sum is at most
$2^{|P|}\prod_D\bigl(1+2^{-|N^+(D)|}\bigr)\le2^{|P|}\exp\bigl(\sum_{z\in N^-(P)}\Phi_Z(z)\bigr)\le2^{|P|}e^{N|P|\Phi_Z^*}$,
the product being over the 2-linked $D\subseteq N^-(P)$. Hence every count of the proof of
Lemma~\ref{lem:container} acquires the factor $e^{Ng\Phi_Z^*}$, and nothing else changes.
\end{proof}

In~\cite{JPS} the corresponding step is a three-layer container lemma~\cite[Lemmas~4.9--4.11]{JPS}, which
also gains from the closure of $B$. We do not need that gain.

\section{Near-full sets and phase duality}\label{sec:neardual}

By~\eqref{eq:tAiso}, a set $A\subseteq L_k$ with $k<M$ whose closure is at most half the layer has
$\tau_A\ge1.89|[A]|/(tn)$, which is what the container lemma needs as long as $t\log^3n\ll n$. For a
set whose closure fills most of $L_k$, however, the only general bound is
$\tau_A\ge(\rho_k-1)|[A]|$, which is of order $(M-k)|[A]|/(t^2n)$ by Lemma~\ref{lem:ratio2}. In this
section we bound the total weight of such \emph{near-full} sets directly, by exchanging the roles of
the two layers. This is the phase duality of Section~\ref{sec:ideas}: the near-full sets in $L_k$ are
described by a polymer gas in $L_{k+1}$, which lives in a graph with column sums $\rho_k>1$.

Sections~\ref{sec:dualnotation}--\ref{sec:threelayersdual} are general; Sections~\ref{sec:standing}
and~\ref{sec:dualgas} are specific to $[t]^n$.

\subsection{Notation}\label{sec:dualnotation}
Let $\Sigma$ be a finite bipartite graph with parts $X$ and $Y$, and write $\ell_X=|X|$ and $\ell_Y=|Y|$.
For $S\subseteq X$ or $S\subseteq Y$ let $N(S)$ be its neighborhood. For $A\subseteq X$ let
$[A]=\{x\in X:N(x)\subseteq N(A)\}$ be its closure. Non-empty subsets of $X$ or of $Y$ are \emph{2-linked} if
they are connected in the graph in which two vertices of the same part are adjacent when they have a
common neighbor; this is the definition of Section~\ref{sec:container}, here for any bipartite graph. Every $B\subseteq Y$ is the disjoint union of its maximal 2-linked subsets, its \emph{components}.
Distinct components have disjoint neighborhoods, since a common neighbor would link them. Hence
$|N(B)|=\sum_i|N(B_i)|$ for the components $B_i$ of $B$.

We use two identities. For $A\subseteq X$ put $U=Y\setminus N(A)$. Then
\begin{equation}\label{eq:closure-dual}
[A]=X\setminus N(U),
\end{equation}
because $N(x)\subseteq N(A)$ if and only if $N(x)\cap U=\emptyset$. Also, for $A\subseteq X$ and
$B\subseteq Y$,
\begin{equation}\label{eq:indep}
B\cap N(A)=\emptyset\iff A\cap N(B)=\emptyset .
\end{equation}

\subsection{Two layers}

\begin{lemma}\label{lem:D1}
Let $\mathcal C$ be the family of non-empty 2-linked sets $D\subseteq Y$ with $|N(D)|<\ell_X/2$. Then
\[
\sum_{\substack{A\subseteq X\\ |[A]|>\ell_X/2}}2^{-|N(A)|}\le2^{-(\ell_Y-\ell_X)}\exp\Bigl(\sum_{D\in\mathcal C}2^{-|N(D)|}\Bigr).
\]
\end{lemma}

\begin{proof}
Multiplying by $2^{\ell_Y}$, the left side becomes the number of pairs $(A,B)$ with $A\subseteq X$,
$|[A]|>\ell_X/2$ and $B\subseteq Y\setminus N(A)$. For such a pair, $B\subseteq U=Y\setminus N(A)$, so
by~\eqref{eq:closure-dual}
\[
|N(B)|\le|N(U)|=\ell_X-|[A]|<\ell_X/2 .
\]
By~\eqref{eq:indep}, $A\subseteq X\setminus N(B)$. Dropping the condition on $[A]$, the number of pairs is
therefore at most
\[
\sum_{\substack{B\subseteq Y\\|N(B)|<\ell_X/2}}2^{\ell_X-|N(B)|}.
\]
Every component $D$ of such a $B$ satisfies $|N(D)|\le|N(B)|<\ell_X/2$, so it lies in $\mathcal C$, and
$B$ is determined by its set of components. Since $|N(B)|$ is the sum of $|N(D)|$ over the components,
\[
\sum_{\substack{B\subseteq Y\\|N(B)|<\ell_X/2}}2^{-|N(B)|}\le\sum_{\mathcal F\subseteq\mathcal C}\ \prod_{D\in\mathcal F}2^{-|N(D)|}
=\prod_{D\in\mathcal C}\bigl(1+2^{-|N(D)|}\bigr)\le\exp\Bigl(\sum_{D\in\mathcal C}2^{-|N(D)|}\Bigr),
\]
where $\mathcal F=\emptyset$ accounts for $B=\emptyset$. Multiplying by $2^{\ell_X-\ell_Y}$ gives the lemma.
\end{proof}

\begin{remark}\label{rem:D1}
Near-full polymers are perturbations of the \emph{other} ground state, in which all of $X$ is
occupied. Lemma~\ref{lem:D1} says that their total weight, relative to the ground state in which all of
$Y$ is occupied, is at most $2^{-(\ell_Y-\ell_X)}$ times the partition function of the polymer gas on
$Y$ with the usual weights and with polymers $D$ with $|N(D)|<\ell_X/2$ only. For $X=L_{M-K}$ and
$Y=L_{M-K+1}$, Lemma~\ref{lem:ratio2} gives $\ell_Y-\ell_X\ge4.5(2K-1)\ell_X/(t^2n)$, and
Lemma~\ref{lem:dualgas} shows that the dual sum is much smaller than this when $K$ is small.
\end{remark}

\subsection{Three layers}\label{sec:threelayersdual}
Now let $Z$, $X$, $Y$ be three consecutive layers of a graded poset, write $N^+$ and $N^-$ for upper
and lower covers, and put $\ell_Z=|Z|$, $\ell_X=|X|$, $\ell_Y=|Y|$. For $A\subseteq X$ let
$[A]=\{x\in X:N^+(x)\subseteq N^+(A)\}$ and $\inter(A)=\{z\in Z:N^+(z)\subseteq A\}$.
In the reduction to the central layers the polymers are non-empty 2-linked sets $A\subseteq X$ with weight
$2^{|\inter(A)|-|N^+(A)|}$.

\begin{lemma}\label{lem:D13}
With $\mathcal C$ as in Lemma~\ref{lem:D1} for the graph between $X$ and $Y$,
\[
\sum_{\substack{A\subseteq X\\ |[A]|>\ell_X/2}}2^{|\inter(A)|-|N^+(A)|}
\le2^{-(\ell_Y-\ell_X)}\exp\Bigl(\sum_{D\in\mathcal C}2^{-|N^-(D)|}\Bigr)\sum_{B\subseteq Z}2^{-|N^+(B)|}.
\]
\end{lemma}

\begin{proof}
Since $2^{|\inter(A)|}$ counts the sets $B\subseteq\inter(A)$ and
$2^{\ell_Y-|N^+(A)|}$ counts the sets $D\subseteq Y\setminus N^+(A)$, the left side times $2^{\ell_Y}$
is the number of triples $(A,B,D)$ with $|[A]|>\ell_X/2$, $B\subseteq\inter(A)$ and
$D\subseteq Y\setminus N^+(A)$. Here $B\subseteq\inter(A)$ means $N^+(B)\subseteq A$, and
$D\cap N^+(A)=\emptyset$ means $A\cap N^-(D)=\emptyset$. As in the proof of Lemma~\ref{lem:D1},
$|[A]|>\ell_X/2$ forces $|N^-(D)|<\ell_X/2$. Given $B$ and $D$, the set $A$ satisfies
$N^+(B)\subseteq A\subseteq X\setminus N^-(D)$, so there are at most $2^{\ell_X-|N^-(D)|-|N^+(B)|}$
choices. Hence the left side is at most
\[
2^{\ell_X-\ell_Y}\sum_{\substack{D\subseteq Y\\|N^-(D)|<\ell_X/2}}2^{-|N^-(D)|}\ \sum_{B\subseteq Z}2^{-|N^+(B)|},
\]
and the sum over $D$ is bounded as in the proof of Lemma~\ref{lem:D1}.
\end{proof}

The last factor is the two-layer partition function of $Z\cup X$:
$\sum_{B\subseteq Z}2^{-|N^+(B)|}=\alpha(Z\cup X)/2^{\ell_X}$, where $\alpha(Z\cup X)$ is the number of
antichains in $Z\cup X$. Indeed, each antichain is $B\cup A'$ with $B\subseteq Z$ and
$A'\subseteq X\setminus N^+(B)$.

When the factor $\alpha(Z\cup X)/2^{\ell_X}$ is bounded by a cluster expansion, its polymers
$B\subseteq Z$ split in the same way into near-full ones (handled by Lemma~\ref{lem:D1} for the
graph between $Z$ and $X$) and the others. If every element of $Z$ has an upper cover, as in all our
applications, then among the components of one $B$ at most one can be near-full, because components
have disjoint upper neighborhoods and hence disjoint closures.

\subsection{Consequences of the range}\label{sec:standing}
From here on $n$ and $t$ are integers that satisfy the hypothesis of Theorem~\ref{thm:uniform} with
\begin{equation}\label{eq:range}
3\le t\le\frac{n}{C_0\log^4n},\qquad C_0=3\cdot10^8.
\end{equation}
Let $\varepsilon_0=9\cdot10^{-6}$ be as in Lemma~\ref{lem:container}, and let
$C_f(N)=10^4+1+2.8\log N$, so that $C_f(N)/N$ is the upper bound of Theorem~\ref{thm:flow} in $[t]^N$.
The layer graphs we use live in $[t]^N$ with $n\le N\le2n$ (Lemma~\ref{lem:embed}), and~\eqref{eq:range}
is used only through the following lemma.

\begin{lemma}\label{lem:range}
Assume~\eqref{eq:range} and let $N\in[n,2n]$. Then:
\begin{enumerate}[label=(\roman*),leftmargin=2.5em]
\item $N\ge10^{15}$ and $N\ge4\cdot10^{14}\,t$; in particular $N\ge\max\{20004,\,501+150\log t,\,24t+18\}$, so
Theorems~\ref{thm:iso} and~\ref{thm:flow}, Lemmas~\ref{lem:ratio2}, \ref{lem:expansion}
and~\ref{lem:thetaclusters}, and Section~\ref{sec:reversal} (in particular~\eqref{eq:reversedweights}
and $r_k\ge0.99$) apply in $[t]^N$;
\item $N/t\ge10^9\log^3N$;
\item $5.62\,C_f(N)\,t\log^3N\le\varepsilon_0N$; hence, as $1.0102/0.18\le5.62$, hypothesis (H1) of
Lemma~\ref{lem:container} with $d=N$ holds for every weighting with $c\ge0.18/t$ and
$C/\lambda\le1.0102\,C_f(N)$, in particular for the averaged Harper flow between central layers
($C=C_f(N)$, $\lambda=r_k\ge0.99$) and for its reversal ($C=1.0102\,C_f(N)$, $\lambda=1$);
\item $240\,t\log^4N\le\varepsilon_0N$;
\item every layer $L_k$ of $[t]^N$ with $|k-M(N)|\le t$ has $\ell_k\ge t^N/(2tN)\ge2^{N/2}t^2$.
\end{enumerate}
\end{lemma}

Item (iv) gives (H2) for near-full sets far from the middle, where only the layer ratio is available
(Corollary~\ref{cor:nearfull}). Apart from the convenience bound $N\ge10^{15}$ in (i), item (iii) is
the only item that determines $C_0$, and (iii) and (iv) are the only items that need the order
$\log^4n$ in~\eqref{eq:range}.

\begin{proof}
Let $\Lambda_n=\log n$ and $N=xn$ with $1\le x\le2$. By~\eqref{eq:range}, $n\ge3C_0\Lambda_n^4$ (and $n\ge2$, so that
$\Lambda_n>0$), so $n\ge1.32\cdot10^{15}$, $\Lambda_n\ge34.8$ and $N/t\ge n/t\ge C_0\Lambda_n^4\ge4\cdot10^{14}$, which gives (i). As
$\log N=\Lambda_n+\log x$ and $\Lambda_n\ge4$, we have $(\log N/\Lambda_n)^m\le x^{m/\Lambda_n}\le x$ for $m\le4$. Hence, as
$C_0\Lambda_n\ge10^{10}$ and $\log^3N\le2\Lambda_n^3$,
$N/t\ge C_0\Lambda_n^4\ge2\cdot10^9\Lambda_n^3\ge10^9\log^3N$, which is (ii);
$\varepsilon_0N/(240\,t\log^4N)\ge\varepsilon_0(n/t)/(240\Lambda_n^4)\ge\varepsilon_0C_0/240>11$, which gives (iv); and the
left side of (iii) divided by the right side is at most
$5.62\,C_f(N)/(\varepsilon_0C_0\Lambda_n)\le5.62\,(10^4+3.8+2.8\Lambda_n)/(\varepsilon_0C_0\Lambda_n)$ (as
$\log N\le\Lambda_n+\log2$ and $2.8\log2\le2.8$), which decreases in
$\Lambda_n$ and is less than $0.61$ at $\Lambda_n=34.8$. The second part of (iii) follows from
$C/(c\lambda)\le1.0102\,C_f(N)\,t/0.18$. For (v), the largest layer of $[t]^N$ has at least
$t^N/((t-1)N+1)\ge t^N/(tN)$ elements, and by Lemma~\ref{lem:ratio2} (and the mirror) the ratios of
consecutive layer sizes between it and $L_k$ are at most $1+7(2K-1)/(t^2N)$, $K\le t$, so they multiply
to at most $e^{7/N}\le2$; finally $t^{N-3}\ge3^{N-3}\ge2N\cdot2^{N/2}$.
\end{proof}

\subsection{The dual gas}\label{sec:dualgas}
Let $N\in[n,2n]$, so that Lemma~\ref{lem:range} applies, and work in $[t]^N$, with $M=M(N)$ and $\ell_k=|L_k|$.
For $K\in\frac12\mathbb Z$ with $1\le K\le t$ and $M-K\in\mathbb Z$ let $k=M-K$,
$X=L_k$ and $Y=L_{k+1}$, and let $\mathcal C_K$ be the family of non-empty 2-linked $D\subseteq Y$ with
$|N^-(D)|<\ell_k/2$, as in Lemma~\ref{lem:D1}. Let $\gamma_0=\frac1{16}$ be the constant $\gamma$ of
Lemma~\ref{lem:container} for $\lambda=1$, and put
\[
K_1=K_1(N)=\frac{\gamma_0t}{30\log N}=\frac t{480\log N}
\]
(the factor $30$ makes $28K_1\le\frac{1.89}2\gamma_0t/\log N$, which is used in the proof of
Lemma~\ref{lem:dualgas}).

\begin{lemma}\label{lem:dualgas}
Let $N\in[n,2n]$ and $1\le K\le K_1(N)$. Then for every $y\in L_{k+1}$,
\[
\sum_{D\in\mathcal C_K,\ D\ni y}2^{-|N^-(D)|}\le2^{-N/3}.
\]
\end{lemma}

\begin{proof}
We use the reversed graph $\Sigma$ with $X'=L_{k+1}$, $Y'=L_k$ and the down-neighborhoods. Every
element of $L_{k+1}$ has at least $(k+1)/(t-1)\ge N/2-1$ lower covers, every element of $L_k$ has at
most $N$ and at least $(N-3)/2\ge0.49N$ upper covers, and two elements of $L_{k+1}$ have at most one common lower cover
(Lemma~\ref{lem:link} and the mirror). So $\Sigma$ satisfies the degree bounds of Section~\ref{sec:container} with
$d=N$, and it is connected: two elements of $L_k$ are joined by a sequence of unit transfers
$x\mapsto x+e_i-e_j$ with $x_i\le t-2$ and $x_j\ge1$, each realized by the path $x,x+e_i,x+e_i-e_j$
through a common upper cover, and every element of $L_{k+1}$ has a lower cover. By Section~\ref{sec:flow}, the reversed
averaged Harper flow is a weighting of $\Sigma$ with rows $1$, columns exactly $\rho=\rho_k=|X'|/|Y'|$,
and weights in $[c/N,C/N]$ with $c=0.18/t$ and $C=1.0102\,C_f(N)$ by~\eqref{eq:reversedweights}. So
(W$_\rho$) holds with $\lambda=1$. For $D\subseteq L_{k+1}$ write $a_D=|[D]|$, the closure in $\Sigma$,
and $g_D=|N^-(D)|$. Group the sets $D\ni y$ by their size $b$.

\emph{Case $b\le N/10$.} By Lemma~\ref{lem:expansion}(a) for lower covers, $|N^-(D)|\ge b(N-2-b)/2$.
At most $(4eN^2)^{b-1}$ 2-linked sets of size $b$ contain $y$~\cite[Lemma~5.6]{JPS}, so these sets
contribute at most $\sum_{b\ge1}(4eN^2)^{b-1}2^{-b(N-2-b)/2}\le2^{-N/2+2}$.

\emph{Case $N/10<b\le N^4$.} By Lemma~\ref{lem:expansion}(b), $|N^-(D)|\ge Nb/(18t)$, and these sets
contribute at most $\sum_{b>N/10}(4eN^2)^b2^{-Nb/(18t)}\le2^{-N}$, because $N/(18t)\ge2\log_2(4eN^2)+20$
by Lemma~\ref{lem:range}(ii).

\emph{Case $b>N^4$.} Since $D\in\mathcal C_K$, the normalized matching property gives
$a_D\le\rho g_D<\rho\ell_k/2=\ell_{k+1}/2$. So~\eqref{eq:isodown} applies to $[D]\subseteq L_{k+1}$, and since
$N^-([D])=N^-(D)$,
\[
g_D\ge\frac{a_D}\rho+\frac{1.89\,a_D}{tN},\qquad\text{hence}\qquad\tau_\rho=\rho g_D-a_D\ge\frac{1.89\,a_D}{tN}.
\]
We check the hypotheses~\eqref{eq:containerhyp} of Lemma~\ref{lem:container}. (H1) holds by Lemma~\ref{lem:range}(iii). If
$g_D\le2a_D$, then $\tau_\rho\ge0.945g_D/(tN)\ge g_D\log^3N/(\varepsilon_0N^2)$ by Lemma~\ref{lem:range}(ii); if $g_D>2a_D$, then
$\tau_\rho\ge g_D/2$. So (H2) holds, and (H3) holds because $\tau_\rho\ge1.89a_D/(tN)\ge1.89N^3/t$, which is at least
$\log^2N/\varepsilon_0$ by Lemma~\ref{lem:range}(ii). So, for each pair of values of $(a_D,g_D)$,
\[
\sum_{D\in\mathcal G(a_D,g_D)}2^{-g_D}\le|L_k|\,2^{(\rho-1)g_D-\gamma_0\tau_\rho/\log N}.
\]
By Lemma~\ref{lem:ratio2}, $\rho-1\le7(2K-1)/(t^2N)\le14K_1/(t^2N)$. If $g_D\le2a_D$, this and
$28K_1=28\gamma_0t/(30\log N)\le1.89\gamma_0t/(2\log N)$ give
$(\rho-1)g_D\le28K_1a_D/(t^2N)\le\frac{\gamma_0}2\cdot\frac{1.89a_D}{tN\log N}\le\frac{\gamma_0\tau_\rho}{2\log N}$.
If $g_D>2a_D$, then $(\rho-1)g_D\le14K_1g_D/(t^2N)\le\gamma_0g_D/(2tN\log N)\le\gamma_0\tau_\rho/(2\log N)$ as well. Hence
each pair contributes at most $t^N2^{-\gamma_0\tau_\rho/(2\log N)}\le t^N2^{-1.89\gamma_0N^3/(2t\log N)}$, and
summing over the at most $t^{2N}$ pairs gives at most $2^{-N}$, since
$1.89\gamma_0N^3/(2t\log N)\ge0.05\cdot10^9N^2\log^2N\ge3N\log_2t+N$ by Lemma~\ref{lem:range}(ii).
\end{proof}

\begin{corollary}\label{cor:nearfull}
Let $N\in[n,2n]$, let $K\in\frac12\mathbb Z$ with $1\le K\le t$ and $M-K\in\mathbb Z$, and
let $k=M-K$. Then
\[
\sum_{\substack{A\subseteq L_k\\|[A]|>\ell_k/2}}2^{-|N^+(A)|}\le2^{-\ell_k/(16t^2N\log N)},
\]
where the sum is over all sets $A$ if $K\le K_1(N)$, and over 2-linked sets $A$ if $K>K_1(N)$. In
particular, in both cases the bound holds for the sum over 2-linked sets $A$.
\end{corollary}

\begin{proof}
If $K\le K_1$, Lemmas~\ref{lem:D1} and~\ref{lem:dualgas} bound the sum by
$2^{-D_0}\exp(\ell_{k+1}2^{-N/3})\le2^{-D_0/2}\le2^{-2.25\ell_k/(t^2N)}$, where
$D_0=\ell_{k+1}-\ell_k\ge4.5\ell_k/(t^2N)$ by Lemma~\ref{lem:ratio2}, and
$(\log_2e)\,\ell_{k+1}2^{-N/3}\le D_0/2$ because $\ell_{k+1}\le2\ell_k$ and $2^{N/3}\ge6t^2N$ for $N\ge10^4$
and $t\le N$.

If $K>K_1$, we use the averaged Harper flow in the graph $L_k\cup L_{k+1}$ itself, which satisfies the
structural conditions of Section~\ref{sec:container} (see Section~\ref{sec:centralgraphs}). By
Theorem~\ref{thm:flow} it satisfies (W$_1$) with $c=0.18/t$, $C=C_f(N)$ and
$\lambda=r_k\ge0.99$, so Lemma~\ref{lem:container} applies with $\gamma\ge0.99/16$ once its hypotheses
hold; (H1) holds by Lemma~\ref{lem:range}(iii). For $A$
in the sum, $a=|[A]|>\ell_k/2$, so $g\le\ell_{k+1}\le1.005\,\ell_k<2.01a$, as $\rho_k\le1+14/(tN)\le1.005$ by Lemma~\ref{lem:ratio2} (see
Section~\ref{sec:reversal}), and
the same lemma gives
\[
\tau_A\ge(\rho_k-1)a\ge\frac{4.5(2K-1)a}{t^2N}\ge\frac{2K_1g}{t^2N}=\frac{\gamma_0\,g}{15\,tN\log N}.
\]
So (H2) holds by Lemma~\ref{lem:range}(iv), and (H3) holds because also
$\tau_A\ge4.5a/(t^2N)\ge2.25\ell_k/(t^2N)\ge\log^2N/\varepsilon_0$, as $\ell_k/(t^2N)\ge2^{N/2}/N$
by Lemma~\ref{lem:range}(v). Summing
the bound of Lemma~\ref{lem:container} over the at most $t^{2N}$ pairs $(a,g)$ gives at most
\[
t^{3N}2^{-(0.99/16)\cdot2.25\ell_k/(t^2N\log N)}\le2^{-\ell_k/(16t^2N\log N)},
\]
since $0.99\cdot2.25/16-1/16\ge0.07$ and $0.07\,\ell_k/(t^2N\log N)\ge0.07\cdot2^{N/2}/N^2\ge3N\log_2t$ by
Lemma~\ref{lem:range}(v).
\end{proof}

\section{Reduction to the central layers}\label{sec:reduce}

In this section we show that almost every antichain of $[t]^n$ lies in the three central layers,
or in the four central layers when $(t-1)n$ is odd (Theorem~\ref{thm:reduce}). Throughout this section
and the next we assume~\eqref{eq:range}, so that Lemma~\ref{lem:range} applies to every $N\in[n,2n]$.

Each Koteck\'y--Preiss check below splits 2-linked sets $A\subseteq L_k$, $k=M-K$, into the four
regimes of Table~\ref{tab:regimes} (Section~\ref{sec:centralgraphs}).

\subsection{The graphs between central layers}\label{sec:centralgraphs}
Let $N\in[n,2n]$, write $M=M(N)=(t-1)N/2$, which may be a half-integer, and let $k$ be an integer
with $M-t\le k<M$. Every element of $L_k$
has up-degree $N-c_{t-1}(x)\ge N-k/(t-1)\ge N/2$; every element of $L_{k+1}$ has down-degree at least $(k+1)/(t-1)\ge N/2-2$; two elements of
a layer have at most one common neighbor (Lemma~\ref{lem:link}); and the graph $L_k\cup L_{k+1}$ is
connected, by the argument in the proof of Lemma~\ref{lem:dualgas}. By Lemma~\ref{lem:range}(i), $N\ge10^4$, so all degrees are at least $0.49N$, and
Theorem~\ref{thm:flow} and Lemma~\ref{lem:ratio2} apply in $[t]^N$. So the averaged Harper flow satisfies
(W$_1$) with $d=N$, $c=0.18/t$, $C=C_f(N)$ and $\lambda=r_k\ge0.99$ (Section~\ref{sec:reversal}). The
reversed flow satisfies (W$_{\rho_k}$) with $\lambda=1$, not (W$_1$), and $C=1.0102\,C_f(N)$
by~\eqref{eq:reversedweights}. For both, (H1) holds by Lemma~\ref{lem:range}(iii). So Lemmas~\ref{lem:container}
and~\ref{lem:threeL} apply in $[t]^N$, with $\gamma=r_k/16\ge1/16.2$, for every integer $T$ with
$M-t+2\le T<M+1$. When $(t-1)N$ is
odd this includes $T=\lfloor M\rfloor+1$; then both pairs of layers involved have $k<M$, and
$r_{\lfloor M\rfloor}=1$.

Put
\[
q_1=\frac{0.94}{tN},\qquad q_2=\frac{2K_1}{t^2N}=\frac1{240\,tN\log N},
\]
where $K_1=K_1(N)=t/(480\log N)$ is as in Section~\ref{sec:dualgas}. By Lemma~\ref{lem:range}(ii) and~(iv), both are at least
$\log^3N/(\varepsilon_0N^2)$.
If $A\subseteq L_k$ and $a=|[A]|\le\ell_k/2$, then~\eqref{eq:tAiso} gives $\tau_A\ge1.89a/(tN)$, hence
$\tau_A\ge q_1g$: if $g\le2a$ this is clear, and if $g>2a$ then $\tau_A\ge g/2$. So, for 2-linked $A$ with
$N^2\le a\le\ell_k/2$, (H2) holds, and (H3) holds because $\tau_A\ge0.94N/t\ge\log^3N/\varepsilon_0$ by Lemma~\ref{lem:range}(ii);
Lemma~\ref{lem:container} gives
\begin{equation}\label{eq:primalhalf}
|\mathcal G(a,g)|\le|L_{k+1}|\,2^{g-\gamma \tau_A/\log N},\qquad \tau_A\ge\frac{0.94\,a}{tN}.
\end{equation}
Now let $K=M-k$ with $K\ge1$ and $K>K_1$. For every
$A\subseteq L_k$ the normalized matching property gives $\tau_A\ge(\rho_k-1)a$. If $g\le2.01a$,
Lemma~\ref{lem:ratio2} gives
\begin{equation}\label{eq:farlayer}
\tau_A\ge\frac{4.5(2K-1)a}{t^2N}\ge\frac{2.2K\,g}{t^2N}\ge\frac{2K_1g}{t^2N}=q_2g,
\end{equation}
and if $g>2.01a$ then $\tau_A\ge g/2\ge q_2g$. If $a>\ell_k/2$, then $g\le\ell_{k+1}\le2.01a$, so
\eqref{eq:farlayer} applies.

\begin{table}[htbp]
\centering\small
\caption{The four regimes (the last one in two variants, according to $K$) for a 2-linked
$A\subseteq L_k$, $k=M-K$, in $[t]^N$. Near-full sets are also treated in Corollary~\ref{cor:nearfull}.
Only the first two rows depend on $|A|$ alone, and only the near-full rows are counted in total rather
than per vertex.}\label{tab:regimes}
\begin{tabular}{@{}llll@{}}
\toprule
Regime & Range & Bound used & Tools\\
\midrule
small & $|A|\le N/10$ & $|N^+(A)|\ge|A|(N-2-|A|)/2$ & Lem.~\ref{lem:expansion}(a), \cite[Lem.~5.6]{JPS}\\
medium & $N/10<|A|\le N^4$ & $|N^+(A)|\ge N|A|/(18t)$ & Lem.~\ref{lem:expansion}(b)\\
large & $|A|>N^4$, $|[A]|\le\ell_k/2$ & $\tau_A\ge0.94|[A]|/(tN)$ & \eqref{eq:tAiso}, Lem.~\ref{lem:container}, \ref{lem:threeL}\\
near-full, $K>K_1$ & $|[A]|>\ell_k/2$ & $\tau_A\ge q_2|N^+(A)|$ & \eqref{eq:farlayer}, Lem.~\ref{lem:container}, \ref{lem:threeL}\\
near-full, $K\le K_1$ & $|[A]|>\ell_k/2$ & total $\le2^{-(\ell_{k+1}-\ell_k)/2}$ & Lem.~\ref{lem:D1}, \ref{lem:D13}, \ref{lem:dualgas}\\
\bottomrule
\end{tabular}
\end{table}
\FloatBarrier

\subsection{The embedding}
We follow~\cite[\S5]{JPS}. An antichain is built one layer at a time, and each step is controlled
by Lemma~\ref{lem:reduce} below, which compares the antichains of three consecutive layers with those
of two. To apply it to layers far below the middle,
Jenssen, Park and Sarantis, using an embedding trick of Hamm and Kahn~\cite{HK19}, embed the lower layers of $[3]^n$ into the middle of $[3]^{2n-i}$ by
appending coordinates equal to $2$. For $t\ge4$ the appended block shifts ranks by multiples of
$t-1$, so the image cannot always be placed exactly at the middle. It suffices to place it slightly
below the middle.

\begin{lemma}[{cf.~\cite[Claim~5.3]{JPS}}]\label{lem:embed}
Let $t\ge3$, $n\ge1$, and let $i$ be an integer with $1\le i\le M(n)$. There is $s\in\{0,\dots,n\}$
such that, with $N=n+s$ and $T:=i+(t-1)s$, we have $M(N)-t+2\le T\le M(N)$. For
$x\in[t]^n$ let $\hat x=(x,t-1,\dots,t-1)\in[t]^N$, let $Y=\{(t-1)\mathbf 1-e_r:n<r\le N\}$, $\mathcal X\subseteq L_{>i}(n)$ and
$\mathcal X'=\{\hat x:x\in\mathcal X\}\cup Y$. Then the map $x\mapsto\hat x$ is an order isomorphism from $L(n)^{\mathcal X}_{[j,i]}$ onto
$L(N)^{\mathcal X'}_{[j+(t-1)s,\,T]}$ for every $j\le i$: it is a bijection, and $x\le y$ if and only if
$\hat x\le\hat y$. In particular the two posets have the same number of antichains.
\end{lemma}

\begin{proof}
Put $\Delta(s)=M(n+s)-i-(t-1)s=M(n)-i-(t-1)s/2$, so that $M(N)-T=\Delta(s)$. Then $\Delta(0)\ge0$, and $\Delta$
decreases by $(t-1)/2$ at each step. Let $s$ be the least integer $s\ge0$ with $\Delta(s)\le t-2$. If
$s\ge1$, then $\Delta(s-1)>t-2$, so $\Delta(s)>t-2-(t-1)/2=(t-3)/2\ge0$. In either case $0\le \Delta(s)\le t-2$,
which is the first claim; $\Delta(s)$ is a half-integer when $(t-1)N$ is odd. Since $\Delta(s)\ge0$, we have
$s\le2(M(n)-i)/(t-1)\le n$, so $N=n+s\in[n,2n]$.

The map preserves and reflects the order, because $\hat x$ and $\hat y$ agree in the appended
coordinates, so $\hat x\le\hat y$ if and only if $x\le y$ coordinatewise. That it is a bijection
onto the stated set is exactly as in~\cite[Claim 5.3]{JPS}:
$y\le(t-1)\mathbf 1-e_r$ if and only if $y_r\le t-2$, so $y$ avoids $Y$ if and only if its appended
coordinates all equal $t-1$, that is, $y=\hat x$; and $\hat x$ avoids $\{\hat z:z\in\mathcal X\}$ if and only if $x$ avoids $\mathcal X$. All elements of $\mathcal X'$ lie
above layer $T$.
\end{proof}

\subsection{Koteck\'y--Preiss functions}
Both cluster expansions below use functions $\theta$ of the following form. For $N\ge1$ and
$0<\nu\le\log2$ let
\begin{equation}\label{eq:thetagen}
\theta_0(b)=\Bigl(\frac{(N-2)b}2-b^2\Bigr)\log2-10b\log N,\qquad
\theta(A)=\begin{cases}\theta_0(|A|),&|A|\le N/10,\\ \nu N|A|,&N/10<|A|\le N^4,\\ N^2\log2,&|A|>N^4.\end{cases}
\end{equation}
This follows the function $g$ of~\cite[Lemma~5.7]{JPS}, which has the same first two regimes.
The last case caps $\theta$, so that near-full polymers, which are counted only in total, are not
charged a factor $e^{\theta}$ that grows with their size.

\begin{lemma}\label{lem:thetaclusters}
Let $N\ge400$, and let $\theta$ be as in~\eqref{eq:thetagen}. Then
$\theta\ge0$ on all polymers, and every cluster $\Gamma$ satisfies:
\begin{enumerate}[label=(\roman*),leftmargin=2em]
\item if $1\le r\le N/10$, $\nu N^2/10\ge \theta_0(r)$ and $\|\Gamma\|\ge r$, then $\theta(\Gamma)\ge \theta_0(r)$;
\item if $\|\Gamma\|\ge N/2$, then $\theta(\Gamma)\ge\min\{\theta_0(N/10),\nu N^2/10\}$.
\end{enumerate}
\end{lemma}

\begin{proof}
For $b\le N/10$ we have $\theta_0(b)=b\log2\,\bigl(\frac{N-2}2-b-10\log_2N\bigr)>0$ and
$\theta_0'(b)=\log2\,(\frac{N-2}2-2b)-10\log N>0$, so $\theta_0$ is positive and increasing on $(0,N/10]$. It is
concave with $\theta_0(0)=0$, so $\theta_0(b)/b$ is non-increasing. Also $\theta_0(N/10)\le N^2\log2$ and $\nu N^2/10\le N^2\log2$.

(i) If some polymer $A'\in\Gamma$ has $|A'|\ge r$, then $\theta(A')$ is at least $\theta_0(r)$ (if
$|A'|\le N/10$), at least $\nu N^2/10\ge \theta_0(r)$ (if $N/10<|A'|\le N^4$), or equal to
$N^2\log2\ge \theta_0(r)$; and $\theta(\Gamma)\ge\theta(A')$ because $\theta\ge0$. Otherwise all polymers
of $\Gamma$ have size less than $r\le N/10$, and
$\theta(\Gamma)=\sum_{A'\in\Gamma}\theta_0(|A'|)\ge\sum_{A'\in\Gamma}|A'|\frac{\theta_0(r)}r=\|\Gamma\|\frac{\theta_0(r)}r\ge \theta_0(r)$.

(ii) Put $\theta_0^*=\min\{\theta_0(N/10),\nu N^2/10\}$. If some polymer has size at least $N/10$, the argument
of (i) gives $\theta(\Gamma)\ge \theta_0^*$. Otherwise $\theta(\Gamma)\ge\|\Gamma\|\theta_0(N/10)/(N/10)\ge5\theta_0(N/10)$.
\end{proof}

\subsection{Three layers to two}

\begin{lemma}[{cf.~\cite[Lemma~5.2]{JPS}}]\label{lem:reduce}
Let $N\in[n,2n]$, let $T$ be an integer with $M(N)-t+2\le T\le M(N)$, and let $\mathcal X\subseteq L_{>T}$. Then
$\alpha(L^{\mathcal X}_{[T-2,T]})=e^{\omega}\,\alpha(L^{\mathcal X}_{[T-1,T]})$ with $|\omega|\le2^{-N^2/(601t)}$.
\end{lemma}

\begin{proof}
Let the polymers be the 2-linked subsets of $L^{\mathcal X}_{T-1}$, two polymers being compatible when their
union is not 2-linked, and give them the weights $w(A)=2^{|\inter(A)|-|N^+(A)|}$ or
$w'(A)=2^{-|N^+(A)|}$, where $\inter(A)=\{v\in L^{\mathcal X}_{T-2}:N^+(v)\subseteq A\}$. By Lemma~\ref{lem:poly}
(for $w'$, take $\mathcal C=\emptyset$ in its proof), $2^{|L^{\mathcal X}_T|}\Xi_{\mathcal X}=\alpha(L^{\mathcal X}_{[T-2,T]})$ and
$2^{|L^{\mathcal X}_T|}\Xi'_{\mathcal X}=\alpha(L^{\mathcal X}_{[T-1,T]})$, so it suffices to show $|\log\Xi_{\mathcal X}-\log\Xi'_{\mathcal X}|\le2^{-N^2/(601t)}$.

An upper cover of an element of $L^{\mathcal X}_{T-1}$ lies in $L^{\mathcal X}_T$, and the interior of $A$ in $L^{\mathcal X}_{T-2}$
is contained in its interior in $L_{T-2}$. So the weight of a polymer is at most its weight computed
in the full layers, and every polymer is a 2-linked subset of $L_{T-1}$. We may therefore bound the sums
below over all 2-linked subsets of $L_{T-1}$, with weights, closures and interiors taken in the full
layers. We apply the Koteck\'y--Preiss criterion with $\eta=\hat\eta$, where $\hat\eta(A)=|A|/N^4$, and with $\theta$ as in~\eqref{eq:thetagen} with
$\nu=\log2/(60t)$. At most $4N^2|A|$ elements of $L_{T-1}$ are within distance
$2$ of $A$, so the Koteck\'y--Preiss condition follows from
\begin{equation}\label{eq:KPred}
\Psi(v):=\sum_{A\ni v}w(A)e^{\hat\eta(A)+\theta(A)}\le\frac1{4N^6}\qquad\text{for every }v\in L_{T-1}.
\end{equation}
Write $b=|A|$, $a=|[A]|$, $g=|N^+(A)|$ and $K=M(N)-(T-1)$. Then $K\in\frac12\mathbb Z$,
$1\le K\le t-1$, and $K\ge\frac32$ if $(t-1)N$ is odd, so Lemma~\ref{lem:ratio2} applies to $K$ and
to $K+1$.

We first bound the per-vertex sums in $L_{T-2}$ that enter Lemma~\ref{lem:threeL}. Let $Z=L_{T-2}$ and $\Phi_Z^*$ be as in
Lemma~\ref{lem:threeL}, fix $u\in Z$, and split the 2-linked $D\ni u$ by $b=|D|$. Since
$T-2=M-(K+1)$ with $M-t\le T-2<M$, Lemma~\ref{lem:expansion} and Section~\ref{sec:centralgraphs}
apply to the pair $(L_{T-2},L_{T-1})$. If $b\le N/10$, then $|N^+(D)|\ge b(N-2-b)/2$, and as at
most $(4eN^2)^{b-1}$ 2-linked sets of size $b$ contain $u$, these $D$ contribute at most
$\sum_{b\ge1}(4eN^2)^{b-1}2^{-b(N-2-b)/2}\le2^{-N/2+2}$. If $N/10<b\le N^4$, then $|N^+(D)|\ge Nb/(18t)$,
and these $D$ contribute at most $\sum_{b>N/10}(4eN^2)^b2^{-Nb/(18t)}\le2^{-N}$ by Lemma~\ref{lem:range}(ii), as in the proof of Lemma~\ref{lem:dualgas}. If $b>N^4$ and
$a=|[D]|\le\ell_{T-2}/2$, then $a\ge b>N^4$, and~\eqref{eq:primalhalf} with $k=T-2$ gives, for each
pair $(a,g)$, $\sum_{D\in\mathcal G(a,g)}2^{-g}\le|L_{T-1}|\,2^{-\gamma\tau_D/\log N}\le
t^N2^{-0.94N^3/(16.2\,t\log N)}$, as $\gamma\ge1/16.2$ and $\tau_D\ge0.94a/(tN)$. There are at most
$t^{2N}$ pairs, and $0.94N^3/(16.2\,t\log N)\ge0.05\cdot10^9N^2\log^2N\ge3N\log_2t+N$ by Lemma~\ref{lem:range}(ii), so
these $D$ contribute at most $2^{-N}$. Finally, the 2-linked $D$ with $|[D]|>\ell_{T-2}/2$ have total weight at most $2^{-\ell_{T-2}/(16t^2N\log N)}\le2^{-N}$ by
Corollary~\ref{cor:nearfull} (with $K+1$ in place of $K$) and Lemma~\ref{lem:range}(v). Altogether
$\Phi_Z(u)\le2^{-N/2+2}+3\cdot2^{-N}\le2\cdot2^{-N/3}$, so $\Phi_Z^*\le2\cdot2^{-N/3}$ and
$e^{Ng\Phi_Z^*}\le2^{3Ng2^{-N/3}}$. The $D\ni u$ with $|[D]|\le\ell_{T-2}/2$ alone contribute at most
$2^{-N/2+2}+2\cdot2^{-N}\le2^{-N/3}$.

We split the sum in~\eqref{eq:KPred} into four parts according to the size of $A$ and of its closure:
small and medium polymers are handled by expansion alone, large polymers by Lemma~\ref{lem:threeL}, and
near-full polymers by Lemma~\ref{lem:threeL} or, when $K\le K_1$, by Lemma~\ref{lem:D13} and the dual gas of
Lemma~\ref{lem:dualgas}.

\emph{Small polymers, $b\le N/10$.} Every $v\in L_{T-2}$ has at least $N/2>b$ upper covers, so
$\inter(A)=\emptyset$. By Lemma~\ref{lem:expansion}(a), $g\ge b(N-2-b)/2$, so
$w(A)e^{\hat\eta+\theta}\le2^{-b^2/2}N^{-10b}e^{b/N^4}$. As at most $(4eN^2)^{b-1}$ 2-linked sets of size
$b$ contain $v$, these polymers contribute at most $N^{-8}$.

\emph{Medium polymers, $N/10<b\le N^4$.} By Lemma~\ref{lem:expansion}(b), $g\ge Nb/(18t)$.
The set $\inter(A)$ has $N^+(\inter(A))\subseteq A$, so by the normalized matching property
$|\inter(A)|\le|A|\le N^4$, and then Lemma~\ref{lem:expansion}(b) gives $|\inter(A)|\le18tb/N$. Hence,
as $e^{\hat\eta}\le2^{1.45b/N^4}$ and $18t/N+1.45N^{-4}\le N/(540t)$ by Lemma~\ref{lem:range}(ii),
\[
w(A)e^{\hat\eta+\theta}\le2^{(18t/N+1.45/N^4)b-Nb/(18t)+Nb/(60t)}\le2^{-Nb/(27t)},
\qquad\text{as }\tfrac1{540}-\tfrac1{18}+\tfrac1{60}=-\tfrac1{27}.
\]
These
polymers contribute at most $\sum_{b>N/10}(4eN^2)^b2^{-Nb/(27t)}\le2^{-N}$ by Lemma~\ref{lem:range}(ii).

\emph{Large polymers with $a\le\ell_{T-1}/2$.} Here $a\ge b>N^4$. As for~\eqref{eq:primalhalf},
$\tau_A\ge q_1g$ and $\tau_A\ge0.94a/(tN)$, so (H2) and (H3) hold. For each $(a,g)$, Lemma~\ref{lem:threeL}
gives $\sum_{A\in\mathcal G(a,g)}w(A)\le|L_T|\,2^{-\gamma \tau_A/\log N}e^{Ng\Phi_Z^*}$, and
$e^{\hat\eta+\theta}\le2^{1.45a/N^4+N^2}$. Using $\gamma \tau_A\ge\gamma q_1g$ with $\gamma\ge1/16.2$, half of the
gain $\gamma q_1g/\log N\ge0.94g/(16.2tN\log N)$ absorbs the factors $2^{3Ng2^{-N/3}}$ and
$2^{1.45a/N^4}$ (as $a\le g$), because $0.94/(32.4\,tN\log N)\ge10^7/N^2$ by Lemma~\ref{lem:range}(ii).
So these polymers contribute at most
\[
\sum_{g>N^4}\sum_{a\le g}t^N\,2^{N^2-0.94g/(32.4\,tN\log N)}\le\sum_{g>N^4}g\,t^N\,2^{N^2-10^7g/N^2}\le2^{-N}.
\]

\emph{Near-full polymers, $a>\ell_{T-1}/2$.} Such $A$ have $|A|>N^4$, since $\ell_{T-1}/2<a\le g\le N|A|$ and
$\ell_{T-1}>2N^5$ (Lemma~\ref{lem:range}(v)); so $\theta(A)=N^2\log2$ in~\eqref{eq:thetagen}. If $K>K_1$, then $\tau_A\ge q_2g$ by~\eqref{eq:farlayer}, so
(H2) holds by Lemma~\ref{lem:range}(iv), and $\tau_A\ge4.5(2K-1)a/(t^2N)\ge2.25\ell_{T-1}/(t^2N)$ by Lemma~\ref{lem:ratio2}, so
(H3) holds. As in the previous case, with $g\le\ell_T\le1.01\ell_{T-1}$, these polymers contribute at most
\[
\sum_{a,g}t^N\,2^{N^2+2\ell_{T-1}/N^4+3.03N\ell_{T-1}2^{-N/3}-\gamma\cdot2.25\ell_{T-1}/(t^2N\log N)}\le2^{-N},
\]
where the term $3.03N\ell_{T-1}2^{-N/3}$ accounts for the factor $e^{Ng\Phi_Z^*}$. Indeed, by
Lemma~\ref{lem:range}(i) and~(ii), $2/N^4+3.03N2^{-N/3}\le1/(8t^2N\log N)$, and $\gamma\cdot2.25\ge0.138\ge\frac18+0.013$,
while $0.013\,\ell_{T-1}/(t^2N\log N)\ge0.013\cdot2^{N/2}/N^2\ge N^2+3N\log_2t+N$ by Lemma~\ref{lem:range}(v).

Let $K\le K_1$. We bound the sum over all such $A$, not only those containing $v$. By
Lemma~\ref{lem:D13} with $Z=L_{T-2}$, $X=L_{T-1}$, $Y=L_T$,
\[
\sum_{\substack{A\subseteq L_{T-1}\\ |[A]|>\ell_{T-1}/2}}w(A)\le2^{-D_0}\exp\Bigl(\sum_{D\in\mathcal C_K}2^{-|N^-(D)|}\Bigr)\sum_{B\subseteq L_{T-2}}2^{-|N^+(B)|},
\]
where $D_0=\ell_T-\ell_{T-1}\ge4.5\ell_{T-1}/(t^2N)$ by Lemma~\ref{lem:ratio2}. By
Lemma~\ref{lem:dualgas}, with this $N$, the middle factor is at most $\exp(\ell_T2^{-N/3})$. For the
last factor, split each $B$ into its 2-linked components. They have disjoint sets of upper covers, hence
disjoint closures, so at most one of them is near-full. Therefore
\[
\sum_{B\subseteq L_{T-2}}2^{-|N^+(B)|}\le\Bigl(1+\sum_{B'\ \text{near-full}}2^{-|N^+(B')|}\Bigr)\exp\Bigl(\ell_{T-2}\max_{u}\sum_{B''\ni u}2^{-|N^+(B'')|}\Bigr),
\]
where the first sum runs over near-full 2-linked $B'\subseteq L_{T-2}$, and the last sum over 2-linked
$B''\subseteq L_{T-2}$ with $|[B'']|\le\ell_{T-2}/2$. By Corollary~\ref{cor:nearfull} the factor $1+\sum_{B'}2^{-|N^+(B')|}$ is
at most $2$. The per-vertex sum is at most $2^{-N/3}$, as shown before the four parts.
Altogether the near-full polymers have total weight at most
$2^{-D_0+1}\exp((\ell_T+\ell_{T-2})2^{-N/3})\le2^{-D_0/2}$. Since $e^{\hat\eta+\theta}\le2^{2\ell_{T-1}/N^4+N^2}$
and $2\ell_{T-1}/N^4+N^2\le D_0/4$ by Lemma~\ref{lem:range}(ii) and~(v), they contribute at most $2^{-D_0/4}\le2^{-N}$ to $\Psi(v)$.

The four parts give $\Psi(v)\le N^{-8}+3\cdot2^{-N}\le1/(4N^6)$, which is~\eqref{eq:KPred}.

So the Koteck\'y--Preiss criterion applies to $w$, and also to
$w'\le w$. A polymer with nonempty interior has at least $N/2$ elements, so clusters with
$\|\Gamma\|<N/2$ have the same weight in both models. For $\|\Gamma\|\ge N/2$,
Lemma~\ref{lem:thetaclusters}(ii) gives $\theta(\Gamma)\ge\min\{\theta_0(N/10),\nu N^2/10\}=N^2\log2/(600t)$,
since $\nu=\log2/(60t)$ and $N\ge400$. Summing the conclusion of the criterion over the singletons
$\{v\}$, $v\in L_{T-1}$, gives
\[
|\log\Xi_{\mathcal X}-\log\Xi'_{\mathcal X}|\le\sum_{\|\Gamma\|\ge N/2}\bigl(|w(\Gamma)|+|w'(\Gamma)|\bigr)\le2|L_{T-1}|N^{-4}2^{-N^2/(600t)}\le2^{-N^2/(601t)},
\]
because $|L_{T-1}|\le t^N$ and $N^2/(600\cdot601\,t)\ge N\log_2t+1$ by Lemma~\ref{lem:range}(ii).
\end{proof}

\begin{theorem}\label{thm:reduce}
Under~\eqref{eq:range}, let $m=\lfloor M\rfloor$ and $m'=\lceil M\rceil$. Then
\[
\alpha([t]^n)=(1+\varepsilon_{\mathrm{red}})\,\alpha(L_{[m-1,m'+1]}),\qquad|\varepsilon_{\mathrm{red}}|\le2^{-n^2/(602t)}.
\]
\end{theorem}

\begin{proof}
The iteration is that of~\cite[proofs of Lemma~5.1 and Theorem~1.3]{JPS}. Let $R_{\max}=(t-1)n$. For $1\le k\le m-1$, every antichain $I$ of
$L_{[k-1,R_{\max}]}$ splits uniquely as $I=I_0\cup\mathcal X$, where $\mathcal X=I\cap L_{[k+2,R_{\max}]}$ is an antichain and
$I_0\subseteq L^{\mathcal X}_{[k-1,k+1]}$. Lemma~\ref{lem:embed} with $i=k+1\le m$ gives $N=n+s\le2n$ and an integer
$T$ with $M(N)-t+2\le T\le M(N)$, so by Lemmas~\ref{lem:embed} and~\ref{lem:reduce},
\[
\alpha(L_{[k-1,R_{\max}]})=\sum_{\mathcal X}\alpha(L^{\mathcal X}_{[k-1,k+1]})=e^{\omega_k}\sum_{\mathcal X}\alpha(L^{\mathcal X}_{[k,k+1]})=e^{\omega_k}\,\alpha(L_{[k,R_{\max}]})
\]
for some $\omega_k$ with $|\omega_k|\le2^{-N^2/(601t)}\le2^{-n^2/(601t)}$; here we use that the bound of
Lemma~\ref{lem:reduce} holds for each $\mathcal X$, so it holds for the sum. Applying this for $k=1,\dots,m-1$
expresses $\alpha([t]^n)$ as $\alpha(L_{[m-1,R_{\max}]})$ times $e^{\omega_1+\dots+\omega_{m-1}}$. The
mirror $\iota$ maps $L_j$ onto $L_{R_{\max}-j}$, and $R_{\max}-(m-1)=m'+1$, so
$\alpha(L_{[m-1,R_{\max}]})=\alpha(L_{[0,m'+1]})$. The same iteration, with $\mathcal X=I\cap L_{[k+2,m'+1]}$, gives
$\alpha(L_{[0,m'+1]})=e^{\omega'}\alpha(L_{[m-1,m'+1]})$ with $|\omega'|\le(m-1)2^{-n^2/(601t)}$, since
Lemmas~\ref{lem:embed} and~\ref{lem:reduce} allow any $\mathcal X\subseteq L_{>k+1}$. Since
$2(m-1)\le tn$, we get $1+\varepsilon_{\mathrm{red}}=e^{\omega''}$ with $|\omega''|\le tn\,2^{-n^2/(601t)}$, so
$|\varepsilon_{\mathrm{red}}|\le2tn\,2^{-n^2/(601t)}\le2^{-n^2/(602t)}$, because
$n^2/(601\cdot602\,t)\ge n\ge\log_2(4tn)$ by Lemma~\ref{lem:range}(ii).
\end{proof}

\section{The central layers}\label{sec:central}

In this section we evaluate the number of antichains of the central layers with the cluster
expansion and prove Theorem~\ref{thm:uniform} and Corollaries~\ref{cor:uniform} and~\ref{cor:T1dom}. We
assume~\eqref{eq:range}. Until Section~\ref{sec:odd} we also assume that $(t-1)n$ is even, so that
$M=m$ is an integer and Theorem~\ref{thm:reduce} reduces the count to $\alpha(L_{[M-1,M+1]})$.

\subsection{The polymer model}
Following~\cite[\S6]{JPS}, the polymers are the 2-linked subsets $B$ of $L_{M-1}$ or of $L_{M+1}$, with weight
$w(B)=2^{-|\partial B|}$, where $\partial B$ is the set of elements of $L_M$ comparable to some element
of $B$; so $\partial B=N^+(B)$ for $B\subseteq L_{M-1}$ and $\partial B=N^-(B)$ for $B\subseteq L_{M+1}$.
Polymers are compatible if their $\partial$-sets are disjoint. By Lemma~\ref{lem:link}, two 2-linked subsets of
$L_{M-1}$ (or of $L_{M+1}$) have disjoint $\partial$-sets exactly when their union is not 2-linked, so
the decomposition of a pair $(A,B)$ with $A\subseteq L_{M-1}$ and $B\subseteq L_{M+1}$ into polymers is
its decomposition into 2-linked components. Let $\Xi=\Xi(1)$ be the partition function of this polymer
model. Then
\begin{equation}\label{eq:centralid}
\alpha(L_{[M-1,M+1]})=2^{\ell(t,n)}\,\Xi ,
\end{equation}
which for $t=3$ is~\cite[Lemma~6.1]{JPS}. Indeed, $A\subseteq L_{M-1}$, $B\subseteq L_{M+1}$ and $D\subseteq L_M$ form an antichain exactly when
$\partial A\cap\partial B=\emptyset$ and $D\subseteq L_M\setminus(\partial A\cup\partial B)$, since an
element of $L_{M-1}$ and one of $L_{M+1}$ are comparable exactly when some element of $L_M$ lies between
them. Summing $2^{\ell(t,n)-|\partial A|-|\partial B|}$ over the pairs $(A,B)$ with $\partial A\cap\partial B=\emptyset$, which is the sum defining $2^{\ell(t,n)}\Xi$ by the previous paragraph, gives~\eqref{eq:centralid}.

\begin{lemma}\label{lem:lambda}
Give each polymer $B$ the weight $q^{|B|}w(B)$. As formal power series in $q$,
$\log\Xi(q)=\sum_\Gamma w(\Gamma)\,q^{\|\Gamma\|}$, with $w(\Gamma)$ and $\|\Gamma\|$ as in
Section~\ref{sec:prelim}. Hence $T_k=\sum_{\|\Gamma\|=k}w(\Gamma)$, and if the cluster expansion converges
absolutely at $q=1$, then $\log\Xi=\sum_{k\ge1}T_k$.
\end{lemma}

\begin{proof}
The cluster expansion is an identity of formal power series in the polymer weights, and each cluster
$\Gamma$ carries the factor $q^{\|\Gamma\|}$; absolute convergence allows regrouping, and by
Section~\ref{sec:polymer} the sum then equals $\log\Xi$. A compatible
family of polymers is the decomposition of $A\cup B$ into 2-linked components, whose $\partial$-sets are
disjoint, so $\Xi(q)$ is the polynomial of Section~\ref{sec:intro}.
\end{proof}

Let $N_{\le2}(A)$ be the set of elements of $L_{M-1}\cup L_{M+1}$ within distance $2$ of $A$ in the Hasse
diagram, so that a polymer $B$ is incompatible with $A$ exactly when $B\cap N_{\le2}(A)\ne\emptyset$, and
$|N_{\le2}(A)|\le(4n^2+1)|A|$. Put
\[
\eta(A)=\frac{|N_{\le2}(A)|}{n^6},\qquad\nu=\frac5{108}\cdot\frac{\log2}t,
\]
and let $\theta$ be as in~\eqref{eq:thetagen} with $N=n$ and this $\nu$. Then
$\eta(A)\le\min\{5|A|/n^4,\ 2\ell_M/n^6\}$.

\begin{lemma}[{cf.~\cite[Lemma~6.2]{JPS}}]\label{lem:KP}
Under~\eqref{eq:range}, the Koteck\'y--Preiss condition holds for the central polymer model with
these functions, and
\begin{equation}\label{eq:39tt}
\sum_\Gamma|w(\Gamma)|e^{\theta(\Gamma)}\le\frac{10\,t^n}{n^4}.
\end{equation}
\end{lemma}

\begin{proof}
By the mirror it suffices to consider polymers in $L_{M-1}$. We show
\[
\Psi(v)=\sum_{B\ni v}w(B)e^{\eta(B)+\theta(B)}\le n^{-6}
\]
for every $v$. Then for every polymer $A$,
$\sum_{B\not\sim A}w(B)e^{\eta(B)+\theta(B)}\le\sum_{v\in N_{\le2}(A)}\Psi(v)\le\eta(A)$, which is the
Koteck\'y--Preiss condition; a polymer $B$ that meets $A$, in particular $B=A$, is counted here through
a vertex of $A\subseteq N_{\le2}(A)$. Let $b=|B|$.

If $b\le n/10$, then $|N^+(B)|\ge b(n-2-b)/2$ by Lemma~\ref{lem:expansion}(a), so
$w(B)e^{\eta+\theta}\le2^{-b^2/2}n^{-10b}e^{5b/n^4}$, and these polymers contribute at most $n^{-8}$.
If $n/10<b\le n^4$, then $|N^+(B)|\ge nb/(18t)$ by Lemma~\ref{lem:expansion}(b), so
$w(B)e^{\eta+\theta}\le2^{-(1/18-5/108)nb/t+8b/n^4}=2^{-nb/(108t)+8b/n^4}$. With at most
$(4en^2)^{b-1}$ polymers of size $b$ through $v$, the ratio per element is at most
$4en^2\,2^{-n/(108t)+8/n^4}$, and these polymers contribute at most
$2\cdot2^{-(n/10)(n/(108t)-2\log_2n-\log_2(4e)-1)}\le2\cdot2^{-0.05n}\le n^{-6}/3$, by Lemma~\ref{lem:range}(ii) and
$\log_2(4e)<3.45$. If $b>n^4$, then
$e^{\eta+\theta}\le e^{\min\{5b/n^4,2\ell_M/n^6\}}2^{n^2}$. We group the polymers by $a'=|[B]|$ and
$g'=|N^+(B)|$; there are at most $t^{2n}$ classes. Those with $a'\le\ell_{M-1}/2$ have $a'\ge b>n^4$,
and by~\eqref{eq:primalhalf} with $N=n$ and $\gamma\ge1/16.2$ each class contributes at most
$t^n2^{-0.94a'/(16.2\,tn\log n)+7.22a'/n^4+n^2}$, where we used $e^{5b/n^4}\le2^{7.22a'/n^4}$, as $b\le a'$ and $5\log_2e\le7.22$. By Lemma~\ref{lem:range}(ii), $n^3\ge1400\,t\log n$, so
$7.22a'/n^4\le0.0058\,a'/(tn\log n)$, and $0.94/16.2-0.0058\ge0.94/32$. So these polymers contribute
at most $t^{3n}2^{n^2-0.94n^3/(32t\log n)}\le2^{-n}$, by Lemma~\ref{lem:range}(ii). Those
with $a'>\ell_{M-1}/2$ contribute, by Corollary~\ref{cor:nearfull} with $K=1$ (applied to 2-linked
sets), at most $2^{-\ell_{M-1}/(16t^2n\log n)}e^{2\ell_M/n^6}2^{n^2}\le n^{-6}/3$, because
$\ell_M\le2\ell_{M-1}$ (Lemma~\ref{lem:layercmp}), so that
$\log_2e\cdot2\ell_M/n^6\le\ell_{M-1}/(32t^2n\log n)$ by Lemma~\ref{lem:range}(ii), and
$\ell_{M-1}/(32t^2n\log n)\ge2^{n/2}/(32n\log n)\ge n^2+\log_2(3n^6)$ by Lemma~\ref{lem:range}(v). So
$\Psi(v)\le n^{-8}+2\cdot2^{-0.05n}+2^{-n}+n^{-6}/3\le n^{-6}$.

Every cluster is incompatible with some singleton $\{v\}$, $v\in L_{M-1}\cup L_{M+1}$, so summing the
conclusion of the criterion over these singletons gives~\eqref{eq:39tt}, since
$\eta(\{v\})\le(4n^2+1)/n^6$ and $|L_{M-1}\cup L_{M+1}|\le2t^n$.
\end{proof}

\begin{lemma}\label{lem:tail}
Under~\eqref{eq:range}, with $\bar m_t$ as in Theorem~\ref{thm:uniform}, we have
\[
\sum_{\|\Gamma\|\ge\bar m_t}|w(\Gamma)|\le2^{-n/2+24\log_2^2n+26\log_2n+10.3}\qquad\text{and}\qquad
\sum_\Gamma|w(\Gamma)|\le40\,t^nn^62^{-n/2}.
\]
\end{lemma}

\begin{proof}
Let $1\le r\le\bar m_t$. Then $r\le2\log_2t+2\le2\log_2n+2$, so $r\le n/10$, and
$\theta_0(r)\le nr\log2/2\le\nu n^2/10$ because $n/t\ge108r$ by Lemma~\ref{lem:range}(ii). By Lemma~\ref{lem:thetaclusters}(i)
and~\eqref{eq:39tt},
\[
\sum_{\|\Gamma\|\ge r}|w(\Gamma)|\le e^{-\theta_0(r)}\frac{10\,t^n}{n^4}=2^{\,n\log_2t-(n-2)r/2+r^2+10r\log_2n+\log_210-4\log_2n}.
\]
For $r=\bar m_t$ we have $r>1+2\log_2t$, so $n\log_2t-nr/2<-n/2$, and with $r\le2\log_2n+2$ the
exponent is at most $-n/2+24\log_2^2n+26\log_2n+9.33$, which is less than the exponent in the statement. For $r=1$ the right-hand side is
$40\,t^nn^62^{-n/2}$.
\end{proof}

\subsection{Proofs of Theorem~\ref{thm:uniform} and Corollary~\ref{cor:uniform}}\label{sec:proofs}
\begin{proof}[Proof of Theorem~\ref{thm:uniform} for even $(t-1)n$]
By~\eqref{eq:centralid} and Theorem~\ref{thm:reduce},
\[
\alpha([t]^n)=(1+\varepsilon_{\mathrm{red}})\,2^{\ell(t,n)}\,\Xi,\qquad|\varepsilon_{\mathrm{red}}|\le2^{-n^2/(602t)}\le2^{-n}.
\]
By Lemmas~\ref{lem:KP} and~\ref{lem:lambda},
$\log\Xi=\sum_\Gamma w(\Gamma)$ converges absolutely, and by Lemma~\ref{lem:tail},
$\log\Xi=\sum_{k<\bar m_t}T_k+\omega$ with $|\omega|\le2^{-n/2+24\log_2^2n+26\log_2n+10.3}$. So
$1+\varepsilon=(1+\varepsilon_{\mathrm{red}})e^{\omega}$, and
$|\varepsilon|\le2(|\varepsilon_{\mathrm{red}}|+|\omega|)\le2^{-n/2+24\log_2^2n+26\log_2n+13}$. Since
$n\ge10^{15}$ (Lemma~\ref{lem:range}(i)), we have $24\log_2^2n+26\log_2n+13\le10^{-4}n$, so
$|\varepsilon|\le2^{-0.4999n}\le e^{-n/3}$.
\end{proof}

\begin{proof}[Proof of Corollary~\ref{cor:uniform} for even $(t-1)n$]
By Lemma~\ref{lem:tail},
$\log\Xi\le\sum_\Gamma|w(\Gamma)|\le40\,t^nn^62^{-n/2}$,
and $\ell(t,n)\ge t^n/((t-1)n+1)\ge t^n/(tn)$. By~\eqref{eq:centralid} and Theorem~\ref{thm:reduce}, $\alpha([t]^n)=(1+\varepsilon_{\mathrm{red}})2^{\ell(t,n)}\,\Xi$ with $|\varepsilon_{\mathrm{red}}|\le\frac12$, so
\[
\frac{\log_2\alpha([t]^n)}{\ell(t,n)}-1\le\frac{1+\log_2e\cdot\log\Xi}{\ell(t,n)}\le\frac{tn}{t^n}+57.8\,tn^72^{-n/2}\le2^{-n/2+8\log_2n+7},
\]
using $57.8\ge40\log_2e$, $t\le n$ and $t^n\ge2^n$; this is the upper bound of
Corollary~\ref{cor:uniform}, with $8\log_2n+7$ as the term $O(\log n)$.
For the lower bound we vary the argument of~\cite[Claim~7.1]{FRT26}: for every $S\subseteq L_{M-1}$ and every
$D\subseteq L_M\setminus N^+(S)$ the set $S\cup D$ is an antichain, and these antichains are distinct.
Since $|N^+(S)|\le n|S|$,
\[
\alpha([t]^n)\ge\sum_{S\subseteq L_{M-1}}2^{\ell(t,n)-n|S|}=2^{\ell(t,n)}\bigl(1+2^{-n}\bigr)^{\ell_{M-1}}.
\]
As $\log_2(1+x)\ge x$ for $0\le x\le1$, this gives $\log_2\alpha([t]^n)-\ell(t,n)\ge\ell_{M-1}2^{-n}$,
and $\ell_{M-1}\ge\ell(t,n)/2$ by Lemma~\ref{lem:layercmp}.
\end{proof}

\subsection{\texorpdfstring{Odd $(t-1)n$: four central layers}{Odd (t-1)n: four central layers}}\label{sec:odd}
When $(t-1)n$ is odd, $[t]^n$ has two middle layers of the same size, and hence two ground states, as in
Dedekind's problem for odd $n$. We follow the scheme of Jenssen, Malekshahian and
Park~\cite[\S7 and Theorem~1.4]{JMP26} for that problem, who approximate the hard-core measure on the four central layers by a
mixture of two measures, one concentrated near each of the two middle layers; see also~\cite{KS83,Gal11}.
What changes for $t\ge4$ is described in Section~\ref{sec:ideas}.

After the reduction to the four central layers, Lemma~\ref{lem:P4} writes $\alpha_4$ as a sum over
pairs $(A,J)$ of a set $A$ in the outer layer below and a set $J$ in the upper middle layer $Q'$, where
$J=J(I)=I_1\cup N^-(I_2)$ consists of the trace $I_1$ of the antichain on $Q'$ together with the part of
$Q'$ blocked from above. Lemma~\ref{lem:cover} shows that every antichain is close to one of the two
phases: it lies in $U^*$, where $J(I)$ has closure at most half of $Q'$, or in the mirror image $V^*$.
The phase-$0$ polymer model restricts the closure of each 2-linked component of $J(I)$, whereas $U^*$
restricts the closure of $J(I)$ itself. The resulting error $\Xi_W$ and the overlap $|U^*\cap V^*|$ are
exponentially small (Lemmas~\ref{lem:XiW} and~\ref{lem:coex}): the two phases do not coexist,
and~\eqref{eq:twophase} gives $\alpha_4\approx2^{\ell+1}\Xi_0$. Both bounds rest on Lemma~\ref{lem:tilt}.

The isoperimetric inequality between the two middle layers enters only through the bound
$\tau_J\ge1.89a/(tn)$ together with Lemma~\ref{lem:threeL}, in the last case of the proof of
Lemma~\ref{lem:tilt} and in the corresponding case ($v\in Q'$, $|J|>n^4$) of the proof of
Lemma~\ref{lem:KPodd}; this is where the cost of an interface between the two phases is paid. Finally,
Lemmas~\ref{lem:KPodd} and~\ref{lem:tailodd} give the cluster expansion of $\Xi_0$ and show that the
interior terms in its weights do not change the cluster terms $T_k$ of low order.

In this subsection~\eqref{eq:range} holds and $(t-1)n$ is odd, that is, $t$ is even and $n$ is odd.
Then $M$ is a half-integer, $m=\lfloor M\rfloor=M-\frac12$, and the mirror
$\iota$ exchanges $L_j$ and $L_{2m+1-j}$. Write
\[
P=L_{m-1},\qquad Q=L_m,\qquad Q'=L_{m+1},\qquad P'=L_{m+2},
\]
so that $|Q|=|Q'|=\ell=\ell(t,n)$ and $|P|=|P'|=:\ell_-$. By Theorem~\ref{thm:reduce},
$\alpha([t]^n)=(1+\varepsilon_{\mathrm{red}})\alpha_4$ with $\alpha_4=\alpha(L_{[m-1,m+2]})$ and
$|\varepsilon_{\mathrm{red}}|\le2^{-n^2/(602t)}$. Let $q_1=0.94/(tn)$ as in Section~\ref{sec:centralgraphs} with $N=n$, and put
\[
\beta=\frac{q_1}{65\log n}=\frac{0.94}{65\,tn\log n}
\]
(the constant $65$ only needs $3/65<1/16.2$, so that three times the tilt $\beta g$ is less than the
container gain $\gamma q_1g/\log n$ with $\gamma\ge1/16.2$; see the proof of Lemma~\ref{lem:tilt}).
We use Lemma~\ref{lem:range} with $N=n$; by its item (v), $\ell$ and $\ell_-$ are at least $2^{n/2}t^2$.
For $J\subseteq Q'$ and $S\subseteq Q$ put
\[
[J]=\{y\in Q':N^-(y)\subseteq N^-(J)\},\qquad\inter^+(J)=\{z\in P':N^-(z)\subseteq J\},
\]
and define $[S]=\{x\in Q:N^+(x)\subseteq N^+(S)\}$ and $\inter^-(S)=\{w\in P:N^+(w)\subseteq S\}$.
We use three facts.
\begin{enumerate}[label=(F\arabic*),leftmargin=3em]
\item Since $|Q|=|Q'|$, the normalized matching property gives $|N^+(S)|\ge|S|$ and
$|N^-(J)|\ge|J|$; applied to closures, $|[S]|\le|N^+(S)|$ and $|[J]|\le|N^-(J)|$.
\item By~\eqref{eq:closure-dual}, $[J]=Q'\setminus N^+(Q\setminus N^-(J))$, and symmetrically for $[S]$.
\item If $J_1,\dots,J_r$ are the 2-linked components of $J$, then the sets $N^-(J_i)$ are disjoint,
$\inter^+(J)$ is the disjoint union of the sets $\inter^+(J_i)$, because $N^-(z)$ is 2-linked for every
$z\in P'$, and $[J_i]\subseteq[J]$.
\end{enumerate}

\begin{lemma}\label{lem:P4}
The antichains $I=I_{-1}\cup I_0\cup I_1\cup I_2$ of $L_{[m-1,m+2]}$, with $I_{-1}\subseteq P$,
$I_0\subseteq Q$, $I_1\subseteq Q'$ and $I_2\subseteq P'$, correspond bijectively, via $A=I_{-1}$ and
$J=I_1\cup N^-(I_2)$, to the quadruples $(A,J,I_2,I_0)$ with $A\subseteq P$, $J\subseteq Q'$,
$N^+(A)\cap N^-(J)=\emptyset$, $I_2\subseteq\inter^+(J)$ and
$I_0\subseteq Q\setminus(N^+(A)\cup N^-(J))$; the inverse is given by $I_1=J\setminus N^-(I_2)$.
Consequently
\begin{equation}\label{eq:P4}
\alpha_4=2^{\ell}\sum_{\substack{A\subseteq P,\ J\subseteq Q'\\ N^+(A)\cap N^-(J)=\emptyset}}2^{-|N^+(A)|}\,2^{|\inter^+(J)|-|N^-(J)|}.
\end{equation}
Similarly, $I\mapsto(S,I_{-1},J,I_2)$ with $S=I_0\cup N^+(I_{-1})$ is a bijection onto the quadruples
with $S\subseteq Q$, $J\subseteq Q'$, $S\cap N^-(J)=\emptyset$, $I_{-1}\subseteq\inter^-(S)$ and
$I_2\subseteq\inter^+(J)$, so that
\begin{equation}\label{eq:P4sym}
\alpha_4=\sum_{\substack{S\subseteq Q,\ J\subseteq Q'\\ S\cap N^-(J)=\emptyset}}2^{|\inter^-(S)|+|\inter^+(J)|}.
\end{equation}
\end{lemma}

\begin{proof}
Two elements $a\in P$ and $y\in Q'$ are comparable if and only if $N^+(a)\cap N^-(y)\ne\emptyset$, and
$a\in P$ and $z\in P'$ are comparable if and only if $N^+(a)\cap N^-(N^-(z))\ne\emptyset$, since
comparable elements are joined by a saturated chain. Hence $I$ is an antichain exactly when
$I_1\cap N^-(I_2)=\emptyset$, $I_0$ is disjoint from $N^+(I_{-1})\cup N^-(I_1)\cup N^-(N^-(I_2))$, and
$N^+(I_{-1})$ is disjoint from $N^-(I_1)\cup N^-(N^-(I_2))$. With $A=I_{-1}$ and
$J=I_1\cup N^-(I_2)$, the last two conditions say that $N^+(A)\cap N^-(J)=\emptyset$ and
$I_0\cap(N^+(A)\cup N^-(J))=\emptyset$, and the first says that $I_1=J\setminus N^-(I_2)$; also
$N^-(I_2)\subseteq J$ means $I_2\subseteq\inter^+(J)$. Conversely, every quadruple as in the statement
arises in this way. For fixed $(A,J)$ there are $2^{|\inter^+(J)|}$ choices of $I_2$ and, since
$N^+(A)\cap N^-(J)=\emptyset$, $2^{\ell-|N^+(A)|-|N^-(J)|}$ choices of $I_0$; this
gives~\eqref{eq:P4}. For the second bijection, $I_0=S\setminus N^+(I_{-1})$ and
$I_1=J\setminus N^-(I_2)$. There is one antichain condition for each of the six pairs of layers. Two
of them are built into the construction: $I_0\cap N^+(I_{-1})=\emptyset$ (for $P,Q$) and
$I_1\cap N^-(I_2)=\emptyset$ (for $Q',P'$). The other four are $I_0\cap N^-(I_1)=\emptyset$ (for $Q,Q'$),
$I_0\cap N^-(N^-(I_2))=\emptyset$ (for $Q,P'$), $N^+(I_{-1})\cap N^-(I_1)=\emptyset$ (for $P,Q'$) and
$N^+(I_{-1})\cap N^-(N^-(I_2))=\emptyset$ (for $P,P'$). As $S=I_0\cup N^+(I_{-1})$ and
$N^-(J)=N^-(I_1)\cup N^-(N^-(I_2))$, these four together say exactly that $S\cap N^-(J)=\emptyset$. Also
$N^+(I_{-1})\subseteq S$ means $I_{-1}\subseteq\inter^-(S)$. For fixed $(S,J)$ there are $2^{|\inter^-(S)|}$ choices of $I_{-1}$ and
$2^{|\inter^+(J)|}$ of $I_2$.
\end{proof}

For an antichain $I$ of $L_{[m-1,m+2]}$ put $J(I)=I_1\cup N^-(I_2)\subseteq Q'$ and
$J^*(I)=I_0\cup N^+(I_{-1})\subseteq Q$, and let
\[
U^*=\{I:|[J(I)]|\le\ell/2\},\qquad V^*=\{I:|[J^*(I)]|\le\ell/2\}.
\]
Since $J^*(\iota(I))=\iota(J(I))$, we have $V^*=\iota(U^*)$, and in particular $|V^*|=|U^*|$.

\begin{lemma}\label{lem:cover}
For every antichain $I$ of $L_{[m-1,m+2]}$ we have $|[J(I)]|+|[J^*(I)]|\le\ell$. Hence every antichain
lies in $U^*\cup V^*$, and $\alpha_4=2|U^*|-|U^*\cap V^*|$.
\end{lemma}

\begin{proof}
Write $J=J(I)$ and $J^*=J^*(I)$. The conditions in the proof of Lemma~\ref{lem:P4} give
$J^*\cap N^-(J)=\emptyset$, so by (F2) $N^+(J^*)\subseteq N^+(Q\setminus N^-(J))=Q'\setminus[J]$, and
by (F1) $|[J^*]|\le|N^+(J^*)|\le\ell-|[J]|$. So the two closures cannot both exceed $\ell/2$, and
$\alpha_4=|U^*|+|V^*|-|U^*\cap V^*|=2|U^*|-|U^*\cap V^*|$.
\end{proof}

\emph{The phase-$0$ polymer model.} Its polymers are the 2-linked sets $A\subseteq P$, with weight
$w(A)=2^{-|N^+(A)|}$ and $\partial A=N^+(A)$, and the 2-linked sets $J\subseteq Q'$ with
$|[J]|\le\ell/2$, with weight $w(J)=2^{|\inter^+(J)|-|N^-(J)|}$ and $\partial J=N^-(J)$. Two polymers are
compatible if their $\partial$-sets are disjoint. Let $\Xi_0$ be its partition function. By
Lemma~\ref{lem:link} and (F3), $\Xi_0$ is the sum in~\eqref{eq:P4}, without the factor $2^\ell$,
restricted to pairs $(A,J)$ such that every 2-linked component of $J$ has closure at most $\ell/2$. Let
$\Xi_{\le}$ be the same sum restricted to pairs with $|[J]|\le\ell/2$, which by (F3) is a further
restriction, and let $\Xi_W=\Xi_0-\Xi_{\le}\ge0$; it collects the pairs that $\Xi_0$ counts wrongly, those in which
every component of $J$ has closure at most $\ell/2$ but $J$ itself does not. By Lemma~\ref{lem:P4}, $|U^*|=2^\ell\,\Xi_{\le}$, so
Lemma~\ref{lem:cover} gives
\begin{equation}\label{eq:twophase}
\alpha_4=2^{\ell+1}\bigl(\Xi_0-\Xi_W\bigr)-|U^*\cap V^*|.
\end{equation}

By Section~\ref{sec:reduce}, Lemmas~\ref{lem:container} and~\ref{lem:threeL} apply to the layers
$Z=P$, $X=Q$, $Y=Q'$, that is, with $T=m+1$, and with $\lambda=r_m\ge0.99$, so with
$\gamma=\lambda/16\ge1/16.2$; both pairs of layers involved have $k<M$, and $\rho_m=1$.

\emph{Per-vertex sums in $P$.} Let $\Phi_P^*$ be the quantity $\Phi_Z^*$ of Lemma~\ref{lem:threeL} for
$Z=P$. Let $u\in P$ and let $D\ni u$ be 2-linked with $|[D]|\le\ell_-/2$, $b=|D|$. If $b\le n/10$, then
$|N^+(D)|\ge b(0.9n-2)/2$ by Lemma~\ref{lem:expansion}(a), and with at most $(4en^2)^{b-1}$ such sets of
size $b$ these contribute at most $2^{-0.45n+2}$. If $n/10<b\le n^4$, then $|N^+(D)|\ge nb/(18t)$ by
Lemma~\ref{lem:expansion}(b), and these contribute at most $2^{-n}$ by Lemma~\ref{lem:range}(ii), as in the proof of Lemma~\ref{lem:dualgas}. If $b>n^4$, we
use~\eqref{eq:primalhalf} at $k=m-1$: each of the at most $t^{2n}$ classes $(a,g)$ contributes at most
$t^n2^{-0.94a/(16.2tn\log n)}$ with $a\ge b>n^4$, so these contribute at most $2^{-n}$ by Lemma~\ref{lem:range}(ii), as in the proof of Lemma~\ref{lem:reduce}. As
$n\ge10^{15}$ (Lemma~\ref{lem:range}(i)), the total is at most $2^{-2n/5}$. The near-full 2-linked $D\subseteq P$ have total weight at most
$2^{-\ell_-/(16t^2n\log n)}\le2^{-n/3}$, by Corollary~\ref{cor:nearfull} with $K=M-(m-1)=\frac32$ and
Lemma~\ref{lem:range}(v). Hence
\begin{equation}\label{eq:PhiP}
\Phi_P^*\le2^{-2n/5}+2^{-\ell_-/(16t^2n\log n)}\le2\cdot2^{-n/3}.
\end{equation}
Consequently the factor $e^{ng\Phi_P^*}$ of Lemma~\ref{lem:threeL} is at most $2^{2.886\,ng2^{-n/3}}$, as
$2\log_2e\le2.886$.

\begin{lemma}\label{lem:tilt}
For every $v\in Q'$,
\[
\sum_{J}2^{|\inter^+(J)|-(1-\beta)|N^-(J)|}\le2^{-2n/5},
\]
where the sum is over 2-linked $J\subseteq Q'$ with $v\in J$ and $|[J]|\le\ell/2$. By the mirror, the
same bound holds for the sum of $2^{|\inter^-(S)|-(1-\beta)|N^+(S)|}$ over 2-linked $S\subseteq Q$ with
$v\in S$ and $|[S]|\le\ell/2$, for every $v\in Q$. Both bounds also hold with $\beta=0$.
\end{lemma}

\begin{proof}
Let $b=|J|$, $g=|N^-(J)|$ and $a=|[J]|$. We have $1-\beta\ge0.99$, and the terms increase
with $\beta$, so the case $\beta=0$ follows.

\emph{Case $b\le n/10$.} Every $z\in P'$ has at least $(m+2)/(t-1)\ge n/2>b$ lower covers, so
$\inter^+(J)=\emptyset$. By Lemma~\ref{lem:expansion}(a) for lower covers, $g\ge b(n-2-b)/2\ge
b(0.9n-2)/2$, so the term is at most $x^b$ with $x=2^{-0.99(0.9n-2)/2}=2^{-0.4455n+0.99}$. With at most
$(4en^2)^{b-1}$ 2-linked sets of size $b$ containing $v$, these sets contribute at most
$x/(1-4en^2x)\le2x\le2^{-0.4455n+2}$.

\emph{Case $n/10<b\le n^4$.} By Lemma~\ref{lem:expansion}(b), $g\ge nb/(18t)$. The set
$B'=\inter^+(J)$ satisfies $N^-(B')\subseteq J$, so $|B'|\le b\le n^4$ by the normalized matching
property, and then Lemma~\ref{lem:expansion}(b) gives $|B'|\le18tb/n$. So the term is at most
$2^{18tb/n-0.99nb/(18t)}\le2^{-nb/(20t)}$, since $0.99/18-1/20=0.005$ and $0.005\,n/t\ge18t/n$ by Lemma~\ref{lem:range}(ii).
As $n/(40t)\ge\log_2(4en^2)$ by Lemma~\ref{lem:range}(ii), these sets contribute at most
$\sum_{b>n/10}2^{-nb/(40t)}\le2\cdot2^{-n^2/(400t)}\le2^{-n}$, as $n/t\ge400$.

\emph{Case $b>n^4$.} By~\eqref{eq:isodown} at layer $m+1$ (compare~\cite[Lemma~A.5]{JPS}), where $\ell_m/\ell_{m+1}=1$, applied to
$[J]$ (note that $N^-([J])=N^-(J)$), we have $\tau_J:=g-a\ge1.89a/(tn)$, hence $\tau_J\ge q_1g$ as in the proof of~\eqref{eq:primalhalf}.
Let $A=\iota(J)\subseteq Q$; then $|[A]|=a$, $|N^+(A)|=g$ and $\inter(A)=\iota(\inter^+(J))\subseteq P$
in the notation of Lemma~\ref{lem:threeL} with $T=m+1$. Its hypotheses hold: (H1) holds by Lemma~\ref{lem:range}(iii), (H2)
holds since $\tau_J\ge q_1g$ (Section~\ref{sec:centralgraphs}), and (H3) holds since $\tau_J\ge1.89n^3/t$. So, by
Lemma~\ref{lem:threeL} and~\eqref{eq:PhiP}, for each class $(a,g)$,
\[
\sum_J2^{|\inter^+(J)|-(1-\beta)g}\le\ell\,2^{\beta g-\gamma \tau_J/\log n+2.886\,ng2^{-n/3}}
\le\ell\,2^{-(\frac1{16.2}-\frac1{65})\frac{q_1g}{\log n}+2.886\,ng2^{-n/3}}\le\ell\,2^{-2\beta g},
\]
because $\frac1{16.2}-\frac3{65}\ge0.01557$ and $2.886\,n2^{-n/3}\le0.01557\,q_1/\log n$ (as $t\le n$ and
$n\ge10^{15}$). As $g\ge a\ge b>n^4$ and there are at most
$t^{2n}$ classes, these sets contribute at most $t^{3n}2^{-2\beta n^4}\le2^{-n}$, because
$2\beta n^4=0.0289\,n^2\cdot n/(t\log n)\ge3n\log_2t+n$ by Lemma~\ref{lem:range}(ii).

As $n\ge10^{15}$, the total is at most $2^{-0.4455n+2}+2\cdot2^{-n}\le2^{-2n/5}$. The claim for $S\subseteq Q$
follows by applying $\iota$.
\end{proof}

\begin{lemma}\label{lem:ZP}
$Z_P:=\sum_{A\subseteq P}2^{-|N^+(A)|}\le2\exp(\ell_-2^{-2n/5})$, and
$Z_{P'}:=\sum_{B\subseteq P'}2^{-|N^-(B)|}=Z_P$.
\end{lemma}

\begin{proof}
Split each $A$ into its 2-linked components. They have disjoint sets of upper covers, hence disjoint
closures, so at most one of them has closure larger than $\ell_-/2$. With $K=M-(m-1)=\frac32$,
Corollary~\ref{cor:nearfull} bounds the total weight of the
near-full 2-linked sets by $2^{-\ell_-/(16t^2n\log n)}\le1$, and the per-vertex sum over 2-linked
$A'\ni u$ with $|[A']|\le\ell_-/2$ is at most $2^{-2n/5}$, as shown before~\eqref{eq:PhiP}. Hence
$Z_P\le2\exp(\ell_-2^{-2n/5})$. The second claim follows from the mirror.
\end{proof}

Let $N_{\le2}(A)$ be the set of elements of $P\cup Q'$ within distance $2$ of $A$ in the Hasse diagram, so
that a polymer $B$ is incompatible with $A$ exactly when $B\cap N_{\le2}(A)\ne\emptyset$, and define
$\eta$, $\nu$ and $\theta$ as before Lemma~\ref{lem:KP}.

\begin{lemma}\label{lem:KPodd}
The Koteck\'y--Preiss condition holds for the phase-$0$ model with these functions, and
$\sum_\Gamma|w(\Gamma)|e^{\theta(\Gamma)}\le10\,t^n/n^4$.
\end{lemma}

\begin{proof}
As in the proof of Lemma~\ref{lem:KP} it suffices to show $\Psi(v)=\sum_{B\ni v}w(B)e^{\eta(B)+\theta(B)}\le n^{-6}$
for every $v\in P\cup Q'$. Here $\eta(B)\le\min\{5|B|/n^4,2\ell/n^6\}$, as $|P\cup Q'|\le2\ell$.

For $v\in P$ we follow the proof of Lemma~\ref{lem:KP} with $L_{M-1}$ replaced by $P=L_{m-1}$. Two
inputs change: \eqref{eq:primalhalf} is used at $k=m-1$, that is, with $K=M-k=\frac32$ instead of $K=1$;
and Corollary~\ref{cor:nearfull} is used with $K=\frac32$, together with $\ell_-\ge\ell/3$ in place of
$\ell_M\le2\ell_{M-1}$. Small polymers contribute at most $n^{-8}$ and medium ones at most $2\cdot2^{-0.05n}$, by
Lemma~\ref{lem:expansion} and Lemma~\ref{lem:range}(ii); large ones with $|[B]|\le\ell_-/2$ at most $2^{-n}$,
by~\eqref{eq:primalhalf} at $k=m-1$ and Lemma~\ref{lem:range}(ii). Near-full ones (which have more than $n^4$ elements, as in the proof of Lemma~\ref{lem:reduce}, so that
$\theta=n^2\log2$ for them) contribute, by
Corollary~\ref{cor:nearfull} with $K=\frac32$ and $\ell_-\ge\ell/3$ (Lemma~\ref{lem:layercmp}), at most
$2^{-\ell/(48t^2n\log n)+2.886\ell/n^6+n^2}\le2^{-\ell/(96t^2n\log n)+n^2}\le n^{-6}/3$, because
$2.886\cdot96\,t^2n\log n\le n^6$ by Lemma~\ref{lem:range}(ii) and $\ell/(96t^2n\log n)\ge2^{n/2}/(96n^2)\ge n^2+\log_2(3n^6)$.

For $v\in Q'$, polymers with $|J|\le n/10$ have empty interior and contribute at most $n^{-8}$, as in
Lemma~\ref{lem:KP}. For $n/10<|J|\le n^4$ the extra factor $2^{|\inter^+(J)|}\le2^{18t|J|/n}$ changes
the exponent to $-n|J|/(108t)+18t|J|/n+8|J|/n^4\le-n|J|/(120t)$, as $18t/n+8n^{-4}\le n/(1080t)$, and as
$n/(240t)\ge\log_2(4en^2)$ these
polymers contribute at most $\sum_{b>n/10}2^{-nb/(240t)}\le2^{-n}$ (each step by Lemma~\ref{lem:range}(ii)). Let $|J|>n^4$, and let
$a=|[J]|$ and $g=|N^-(J)|$. Then $\eta(J)\le5|J|/n^4\le5a/n^4$, so
$e^{\eta+\theta}\le2^{7.22a/n^4+n^2}$ as in the proof of Lemma~\ref{lem:KP}. As in the last case of Lemma~\ref{lem:tilt}, with $\beta=0$,
Lemma~\ref{lem:threeL} applies, $\tau_J\ge1.89a/(tn)$ and $\tau_J\ge q_1g$. Split the gain $\gamma \tau_J/\log n$
as two halves of at least $\tau_J/(32.4\log n)$ each. The second half is at least $q_1g/(32.4\log n)$, which
absorbs the factor $2^{2.886\,ng2^{-n/3}}$, since $2.886\,n2^{-n/3}\le q_1/(32.4\log n)$ (as $t\le n$ and
$n\ge10^{15}$). The first half is at least
$1.89a/(32.4\,tn\log n)\ge0.0583\,a/(tn\log n)$, and $7.22a/n^4\le0.0083\,a/(tn\log n)$, as $n^3\ge870\,t\log n$ by Lemma~\ref{lem:range}(ii). So,
with $a>n^4$ and at most $t^{2n}$ classes $(a,g)$, these polymers contribute at most
$t^{3n}2^{n^2-0.05n^3/(t\log n)}\le2^{-n}$, by Lemma~\ref{lem:range}(ii). There are
no near-full polymers in $Q'$, by definition.

So $\Psi(v)\le n^{-8}+2\cdot2^{-0.05n}+2^{-n}+n^{-6}/3\le n^{-6}$ for all $v\in P\cup Q'$, and the rest is
as in Lemma~\ref{lem:KP}, using $|P\cup Q'|\le2t^n$.
\end{proof}

\emph{Removing the interior terms.} The weights $w(J)=2^{|\inter^+(J)|-|N^-(J)|}$ of the phase-$0$
model contain the interior terms $2^{|\inter^+(J)|}$, which are absent from the model $\Xi(q)$ of
Section~\ref{sec:intro}. They vanish for polymers with at most $n/10$ elements, so they do not affect
the cluster terms of order below $\bar m_t$; larger polymers enter only through the tail bound. This is
the content of the next lemma.

\begin{lemma}\label{lem:tailodd}
Let $\bar m_t$ be as in Lemma~\ref{lem:tail}. For the phase-$0$ model,
\[
\sum_{\|\Gamma\|\ge\bar m_t}|w(\Gamma)|\le2^{-n/2+24\log_2^2n+26\log_2n+10.3}\qquad\text{and}\qquad
\sum_\Gamma|w(\Gamma)|\le40\,t^nn^62^{-n/2}.
\]
Moreover, $\sum_{\|\Gamma\|=k}w(\Gamma)=T_k$ for
$k<\bar m_t$, with $T_k$ as in Section~\ref{sec:intro}.
\end{lemma}

\begin{proof}
The first two claims follow from Lemma~\ref{lem:KPodd} exactly as Lemma~\ref{lem:tail} follows from
Lemma~\ref{lem:KP}. A cluster with $\|\Gamma\|=k<\bar m_t$ consists of polymers of size at most
$k\le2\log_2t+2<n/10$, as $t\le n$ and $n\ge10^{15}$. For such $J\subseteq Q'$ we have $\inter^+(J)=\emptyset$, as in the proof of
Lemma~\ref{lem:tilt}, and $|[J]|\le|N^-(J)|\le n|J|<\ell/2$ by (F1), so the restriction
$|[J]|\le\ell/2$ is void and $w(J)=2^{-|N^-(J)|}$. These are the polymers and weights of the model
whose partition function is $\Xi(q)$ of Section~\ref{sec:intro} (with $\mathcal L=P$, $\mathcal U=Q'$). The two
models differ only in polymers with more than $n/10$ elements, and a cluster of total size $k$
contains only polymers with at most $k$ elements, so for $k<\bar m_t$ the sum $\sum_{\|\Gamma\|=k}w(\Gamma)$
is the same in both models. The argument of Lemma~\ref{lem:lambda} then gives the last claim.
\end{proof}

\begin{lemma}\label{lem:XiW}
$\Xi_W\le2^{-\beta\ell/4}$.
\end{lemma}

\begin{proof}
For $J$ counted in $\Xi_W$, (F1) gives $|N^-(J)|\ge|[J]|>\ell/2$, so
\[
2^{-|N^-(J)|}\le2^{-\beta\ell/2}\,2^{-(1-\beta)|N^-(J)|}.
\]
We drop the compatibility between $A$ and $J$, and use (F3), $\prod(1+x_i)\le\exp(\sum x_i)$ and Lemma~\ref{lem:tilt},
\[
\Xi_W\le Z_P\,2^{-\beta\ell/2}\sum_{J}\prod_i2^{|\inter^+(J_i)|-(1-\beta)|N^-(J_i)|}\le Z_P\,2^{-\beta\ell/2}\exp\bigl(\ell\,2^{-2n/5}\bigr),
\]
where the sum is over $J\subseteq Q'$ whose components $J_i$ have closures at most $\ell/2$. By
Lemma~\ref{lem:ZP} and $\ell_-\le\ell$ this is at most
$2^{1-\beta\ell/2+2.886\,\ell2^{-2n/5}}\le2^{1-\beta\ell/2+\beta\ell/16}\le2^{-\beta\ell/4}$, because
$2.886\cdot2^{-2n/5}\le\beta/16$ (as $\beta\ge0.94/(65n^2\log n)$ and $n\ge10^{15}$) and
$\beta\ell/16\ge n\ge1$ (as $\ell\ge2^{n/2}t^2$).
\end{proof}

\begin{lemma}\label{lem:coex}
$|U^*\cap V^*|\le2^{\ell}\,2^{-\beta\ell/8}$.
\end{lemma}

\begin{proof}
By~\eqref{eq:P4sym}, $|U^*\cap V^*|$ is the sum of $2^{|\inter^-(S)|+|\inter^+(J)|}$ over pairs
$S\subseteq Q$, $J\subseteq Q'$ with $S\cap N^-(J)=\emptyset$ and $|[S]|,|[J]|\le\ell/2$; by (F3) all
components of $S$ and of $J$ then have closures at most $\ell/2$. We split the sum into three parts.

(a) $|N^+(S)|\ge\ell/4$. For fixed $S$, the set $J$ ranges over subsets of $F=Q'\setminus N^+(S)$, and
$\sum_{J\subseteq F}2^{|\inter^+(J)|}$ is the number of pairs $(I_1,I_2)$ with $I_2\subseteq P'$,
$N^-(I_2)\subseteq F$ and $I_1\subseteq F\setminus N^-(I_2)$, which is at most $2^{|F|}Z_{P'}$. So this
part is at most
\[
2^\ell Z_P\sum_S2^{|\inter^-(S)|-|N^+(S)|}\le2^\ell Z_P\,2^{-\beta\ell/4}\exp(\ell\,2^{-2n/5}),
\]
by the tilt argument of Lemma~\ref{lem:XiW} and Lemma~\ref{lem:tilt} for $S$.

(b) $|N^-(J)|\ge\ell/4$. By the mirror, the same bound holds.

(c) $|N^+(S)|<\ell/4$ and $|N^-(J)|<\ell/4$. Then
$2^{|\inter^-(S)|}\le2^{\ell/4}\,2^{|\inter^-(S)|-|N^+(S)|}$, and similarly for $J$. Dropping the
compatibility and using Lemma~\ref{lem:tilt} with $\beta=0$, this part is at most
$\bigl(2^{\ell/4}\exp(\ell\,2^{-2n/5})\bigr)^2=2^{\ell/2}\exp(2\ell\,2^{-2n/5})$.

With Lemma~\ref{lem:ZP} and $\ell_-\le\ell$, the total is at most
$2^\ell\bigl(4\cdot2^{-\beta\ell/4}+2^{-\ell/2}\bigr)\exp(2\ell\,2^{-2n/5})\le2^\ell\cdot5\cdot2^{-\beta\ell/4+2.886\,\ell2^{-2n/5}}\le2^\ell\,2^{-\beta\ell/8}$,
since $2.886\,\ell2^{-2n/5}\le\beta\ell/16$ and $\log_25\le n\le\beta\ell/16$, as in the proof of Lemma~\ref{lem:XiW}.
\end{proof}

\begin{proof}[Proof of Theorem~\ref{thm:uniform} for odd $(t-1)n$]
By~\eqref{eq:twophase}, Lemmas~\ref{lem:XiW} and~\ref{lem:coex}, and $\Xi_0\ge1$,
$\alpha_4=2^{\ell+1}\,\Xi_0(1+\varepsilon_{\mathrm{ph}})$ with
$|\varepsilon_{\mathrm{ph}}|\le\Xi_W+|U^*\cap V^*|/2^{\ell+1}\le2^{-\beta\ell/4}+2^{-\beta\ell/8-1}\le2^{-\beta\ell/8}\le2^{-n}$,
since $\beta\ell/16\ge n$ (proof of Lemma~\ref{lem:XiW}). By Lemmas~\ref{lem:KPodd} and~\ref{lem:tailodd}, the cluster expansion of $\Xi_0$ converges
absolutely and $\log\Xi_0=\sum_{k<\bar m_t}T_k+\omega$ with
$|\omega|\le2^{-n/2+24\log_2^2n+26\log_2n+10.3}$. With Theorem~\ref{thm:reduce},
$1+\varepsilon=(1+\varepsilon_{\mathrm{red}})(1+\varepsilon_{\mathrm{ph}})e^{\omega}$, so
$|\varepsilon|\le2(|\varepsilon_{\mathrm{red}}|+|\varepsilon_{\mathrm{ph}}|+|\omega|)\le2^{-n/2+24\log_2^2n+26\log_2n+13}$, and
$|\varepsilon|\le e^{-n/3}$ as in the even case.
\end{proof}

\begin{proof}[Proof of Corollary~\ref{cor:uniform} for odd $(t-1)n$]
The upper bound follows from Lemma~\ref{lem:tailodd} as in the even case, with one more additive $1$
for the factor $2$: the numerator becomes $2+\log_2e\cdot\log\Xi_0$, and
$2tn/t^n+57.8\,tn^72^{-n/2}\le2^{-n/2+8\log_2n+7}$. For the lower bound, which holds for all odd $(t-1)n$ with $n\ge3$, the antichains
of $L_{[m-1,m]}$ and those of $L_{[m+1,m+2]}$ are antichains of $[t]^n$, and only the empty set is
counted twice. As in the even case,
$\alpha([t]^n)\ge2\cdot2^\ell(1+2^{-n})^{\ell_-}-1\ge2^\ell(1+2^{-n})^{\ell_-}$. By Lemma~\ref{lem:layercmp}, $\ell_-\ge\ell/3$, so
$\log_2\alpha([t]^n)-\ell\ge\ell_-2^{-n}\ge2^{-n-2}\ell$.
\end{proof}

\subsection{\texorpdfstring{The first term $T_1$}{The first term T\_1}}\label{sec:T1}
In this subsection $(t-1)n$ may be even or odd.

\begin{proof}[Proof of Proposition~\ref{prop:T1}]
Write $F_t(z)=\sum_{j=0}^{t-1}w(j)z^j$, with $w$ as before~\eqref{eq:T1closed}, and $\mathfrak a_k=[z^k]F_t(z)^n$. Since $z^{t-1}F_t(1/z)=2+z+\dots+z^{t-1}$, the
second coefficient in~\eqref{eq:T1closed} is $\mathfrak a_{(t-1)n-m-1}$, so $T_1=2^{-n}(\mathfrak a_{m-1}+\mathfrak a_{(t-1)n-m-1})$. If
$(t-1)n$ is even, then $m=\bar a n$ and both indices equal $\bar a n-1$; if $(t-1)n$ is odd, then
$m=\bar a n-\frac12$ and the indices are $\bar a n-\frac32$ and $\bar a n-\frac12$.

For $z>0$ let $X_z$ take the value $j\in\{0,\dots,t-1\}$ with probability $w(j)z^j/F_t(z)$. Then
$\Psi_t(s)=\log F_t(e^s)$ has $\Psi_t'(s)=\mathbb E X_{e^s}$ and $\Psi_t''(s)=\operatorname{Var}X_{e^s}>0$, so
$\Psi_t'$ is strictly increasing, with $\Psi_t'(s)\to0$ as $s\to-\infty$ and $\Psi_t'(s)\to t-1$ as $s\to+\infty$, and $\Psi_t'(s)=\bar a$ has a unique solution $s=\log r$. As
$\Psi_t'(0)=F_t'(1)/F_t(1)=(t-1)(t+2)/(2(t+1))>\bar a$, we have $r<1$. Since $\Psi_t(s)-\bar a s$ is strictly convex
with its minimum at $s=\log r$, $z^{-\bar a}F_t(z)$ is minimized exactly at $z=r$, which gives the second
expression for $\varrho_t$. Let $X=X_r$. Then $\mathbb EX=rF_t'(r)/F_t(r)=\bar a$, and
$\operatorname{Var}X=(r^2F_t''(r)+rF_t'(r))/F_t(r)-\bar a^2=\sigma_t^2$. If $S_n$ is the sum of $n$ independent copies
of $X$, then $\mathfrak a_k=F_t(r)^nr^{-k}\,\mathbb P(S_n=k)$ for every $k$.

The variable $X$ is bounded and takes the values $0$ and $1$ with positive probability, so its
distribution is a lattice distribution with maximal step~$1$. The local limit theorem with asymptotic
expansion~\cite[Ch.~VII, Theorem~13]{Pet75} (see also~\cite{Ess45}), applied with four moments, therefore gives, uniformly in integers $k$,
\[
\sigma_t\sqrt n\,\mathbb P(S_n=k)=\mathcal N(x_k)+E_1(x_k)n^{-1/2}+E_2(x_k)n^{-1}+o(n^{-1}),\qquad x_k=\frac{k-\bar a n}{\sigma_t\sqrt n},
\]
where $\mathcal N(x)=e^{-x^2/2}/\sqrt{2\pi}$, $E_1(x)=\frac{\kappa_3}{6\sigma_t^3}(x^3-3x)\mathcal N(x)$ with $\kappa_3$ the
third cumulant of $X$, and $E_2$ is $\mathcal N$ times a polynomial whose coefficients depend only on the
distribution of $X$. For $k=\bar a n+b$ with $|b|\le\frac32$ we have $x_k=O_t(n^{-1/2})$, so
$\mathcal N(x_k)=(1+O_t(n^{-1}))/\sqrt{2\pi}$; since $E_1$ is odd, $E_1(x_k)=-\kappa_3b\,\mathcal N(0)/(2\sigma_t^4\sqrt n)+O_t(n^{-3/2})=O_t(n^{-1/2})$; and $E_2(x_k)=O_t(1)$. Hence
\[
\mathfrak a_{\bar a n+b}=\bigl(1+O_t(n^{-1})\bigr)\frac{F_t(r)^n\,r^{-\bar a n-b}}{\sigma_t\sqrt{2\pi n}} .
\]
For even $(t-1)n$ this gives $T_1=2^{1-n}\mathfrak a_{\bar a n-1}=(1+O_t(n^{-1}))\,\varrho_t^{\,n}\,2r/(\sigma_t\sqrt{2\pi n})$,
and for odd $(t-1)n$ it gives $T_1=2^{-n}(\mathfrak a_{\bar a n-3/2}+\mathfrak a_{\bar a n-1/2})=(1+O_t(n^{-1}))\,
\varrho_t^{\,n}(r^{3/2}+r^{1/2})/(\sigma_t\sqrt{2\pi n})$.

Finally, $\varrho_t<\frac12F_t(1)=\frac{t+1}2$, since the minimum is attained only at $r\ne1$. For $z>0$ we have
$F_t(z)>\sum_{j=0}^{t-1}z^j$, and pairing $j$ with $t-1-j$ gives
$z^{-\bar a}\sum_{j=0}^{t-1}z^j=\frac12\sum_{j=0}^{t-1}(z^{j-\bar a}+z^{\bar a-j})\ge t$. Hence $z^{-\bar a}F_t(z)>t$
for all $z>0$, and $\varrho_t>t/2$ because the minimum is attained.
\end{proof}

The proof of Corollary~\ref{cor:T1dom} uses the bound in the proof of Lemma~\ref{lem:tail} for clusters of
total size at least $2$. It is of order $(t/2)^n$ up to a power of $n$, and $T_1$ is larger than this by a factor
of at least $2^{n/(2t)}$, up to a power of $n$, because the average number of coordinates equal to $t-1$ of an element of
$L_{m-1}$ is at least $n/(2t)$.

\begin{proof}[Proof of Corollary~\ref{cor:T1dom}]
(i) \emph{The terms with $k\ge2$.} Since $2t^2\ge18$, we have $\bar m_t\ge5$, and we may take $r=2$ in the display in the proof
of Lemma~\ref{lem:tail}. It gives, over the clusters of the central polymer model,
\[
\sum_{\|\Gamma\|\ge2}|w(\Gamma)|\le2^{\,n\log_2t-(n-2)+4+20\log_2n+\log_210-4\log_2n}=640\,n^{16}\Bigl(\frac t2\Bigr)^n .
\]
If $(t-1)n$ is odd, the same bound holds for the phase-$0$ model, by the same proof with Lemma~\ref{lem:KPodd} in place of
Lemma~\ref{lem:KP}. By Lemma~\ref{lem:lambda} if $(t-1)n$ is even, and by Lemma~\ref{lem:tailodd} if it is odd,
$T_k=\sum_{\|\Gamma\|=k}w(\Gamma)$ for $k<\bar m_t$. Hence
$\sum_{k=2}^{\bar m_t-1}|T_k|\le640\,n^{16}(t/2)^n$.

\emph{A lower bound for $T_1$.} Let $x$ be a uniformly random element of $L_{m-1}$. Since $|N^+(x)|=n-c_{t-1}(x)$, Jensen's
inequality gives
\[
T_1\ge\sum_{x\in L_{m-1}}2^{-|N^+(x)|}=2^{-n}\ell_{m-1}\,\mathbb E\,2^{c_{t-1}(x)}\ge2^{-n}\ell_{m-1}\,2^{\mathbb E\,c_{t-1}(x)},\qquad
\mathbb E\,c_{t-1}(x)=n\,\mathbb P(x_1=t-1).
\]
We claim that $\mathbb P(x_1=t-1)\ge1/(2t)$. Write $\ell'_j=|L_j(n-1)|$ for the layer sizes of $[t]^{n-1}$ and
$\ell'=\max_j\ell'_j$. Then $\mathbb P(x_1=t-1)=\ell'_{m-t}/\ell_{m-1}$, and
$\ell_{m-1}=\sum_{v=0}^{t-1}\ell'_{m-1-v}\le t\ell'$. The middle of $[t]^{n-1}$ is at $M'=M-(t-1)/2$, and $m-t=M'-K$ with
$K=(t+1)/2$ if $(t-1)n$ is even and $K=(t+2)/2$ if it is odd; in both cases $1\le K\le t$. By
Lemma~\ref{lem:ratio2} in $[t]^{n-1}$, which applies by Lemma~\ref{lem:range}(i), $\ell'/\ell'_{m-t}$ is a product of the ratios
$\rho_{M'-i}$ with $i\in\{K,K-1,\dots\}$, $i\ge1$, so
\[
\frac{\ell'}{\ell'_{m-t}}\le\exp\Bigl(\sum_i\frac{7(2i-1)}{t^2(n-1)}\Bigr)\le\exp\Bigl(\frac{7K^2}{t^2(n-1)}\Bigr)\le e^{7/(n-1)}\le2 .
\]
This proves the claim. By Lemma~\ref{lem:range}(v), $\ell_{m-1}\ge t^n/(2tn)$, so
\begin{equation}\label{eq:T1lower}
T_1\ge\frac{2^{n/(2t)}}{2tn}\Bigl(\frac t2\Bigr)^n .
\end{equation}

\emph{Conclusion.} The two bounds give
$\sum_{k=2}^{\bar m_t-1}|T_k|\le1280\,tn^{17}2^{-n/(2t)}\,T_1\le\frac12\,2^{-n/(3t)}\,T_1$, because
$2560\,tn^{17}\le2560\,n^{18}\le2^{n/(6t)}$ by Lemma~\ref{lem:range}(ii). By Theorem~\ref{thm:uniform},
\[
\log\alpha([t]^n)-(\ell(t,n)+\mathfrak p)\log2=T_1+\sum_{k=2}^{\bar m_t-1}T_k+\log(1+\varepsilon),\qquad|\log(1+\varepsilon)|\le2e^{-n/3}.
\]
By~\eqref{eq:T1lower}, $T_1\ge1$, and as $t\ge3$, $2e^{-n/3}\le\frac12\,2^{-n/9}\le\frac12\,2^{-n/(3t)}\,T_1$. Dividing by $\log2$ gives (i).

(ii) This follows from (i) and Proposition~\ref{prop:T1}, since $2^{-n/(3t)}=O_t(n^{-1})$.

(iii) With $\mathfrak a_k$, $F_t$ and $r<1$ as in the proof of Proposition~\ref{prop:T1}, $\mathfrak a_k\le r^{-k}F_t(r)^n$ for every
$k$. The two indices in $T_1=2^{-n}(\mathfrak a_{m-1}+\mathfrak a_{(t-1)n-m-1})$ are less than $\bar a n$, so both coefficients are at most
$r^{-\bar a n}F_t(r)^n=(2\varrho_t)^n$, and $T_1\le2\varrho_t^{\,n}$. By~\eqref{eq:T1lower}, $T_1\ge(3/2)^n/(2n^2)\ge100$, so
$\mathfrak p\le T_1/100$. As $\ell(t,n)\ge t^n/(tn)$, (i) gives
\[
\frac{\log_2\alpha([t]^n)}{\ell(t,n)}-1\le\Bigl(\frac1{100}+(1+\delta)\log_2e\Bigr)\frac{T_1}{\ell(t,n)}\le1.5\cdot2\varrho_t^{\,n}\cdot\frac{tn}{t^n}
=3tn\Bigl(\frac{\varrho_t}t\Bigr)^n .
\]
Finally $\varrho_t<(t+1)/2$ gives $(\varrho_t/t)^n\le2^{-n}(1+1/t)^n\le2^{-n}e^{n/t}$.
\end{proof}

\section{Concluding remarks}\label{sec:concl}

\subsection{\texorpdfstring{Beyond $t\approx n/\mathrm{polylog}\,n$}{Beyond t = n/polylog n}}
Theorem~\ref{thm:uniform} stops at $t=n/(C_0\log^4n)$ because of two conditions, each of which
requires $t\log^4n\ll n$. The first is the condition $(C/(c\lambda))\log^3d\le\varepsilon_0d$ of the
container lemma, Lemma~\ref{lem:range}(iii): for the flow of Theorem~\ref{thm:flow} the ratio of the upper and lower bounds
on the weights is of order $t\log n$. The second is Lemma~\ref{lem:range}(iv), which makes the range of layers where the
dual gas works overlap the range where the layer ratio alone suffices.
For $t\ge e^{\theta n}$ with $\theta>0$ fixed, $\log_2\alpha([t]^n)=(1+2^{-\Theta(n)})\ell(t,n)$ is proved, by a different
method, in the later preprint~\cite{AshT}. After that preprint, Aquila~\cite[Theorem~1]{Aqu} gave a proof for all $t\ge2$ and all large $n$, in an unrefereed manuscript.

By Corollary~\ref{cor:T1dom}, $T_1$ dominates the sum of the terms $T_k$, $k\ge2$, of Theorem~\ref{thm:uniform}. For
$t\ge4$ we have not determined the order of each of these terms, nor the smallest number of terms that gives
$\alpha([t]^n)$ up to a factor $1+o(1)$; the number in Theorem~\ref{thm:uniform} is not optimal in general. For $t=3$ two terms
suffice~\cite[Theorem~1.1]{JPS}.

\begin{remark}\label{rem:breakdown}
We expect the exact form of Theorem~\ref{thm:uniform} to fail once $t$ is exponentially large in $n$,
roughly from $t\approx2^{n/4}$ on. Heuristically, single elements two layers above or below the middle
layer, near the corners of the box, then contribute terms that the truncated cluster expansion does
not contain; and once $t$ is of order $2^{n/2}$, moving a face of the box up or down by one layer beats
the middle layer. These corrections are of relative order at most $2^{-\Omega(n)}$, so they are
consistent with the logarithmic form.

This remark was written before the later preprint~\cite{AshF} of the author. It is proved there that, for large $n$, the formula of Theorem~\ref{thm:uniform} gives $\alpha([t]^n)$ up to a factor $1+o(1)$ for
$3\le t\le2^{n/4}n^{-100}$. With a slightly larger number of terms, the formula holds in this sense for $t\le t_4(1-\omega/n)$, for any $\omega\to\infty$,
where $t_4$ is of order $n2^{n/4}$; with that number of terms it is too small by a factor of at least $e-o(1)$ for $t_4\le t\le2^{n^3}$. That preprint is unrefereed too.
\end{remark}

We do not know whether $\max nf^*$ is bounded in Theorem~\ref{thm:flow}; in the cases listed in
Remark~\ref{rem:flow} it is below $3$, but it is larger for $t=10$ and $n=28$. A normalized matching flow with weights at most $O(1/n)$
and at least of order $1/(tn)$ would
improve the first condition to $t\log^3n\ll n$, but the second would still require $t\log^4n\ll n$.

\subsection{Minimal conditions for the container lemma}
Jenssen, Park and Sarantis write that ``identifying the minimal conditions under which a container
lemma for irregular graphs holds would be of independent interest''~\cite[\S1.3.1]{JPS}. Lemma~\ref{lem:container} shows that the local degree condition can be replaced by the
existence of a weighting with row sums $1$, column sums in $[\lambda,\rho]$, and weights in $[c/d,C/d]$,
at the cost of the condition $(C/(c\lambda))\log^3d\ll d$. It would be interesting to know whether
the lower bounds $c$ and $\lambda$ can be dropped.

\subsection*{Acknowledgements}
I thank Istv\'an Tomon for comments on an earlier version of this paper.

\subsection*{Declaration on the use of AI}
The author proposed ideas, chose the directions and guided the work. An AI system (Claude, Anthropic)
worked out the detailed arguments and proofs, searched the literature, did the computations and wrote
the scripts, drafted and edited the text, and was used to check the proofs. The versions used were
Claude Opus~5.5 and Claude Opus~5.6. The proofs have not been checked in full by a human expert. The author
assumes full responsibility for the content and correctness of the paper.

\appendix
\section{Approximations}\label{app:approx}
In this appendix we prove the approximation step of Lemma~\ref{lem:container}, which
replaces~\cite[Lemmas~4.5 and~4.7]{JPS}. The argument is that of Sapozhenko~\cite{Sap87}, as presented by
Galvin~\cite[\S\S5.3--5.4]{Gal19} and by Jenssen, Park and Sarantis~\cite[Appendix~B]{JPS}, and we
follow it closely: the $\bar d$-approximation follows~\cite[proof of Lemma~5.4]{Gal19}
and~\cite[\S B.1]{JPS}, and Steps~1 and~2 of the $\psi_0$-approximation follow~\cite[\S5.4]{Gal19}
and~\cite[\S B.2]{JPS}. See also the refined container lemma of
Jenssen, Malekshahian and Park~\cite{JMPr}. We use the setting and the hypotheses of
Lemma~\ref{lem:container}, with $\Lambda=\log d$, $\delta'=\frac16$, $\mu=4$, $\psi_0=\lambda\delta'd/(\mu C\Lambda)$ and
$G_2$ as in its proof. Then $C\psi_0/d\le\lambda/2$ and $\psi_0<\delta d/2$. Put
\[
\bar d=\frac{\delta d}2,\qquad p=\frac{3\Lambda}{1+\bar d\,(\delta d-1)} .
\]

\begin{lemma}[{cf.~\cite[Lemmas~4.5 and~4.7]{JPS} and~\cite[Lemmas~5.4 and~5.5]{Gal19}}]\label{lem:approx}
Fix $\varkappa\ge1$, and consider the sets $A\in\mathcal G(a,g)$ with
$|\nabla(N(A),X\setminus[A])|=\varkappa$. Each of them has a $\psi_0$-approximation, and these approximations can be chosen from a family of at most
$|Y|\,2^{0.453\,G_2}$ pairs $(S,F)$.
\end{lemma}

We use two tools. The first is the count of connected sets already quoted in Section~\ref{sec:jps}: in a
graph of maximum degree $D$, at most $(eD)^{k-1}$ connected sets of size $k$ contain a given vertex
(see~\cite[\S2.2]{Gal19} and~\cite[Lemma~5.6]{JPS}).
The second is the covering lemma of Lov\'asz~\cite{Lov75} and Stein~\cite{Ste74}, in the form
of~\cite[Lemma~2.3]{Gal19} and~\cite[Lemma~B.1]{JPS}; we include the standard greedy proof.

\begin{lemma}[{Lov\'asz~\cite{Lov75}, Stein~\cite{Ste74}}]\label{lem:greedy}
Let $H$ be a bipartite graph on $U\cup W$ in which every $u\in U$ has at least $x$ neighbors and every
$w\in W$ has at most $y$ neighbors. Then some $W'\subseteq W$ with $|W'|\le(|W|/x)(1+\log y)$ covers $U$,
that is, every $u\in U$ has a neighbor in $W'$.
\end{lemma}

\begin{proof}
Choose greedily a vertex $w$ covering the most uncovered points; when a step covers $k$ new points,
charge $1/k$ to each of them, and write $\operatorname{ch}(u)$ for the total charge of a point $u$. The total charge is $|W'|$. For fixed $w$, list $N_U(w)$ in the order in
which its points are covered. When its $j$-th point is covered, $w$ still covers at least $|N_U(w)|-j+1$
uncovered points, so that point is charged at most $1/(|N_U(w)|-j+1)$. Hence the points of $N_U(w)$
carry total charge at most $1+\frac12+\dots+\frac1y\le1+\log y$. As each $u$ has at least $x$ neighbors,
$|W'|=\sum_u\operatorname{ch}(u)\le\frac1x\sum_w\sum_{u\in N_U(w)}\operatorname{ch}(u)\le\frac{|W|}x(1+\log y)$.
\end{proof}

\begin{proof}[Proof of Lemma~\ref{lem:approx}]
\emph{The $\bar d$-approximation.} Fix $A$, let $G=N(A)$ and $G'=\{v\in G:d_{[A]}(v)\ge\bar d\}$. Every
$v\in G\setminus G'$ has more than $\delta d-\bar d=\delta d/2$ edges to $X\setminus[A]$, so
$|G\setminus G'|\le2\varkappa/(\delta d)$. For $v\in G'$ the sets $N(x)\setminus\{v\}$, $x\in N_{[A]}(v)$,
are disjoint because codegrees are at most $1$, so $|N(N_{[A]}(v))|\ge1+\bar d\,(\delta d-1)$; also
$N(N_{[A]}(v))\subseteq N([A])=G$.

As in~\cite[Claim~5.7]{Gal19} and~\cite[Lemma~B.2]{JPS}, choose $R_0\subseteq G$ by keeping each vertex independently with probability $p$. Then
$\mathbb E|R_0|=pg$, and the set $\Omega=\nabla(R_0,X\setminus[A])$ has $\mathbb E|\Omega|=p\varkappa$. The set
$R_2=G'\setminus N(N_{[A]}(R_0))$ has $\mathbb E|R_2|\le g(1-p)^{1+\bar d\,(\delta d-1)}\le gd^{-3}$. Let
$A_{\mathrm{low}}=\{x\in A:N(x)\cap G'=\emptyset\}$ and
$A_{\mathrm{unl}}=\{x\in A\setminus A_{\mathrm{low}}:\operatorname{dist}(x,R_0)>3\}$. For $x\notin A_{\mathrm{low}}$ pick
$v_x\in N(x)\cap G'$; if $R_0$ meets $N(N_{[A]}(v_x))$, then $\operatorname{dist}(x,R_0)\le3$. Hence
$\mathbb E|A_{\mathrm{unl}}|\le a\,d^{-3}\le\rho g\,d^{-3}$. By Markov's inequality, applied to four events of
probability at most $\frac15$ each, there is an $R_0$ with $|R_0|\le5pg$, $|\Omega|\le5p\varkappa$,
$|R_2|\le5gd^{-3}$ and $|A_{\mathrm{unl}}|\le5\rho gd^{-3}$; fix it. All neighbors of a vertex of
$A_{\mathrm{low}}$ lie in $G\setminus G'$, and every vertex of $G\setminus G'$ has at most $d$ neighbors, of which
fewer than $\bar d$ lie in $[A]$. So Lemma~\ref{lem:greedy}, with $x=\delta d$ and $y=\bar d$, gives
$R_1\subseteq G\setminus G'$ covering $A_{\mathrm{low}}$ with $|R_1|\le2(1+\log d)\varkappa/(\delta^2d^2)$. Let
$R_1'$ contain one neighbor of each $x\in A_{\mathrm{unl}}$, and $R=R_0\cup R_1\cup R_1'$. Every $x\in A$ is
within distance $3$ of $R$ and every vertex of $R$ is adjacent to $A$; since $A$ is 2-linked, $R$ is
(by~\cite[Lemma~2.1]{Gal19}; compare~\cite[Claim~B.3]{JPS}) connected in the graph $\Sigma^{(8)}$ on $Y$ in which two vertices are adjacent when their distance is at
most $8$. This graph has maximum degree $D\le d^8(1+d^{-2}+d^{-4}+d^{-6})$, and
\[
|R|\le m_{\max}:=5pg+\frac{2(1+\log d)\varkappa}{\delta^2d^2}+5\rho gd^{-3}.
\]
Finally $N_{[A]}(R_0)$ is $N(R_0)$ minus the endpoints in $X$ of the edges of $\Omega$, and the set
\[
F'=N(N_{[A]}(R_0))\cup R_2\qquad\text{satisfies}\qquad G'\subseteq F'\subseteq G .
\]
So $F'$ is determined by $R$, the subset $R_0\subseteq R$, the set $\Omega$ of edges at $R_0$ (at most
$d|R_0|$ candidates) and the set $R_2$, which lies in the ball of radius $4$ around $R$ in $Y$ (at most
$(1+d^2+d^4)|R|$ vertices).

\emph{The $\psi_0$-approximation.} Step~1: starting from $F''=F'$, as long as some $u\in[A]$ has more
than $\psi_0$ neighbors in $G\setminus F''$, add $N(u)\cap G$ to $F''$. Each step adds more than $\psi_0$
vertices of $G\setminus F'\subseteq G\setminus G'$, so the set $U$ of chosen vertices has
$|U|<m_1:=2\varkappa/(\delta d\psi_0)$, and $U\subseteq[A]$ lies in the ball of radius $5$ around $R$ in $X$
(at most $(d+d^3+d^5)|R|$ vertices). At the end, $F''=F'\cup(N(U)\cap G)\subseteq G$ and
$[A]\subseteq S'':=\{u\in X:d_{F''}(u)\ge d(u)-\psi_0\}$.

Step~2: starting from $S=S''$, as long as some $w\in Y\setminus G$ has more than $\psi_0$ neighbors in $S$,
remove $N(w)$ from $S$. The removed vertices lie in $S''\setminus[A]$, and every element of
$S''\setminus[A]$ has at least $\delta d-\psi_0$ edges into $F''\subseteq G$; these edges start in
$X\setminus[A]$, so $|S''\setminus[A]|\le\varkappa/(\delta d-\psi_0)$, and the set $W$ of chosen vertices has
$|W|<m_2:=\varkappa/((\delta d-\psi_0)\psi_0)$. It lies in the ball of radius $6$ around $R$ in $Y$. Let $S$ be
the final set and $F=F''\cup\{w\in Y:d_S(w)>\psi_0\}$.

Then $F\subseteq G$, because every $w\notin G$ has $d_S(w)\le\psi_0$; $S\supseteq[A]$; $d_F(u)\ge d(u)-\psi_0$
for $u\in S$; and $d_S(v)\le\psi_0$ for $v\notin F$. So $(S,F)$ is a $\psi_0$-approximation of $A$, and it is a
function of $(F',U,W)$: since $N(u)\subseteq N([A])=G$ for $u\in[A]$, we have $F''=F'\cup N(U)$, the set
$S''$ is determined by $F''$, and $S=S''\setminus N(W)$.

\emph{The count.} Using $\sum_{j\le k}\binom sj\le(es/k)^k$ and
$\sum_{k\le m_{\max}}2^k(eD)^{k-1}\le(2eD)^{m_{\max}}$, the number of pairs $(S,F)$ is at most
$|Y|e^{\mathcal E}$, where
\begin{multline*}
\mathcal E=m_{\max}\log(2eD)+k_\Omega\log\frac{5edpg}{k_\Omega}+k_2\log\frac{e(1+d^2+d^4)m_{\max}}{k_2}\\
+m_1\log\frac{e(d+d^3+d^5)m_{\max}}{m_1}+m_2\log\frac{e(1+d^2+\dots+d^6)m_{\max}}{m_2},
\end{multline*}
with $k_\Omega=5p\varkappa$ and $k_2=5gd^{-3}$; a term is omitted when its $k$ is less than $1$. Every term
increases with $\varkappa$, so we may take $\varkappa=\min\{d\tau/c,dg\}$, and by (H1) and (H2),
$g\le\varepsilon_0d^2\tau/\Lambda^3$ and $1/c\le\varepsilon_0\lambda d/(C\Lambda^3)$. Let $\xi=1/(\delta d-1)$; we use
$\delta\ge0.49$, $\rho\le2$ and $d\ge10^4$. Then:
\begin{itemize}[leftmargin=2em]
\item $5pg\le30(1+\xi)\varepsilon_0\tau/(\delta^2\Lambda^2)$, $2(1+\Lambda)\varkappa/(\delta^2d^2)\le2(1+\Lambda)\varepsilon_0\tau/(\delta^2\Lambda^3)$, and
$\log(2eD)\le8\Lambda+1.70$; the remaining term $5\rho gd^{-3}\le10\varepsilon_0\tau/(\Lambda^3d)$ of $m_{\max}$ is negligible: it adds less than $10^{-3}$ to the total below;
\item $k_\Omega\log(5edpg/k_\Omega)\le60(1+\xi)\varepsilon_0\tau/(\delta^2\Lambda)$, since $ecg/\tau\le e\varepsilon_0d^2/\Lambda^3\le d^2$;
\item $m_1\le m_1^*:=2\mu\varepsilon_0\tau/(\delta\delta'\Lambda^2)$. The $U$-term has the form
$m_1\bigl(1+\log(1.0001d^5)+\log(A'/m_1+\beta')\bigr)$, where $A'=5pg+5\rho gd^{-3}$ does not depend on $\varkappa$
and $\beta'=(1+\Lambda)\lambda\delta'/(\delta\mu C\Lambda)\le0.0943$. It increases with $m_1$, as its derivative is at
least $\log(1.0001d^5\beta')>0$ because $C\le d$, so we may put $m_1=m_1^*$. Then
$A'/m_1^*\le15(1+\xi)\delta'/(\delta\mu)\le1.28$, and the $U$-term is at most $m_1^*(5\Lambda+1.32)$;
\item $m_2\le m_1\,\delta d/(2(\delta d-\psi_0))\le0.505\,m_1$, since $\psi_0/(\delta d)\le1/(24\cdot0.49\Lambda)$, and
in the same way the $W$-term is at most $0.505\,m_1^*(6\Lambda+2.02)$;
\item the $R_2$-term is at most $40\varepsilon_0\tau/(\Lambda^2d)$.
\end{itemize}
In units of $\varepsilon_0\tau/\Lambda$ the total is at most
\begin{multline*}
\frac{30(1+\xi)(8+1.7/\Lambda)+2(1+\Lambda)(8\Lambda+1.7)/\Lambda^2+60(1+\xi)}{\delta^2}\\
+\frac{\mu(16.06+4.7/\Lambda)}{\delta\delta'}+\frac{40}{\Lambda d}+10^{-3}\le2161
\end{multline*}
for $\Lambda\ge9.2$ (the left-hand side decreases in $\Lambda$ and is less than $2160.1$ at $\Lambda=9.2$, $\delta=0.49$).
So $\mathcal E\le2161\,\varepsilon_0\tau/\Lambda=0.019449\,\tau/\Lambda\le0.906\cdot\frac{\log2}2\,G_2$, because
$G_2\ge0.124\,\lambda\tau/\Lambda\ge0.062\,\tau/\Lambda$ (for $\lambda\le1$ and $\Lambda\ge9.2$ the bracket in the
definition of $G_2$ is at least $0.744$, and $\lambda\ge\frac12$ by (W$_\rho$)) and $0.906\cdot\frac{\log2}2\cdot0.062\ge0.01946$; that is, $e^{\mathcal E}\le2^{0.453G_2}$ (recall that $\mathcal E$ is a natural logarithm).
\end{proof}

\section{Computational checks}\label{sec:checks}
All constants in the proofs are explicit closed-form expressions that can be checked by hand. The
ancillary script \texttt{constants\_interval.py} rechecks in interval arithmetic (or in exact rational
arithmetic) the numerical constants of Sections~\ref{sec:iso}--\ref{sec:container} and
Appendix~\ref{app:approx}, those in the proof of Lemma~\ref{lem:range}, and the thin constants of
Sections~\ref{sec:neardual}--\ref{sec:central}, deriving each printed constant from the printed constants
it depends on; the remaining elementary constants are checked by hand, and the inequalities derived
from Lemma~\ref{lem:range} also by the grid scripts \texttt{assemble.py} and \texttt{odd\_check.py}. Further ancillary scripts, not used in the
proofs, repeat these evaluations in floating point, check Lemma~\ref{lem:range} and the inequalities
derived from it on a grid of values of $n$, and compute small cases: those of
Remarks~\ref{rem:iso}, \ref{rem:PZ} and~\ref{rem:flow}, and the quantities of Lemma~\ref{lem:SLCT}
(entirely below its range $N\ge10^4$) and of Lemma~\ref{lem:SLC} (partly below its range); the
script \texttt{t1\_asymptotics.py} compares the exact value of~\eqref{eq:T1closed} with
Proposition~\ref{prop:T1} for $3\le t\le6$ and selected $n$ between $10$ and $4001$, where
$n\,|T_1/(c_{t,n}n^{-1/2}\varrho_t^{\,n})-1|<0.9$.
Except in \texttt{kappa\_exact.py}, layer sizes are computed exactly in integer arithmetic.

\end{document}